\documentclass[11pt]{amsart}
\usepackage[utf8]{inputenc}
\usepackage{amsfonts,amssymb,amsmath,mathtools}
\usepackage{geometry}
\usepackage{indentfirst}
\usepackage{enumitem}
\usepackage{multicol}
\let\PlainBibcite\bibcite
\usepackage{xcolor}
\usepackage{hyperref}
\usepackage{bookmark}
\let\bibcite\PlainBibcite
\setlist[itemize]{leftmargin=2em}
\numberwithin{equation}{section}
\newtheorem{theorem}{Theorem}
\newtheorem{placementproposition}{Proposition}

\newtheorem{corollary}{Corollary}
\newtheorem{lemma}{Lemma}[section]
\newtheorem{proposition}[lemma]{Proposition}
\theoremstyle{definition}

\newtheorem{remark}[lemma]{Remark}

\newcommand{\T}{\mathbb T}
\newcommand{\R}{\mathbb R}
\newcommand{\Z}{\mathbb Z}
\newcommand{\Id}{\mathrm{Id}}
\DeclareMathOperator{\Lip}{Lip}

\DeclareMathOperator{\Leb}{Leb}
\DeclareMathOperator{\supp}{supp}
\DeclareMathOperator{\dist}{dist}
\DeclareMathOperator{\diam}{diam}

\setlist[enumerate]{label=\textup{(\roman*)},leftmargin=*}
\allowdisplaybreaks[1]
\makeatletter
\renewcommand{\paragraph}{\@startsection{paragraph}{4}%
  {\z@}{\z@}{-\fontdimen2\font}{\normalfont\bfseries}}
\makeatother
\let\PaperAMSsection\section
\renewcommand{\section}{\par\vspace{1em}\PaperAMSsection}

\hypersetup{
  hidelinks,linktoc=all,
  pdfauthor={Lin Wang},
  pdftitle={Jacobi fields and Denjoy dynamics on Aubry-Mather sets}
}
\makeatletter
\newcommand{\AppendixContents}{\let\l@subsection\@gobbletwo}
\ifcsname tf@toc\endcsname\else
  \newwrite\tf@toc
\fi
\newcommand{\papercontents}{%
  \par\noindent\begin{minipage}{\textwidth}
  \vskip.65\baselineskip
  {\centering\small\scshape\contentsname\par}%
  \fontsize{10}{12}\selectfont
  \setlength{\parskip}{0pt}%
  \def\@pnumwidth{16pt}%
  \def\tocsection##1##2##3{%
    \@ifnotempty{##2}{\@ifempty{##1}{\makebox[16pt][l]{##2.}}{##1~##2.\enspace}}##3}%
  \def\tocsubsection##1##2##3{\makebox[23pt][l]{##2.}##3}%
  \setlength{\columnsep}{2em}%
  \setlength{\multicolsep}{4pt}%
  \def\l@section{\@tocline{1}{3pt plus 2pt}{0pt}{16pt}{\bfseries\rightskip\@pnumwidth plus 10em\relax}}%
  \def\l@subsection{\@tocline{2}{.3pt plus 1.3pt}{5pt}{23pt}{\rightskip\@pnumwidth plus 10em\relax}}%
  \begin{multicols}{2}\flushcolumns
    \@input{\jobname.jdtoc}%
  \end{multicols}
  \if@filesw
    \immediate\openout\tf@toc\jobname.jdtoc\relax
  \fi
  \end{minipage}\par
}
\makeatother

\title[Jacobi fields and Denjoy dynamics]{Jacobi fields and Denjoy dynamics on Aubry--Mather sets}
\author[Lin Wang]{Lin Wang}
\address{School of Mathematics and Statistics, Beijing Institute of Technology, Beijing 100081, China}
\email{lwang@bit.edu.cn}
\date{}

\newcommand{\SinaiNodesBW}{%
  \begingroup\normalfont\small
  \setlength{\unitlength}{0.9bp}%
  \begin{picture}(420,141)
  \put(0,0){\hbox{\pdfliteral{q 0.9 0 0 0.9 0 0 cm 0 G 0 g 1 j 0 J
0.4 w [1 3] 0 d
117 109 m 117 118 l S
0.4 w [1 3] 0 d
199 109 m 199 118 l S
199 55 m 199 69 l S
199 86 m 199 92 l S
0.4 w [1 3] 0 d
282 109 m 282 118 l S
282 55 m 282 69 l S
282 86 m 282 92 l S
0.4 w [1 3] 0 d
365 109 m 365 118 l S
0.45 w [] 0 d
103 98 m 199 98 l S
365 98 m 396 98 l S
103 48 m 117 48 l S
282 48 m 396 48 l S
1.25 w [] 0 d
199 98 m 365 98 l S
117 48 m 282 48 l S
201.85 98 m 201.85 99.57 200.57 100.85 199 100.85 c 197.43 100.85 196.15 99.57 196.15 98 c 196.15 96.43 197.43 95.15 199 95.15 c 200.57 95.15 201.85 96.43 201.85 98 c h f
367.85 98 m 367.85 99.57 366.57 100.85 365 100.85 c 363.43 100.85 362.15 99.57 362.15 98 c 362.15 96.43 363.43 95.15 365 95.15 c 366.57 95.15 367.85 96.43 367.85 98 c h f
119.85 48 m 119.85 49.57 118.57 50.85 117 50.85 c 115.43 50.85 114.15 49.57 114.15 48 c 114.15 46.43 115.43 45.15 117 45.15 c 118.57 45.15 119.85 46.43 119.85 48 c h f
284.85 48 m 284.85 49.57 283.57 50.85 282 50.85 c 280.43 50.85 279.15 49.57 279.15 48 c 279.15 46.43 280.43 45.15 282 45.15 c 283.57 45.15 284.85 46.43 284.85 48 c h f
0.85 w [] 0 d
q 1 g 282 101.55 m 285.55 98 l 282 94.45 l 278.45 98 l h B Q
q 1 g 199 51.55 m 202.55 48 l 199 44.45 l 195.45 48 l h B Q
0.8 w [] 0 d
96.8 9 m 96.8 10.55 95.55 11.8 94 11.8 c 92.45 11.8 91.2 10.55 91.2 9 c 91.2 7.45 92.45 6.2 94 6.2 c 95.55 6.2 96.8 7.45 96.8 9 c h f
q 1 g 178 12.55 m 181.55 9 l 178 5.45 l 174.45 9 l h B Q
Q}}}%
\put(117,129){\makebox(0,0){$q_{2n}$}}%
\put(199,129){\makebox(0,0){$k_n$}}%
\put(282,129){\makebox(0,0){$q_{2n+2}$}}%
\put(365,129){\makebox(0,0){$k_{n+1}$}}%
\put(409,129){\makebox(0,0){$j$}}%
\put(9,98){\makebox(0,0)[l]{First orbit}}%
\put(9,48){\makebox(0,0)[l]{Second orbit}}%
\put(282,77){\makebox(0,0){$U_{q_{2n+2}}\asymp1$}}%
\put(199,29){\makebox(0,0){$B_{k_n}=e^{-M_n}$}}%
\put(103,9){\makebox(0,0)[l]{cutoff index}}%
\put(188,9){\makebox(0,0)[l]{term used in the sum}}%
\end{picture}\endgroup}

\begin{document}
\begin{abstract}
{A Jacobi equation with a continuous coefficient over an irrational
rotation can be realized on the minimal Cantor set of an invariant
circle of a $C^1$ standard-like twist map if and only if, at some
phase, it admits a bounded positive solution on $\mathbb{Z}$.  On an invariant graph, the equation determines
how limiting secant slopes change under iteration. The resulting
constructions give a smooth twist map whose irrational invariant graph
is nondifferentiable precisely on one orbit, and, for each finite
$r\ge1$, a $C^r$ example with a nondifferentiability set of Hausdorff
dimension $2/(r+1)$. For twist maps of this form the dimension is
optimal on a wandering interval when $1\le r\le3$. At $C^1$ regularity a minimizing measure can have
zero exponents on a Cantor support contained in no regular $C^1$ curve,
or prescribed exponents $\pm\chi$, $\chi>0$, on a support that fails
to be uniformly hyperbolic. A deformation preserving the derivative
matrices along corresponding graph orbits yields a smooth exact twist
map with an irrational Aubry--Mather Cantor set of any prescribed
projected length in $(0,1)$.}
%These results answer several open questions of Arnaud, Herman, Mather,
%and Sinai.
\end{abstract}
\maketitle
\papercontents
\clearpage

\section{Introduction}\label{sec:intro}
{The order of orbits on an invariant graph of a twist map gives
positive solutions of the Jacobi equation. We ask which equations
arise in this way and what their solutions determine about the graph.
Theorem~\ref{thm:realization} realizes a prescribed equation on a
minimizing Cantor set. Theorem~\ref{thm:denjoy-osc} describes how
the limiting slopes of secants to an invariant graph vary along an
orbit.}

For an exact monotone twist map of a compact annulus with invariant
boundary, Aubry--Mather theory associates to each irrational rotation
number between the boundary rotation numbers a recurrent
action-minimizing set. This set is either an essential invariant circle
or a Cantor subset of a Lipschitz graph \cite{Her,Mat82,ALD83,Ban88}.
{For sufficiently small perturbations of an integrable twist map in high regularity,
KAM theory gives invariant circles on which the dynamics is conjugate
to a rotation} \cite{Mos62,Her86}.

{When an irrational invariant circle carries Denjoy dynamics, the
complementary intervals of its minimal Cantor set are wandering.
We study the secant slopes both inside these intervals and on the
recurrent set. We work with the exact twist maps}

\begin{equation}\label{in:map}
 F_\phi(x,y)=(x+y,\,y+\phi(x+y)),\qquad
 (x,y)\in\T\times\R,\qquad \int_{\T}\phi(x)\,dx=0 ,
\end{equation}
{where $\T=\R/\Z$. We write $dx$ for normalized Lebesgue measure on
$\T$, $|E|_1$ for the length of a Borel set $E\subset\T$, and
$\mathbf{1}_E$ for its indicator. The rotation of angle $\alpha$ is
$\mathcal{R}_\alpha(t)=t+\alpha\pmod 1$. On an invariant Lipschitz
graph put}
\begin{equation}\label{pre:maps}
 \iota_u(x)=(x,u(x)),\qquad
 \pi_1(x,y)=x,\qquad g(x)=x+u(x).
\end{equation}
{We use the same notation for a circle map and its lift. The identity
$F_\phi\circ\iota_u=\iota_u\circ g$ gives the Herman--Mather formula
$\phi=g+g^{-1}-2\Id$.}
{Mather used its almost-everywhere derivative on an
invariant graph to obtain a criterion for the absence of invariant
circles \cite[\S6, (4)]{Mat84NC}.}
Write $x_j=g^j(x)$ on the lift. Graph invariance gives the orbit equation
\[
 x_{j+1}-2x_j+x_{j-1}=\phi(x_j).
\]
For $\phi\in C^1$, substitute $x_j+\varepsilon v_j$ for $x_j$ and
equate the terms of first order in $\varepsilon$. The resulting linear
equation along $(x_j)_{j\in\Z}$ is the \emph{Jacobi equation}
\begin{equation}\label{eq:intro-orbit-jacobi}
 v_{j+1}+v_{j-1}=(2+\phi'(x_j))v_j,\qquad j\in\Z .
\end{equation}
A solution $(v_j)_{j\in\Z}$ is a \emph{Jacobi field}. It is positive
if $v_j>0$ for every $j$.

{MacKay and Meiss \cite{MM83} related the linear stability
of a periodic orbit to the second variation of the action on periodic
configurations. For twist maps, Angenent identified the horizontal
components of tangent vectors transported along a periodic orbit with
solutions of the three-term equation given by the action Hessian
\cite[Lemma~3.1, pp.~358--359]{Ang88}. Bialy and MacKay used Jacobi
fields to characterize conjugate points for sequences of symplectic
twist maps \cite[\S1, (1.6)]{BM04}.}

To see how the equation governs secant slopes, take $y<z$ on the lift
and put $y_j=g^j(y)$, $z_j=g^j(z)$ and $h_j=z_j-y_j>0$.
Subtracting the two orbit equations gives
\[
 h_{j+1}+h_{j-1}
 =\left(2+\frac{\phi(z_j)-\phi(y_j)}{z_j-y_j}\right)h_j .
\]
Suppose $y,z\to x$ along a sequence of pairs for which $h_j/h_0\to v_j$
for each fixed $j$. The divided difference tends to $\phi'(x_j)$,
so $(v_j)$ satisfies \eqref{eq:intro-orbit-jacobi}. We have $v_0=1$
and $v_j\ge0$. If one term were zero, the equation would force both
of its neighbors to vanish and hence the whole field to vanish.
{Thus $v_j>0$. The secant slopes of $g$ tend to
$v_{j+1}/v_j$ at time $j$, and the slopes on the invariant graph of
$u=g-\Id$ tend to $v_{j+1}/v_j-1$. In the realization theorem the
ratios $v_{j+1}/v_j$ prescribe the derivatives of $g$ at the ends of
the gaps, taken from within.

Two types of applications follow. On a wandering interval we
prescribe the oscillation of the secant slopes and the Hausdorff
dimension of the nondifferentiability set
(Theorems~\ref{thm:wandering}--\ref{thm:finite}). On the recurrent
Cantor set we compare the directions of secants with the Lyapunov
exponents of its minimizing measure
(Theorems~\ref{thm:main} and~\ref{thm:positive}). Changing the
horizontal length while keeping the derivative matrices on the graph
then gives a smooth example of prescribed positive projected length
(Theorem~\ref{th:main}).}

We use the Euclidean norm on tangent vectors and the induced operator norm on matrices. An essential circle is a simple closed curve that winds once around the cylinder in either direction. A regular $C^1$ curve is locally the image of a $C^1$ parametrization with nonzero derivative.

{For $F_\phi$ we use the generating function $S$ of
\eqref{eq:standard-S}. Write $A_S(\nu)$ for the average action of an
invariant probability $\nu$ of finite action and $\rho(\nu)$ for its mean
rotation number. Mather's $\beta_S(\omega)$ is the minimum of
$A_S(\nu)$ at rotation $\omega$. At cohomology class $c[dx]$, the
minimum of $A_S(\nu)-c\rho(\nu)$ is $-\alpha_S(c)$, as in
\eqref{eq:mather-functions}.}

\subsection{Realizing a Jacobi equation}

\begingroup
For a uniquely ergodic circle homeomorphism $\bar g$, write $m_{\bar g}$
for its invariant probability. A coefficient $\psi\in C(\T,\R)$ gives
the Jacobi equation at phase $\theta\in\T$,
\begin{equation}\label{eq:phase-jacobi}
 v_{j+1}+v_{j-1}=(2+\psi(\bar g^j\theta))v_j,\qquad j\in\Z .
\end{equation}
Its transfer matrix and its products are
\begin{equation}\label{eq:jacobi-exponent}
 A_{\psi}(\theta)=\begin{pmatrix}2+\psi(\theta)&-1\\1&0\end{pmatrix},\qquad
 A_{\psi}^{(n)}(\theta)=A_{\psi}(\bar g^{n-1}\theta)\cdots A_{\psi}(\theta).
\end{equation}
Since $\det A_\psi=1$, its Lyapunov exponents are $\pm L_{\bar g}(\psi)$,
where
\[
 L_{\bar g}(\psi)=\lim_{n\to\infty}\frac1n\log\|A_\psi^{(n)}(\theta)\|
 \qquad\text{for }m_{\bar g}\text{-almost every }\theta.
\]

\begin{theorem}[Jacobi realization]\label{thm:realization}
Assume that $\bar g$ is conjugate to an irrational rotation
$\mathcal{R}_\alpha$ by an orientation-preserving homeomorphism.
Take the lift of rotation number $\alpha$. Let $\psi\in C(\T,\R)$,
let $0\le\sigma<1$, and let $\mathcal O$ be a nonempty union of at
most countably many $\bar g$-orbits. On each orbit fix a phase
$\theta$ and a positive solution $v$ of \eqref{eq:phase-jacobi} with
\[
 \limsup_{|j|\to\infty}\frac{\log v_j}{|j|}\le 0.
\]
If $\sigma>0$, assume also that $\bar g$ is a $C^1$ diffeomorphism
and $\psi=D\bar g+D(\bar g^{-1})-2$.

Then there is a $C^1$ twist map $F_\phi$ of the form \eqref{in:map}
with an invariant Lipschitz graph $\Gamma=\iota_u(\T)$ and an
Aubry--Mather Cantor set $\mathcal M=\iota_u(K)\subset\Gamma$ of
rotation number $\alpha$ and projected length $|K|_1=\sigma$.
\begin{enumerate}
\item The induced circle map $g=\Id+u$ admits a continuous
nondecreasing degree-one surjection $\pi:\T\to\T$ satisfying
\begin{equation}\label{eq:trace}
 \pi\circ g=\bar g\circ\pi,\qquad \phi'|_K=(\psi\circ\pi)|_K .
\end{equation}
The closures of the gaps of $K$ are exactly the sets
$\pi^{-1}(\{\eta\})$ for $\eta\in\mathcal O$.
Every other phase has a unique preimage.
For each chosen $(\theta,v)$, write
$[l_j,r_j]=\pi^{-1}(\{\bar g^j\theta\})$ on the lift. The right
derivative at $l_j$ and the left derivative at $r_j$ satisfy
\[
 D^+g(l_j)=D^-g(r_j)=v_{j+1}/v_j .
\]
\item The unique invariant probability $\mu$ on $\Gamma$ has support
{$\mathcal M$ and is the unique minimizer defining $\beta_S(\alpha)$.
Its Lyapunov exponents are} $\pm L_{\bar g}(\psi)$.
For either sign,
\begin{equation}\label{eq:whole-graph-growth}
 \lim_{n\to\infty}\frac1n\log\max_{z\in\Gamma}\|DF_\phi^{\,\pm n}(z)\|
 =L_{\bar g}(\psi).
\end{equation}
\end{enumerate}
\end{theorem}
\endgroup

\paragraph*{Sketch proof of Theorem~\ref{thm:realization}.}
\begin{itemize}
\item \emph{Size and order of the gaps.}
{On the $i$th orbit}, set $b_j=v_{j+1}/v_j$. We multiply the
terms of the positive solution by weights whose consecutive ratios
tend to one. The choice in \eqref{eq:chosen-lengths}--\eqref{eq:length-error}
makes {the gap lengths summable over the whole family}. After normalizing
their sum to $1-\sigma$, we insert the gaps in the order of their
phases. The complementary Cantor set then has length $\sigma$.
\item \emph{The coefficient on the Cantor set.}
Interpolate from each gap to the next, prescribing derivative $b_j$ at both ends from within the gap. Dividing the Jacobi equation \eqref{eq:phase-jacobi} by $v_j$ gives
\[
 b_j+b_{j-1}^{-1}=2+\psi(\bar g^j\theta).
\]
{On the gaps, $\phi'=Dg+D(g^{-1})-2$ extends continuously to
$K$ with trace $\psi\circ\pi$. When $\sigma=0$, the union of the gaps
has full length, so this determines $\phi'$ almost everywhere.
For $\sigma>0$ we give $K$ positive length by prescribing
$\pi_*(\mathbf{1}_K\,dx)=\sigma\,d\theta$. Then $D\pi=1/\sigma$
almost everywhere on $K$. Differentiating $\pi g^{\pm1}=\bar g^{\pm1}\pi$
gives $D(g^{\pm1})=D(\bar g^{\pm1})\circ\pi$ almost everywhere there,
as shown in \eqref{eq:base-derivatives}. Thus the additional hypothesis
on $\psi$ gives $Dg+D(g^{-1})-2=\psi\circ\pi$ almost everywhere on $K$.
In both cases absolute continuity of $\phi$ identifies the continuous
extension with $\phi'$ on the whole circle.}
\item \emph{Action and growth.}
Equality in the calibration inequality \eqref{eq:cal} holds exactly for pairs $(x,X)$ with $X=g(x)$, the successive horizontal positions of an orbit on $\Gamma$. {Every probability attaining $\beta_S(\alpha)$ is therefore supported on $\Gamma$.} Its unique invariant probability has support $\mathcal M$.

{On $\mathcal M$ a fixed change of coordinates gives the Jacobi
transfer matrices. Unique ergodicity gives the uniform upper estimate
\eqref{eq:uniform-upper} on $\Gamma$. The almost-sure exponent on
$\mathcal M$ supplies the matching lower bound for the maximum in
\eqref{eq:whole-graph-growth}.}
\end{itemize}

For a finitely supported real sequence $v$ and a phase $\theta$ put
\begin{equation}\label{eq:spectrum-bottom}
 Q_{\psi,\theta}(v)=\sum_{j\in\Z}\big((v_{j+1}-v_j)^2+\psi(\bar g^j\theta)v_j^2\big),
 \qquad
 \delta_{\bar g}(\psi)=\inf_{\theta,\,\|v\|_2=1}Q_{\psi,\theta}(v).
\end{equation}
Equivalently, $\delta_{\bar g}(\psi)$ is the greatest constant $c$ for which
$Q_{\psi,\theta}(v)\ge c\sum_j v_j^2$ for every phase $\theta$ and
every finitely supported $v$. This number is the \emph{bottom of the spectrum}
of the associated Jacobi operator. Fixing any one phase gives the same
infimum (Section~\ref{app:jac-criteria}).

\begin{corollary}\label{cor:free-gaps}
{{Let $\bar g$ be conjugate to an irrational rotation by an
orientation-preserving circle homeomorphism, and let $\psi\in C(\T,\R)$.
When the orbits for the gaps may be chosen, the following conditions
are equivalent.}}
\begin{enumerate}
\item A realization with the conclusions of Theorem~\ref{thm:realization}, including the trace \eqref{eq:trace}, exists for some nonempty family of gap orbits and some $0\le\sigma<1$.
\item At some phase, \eqref{eq:phase-jacobi} has a bounded, strictly positive two-sided solution.
\item The spectral bottom $\delta_{\bar g}(\psi)$ is zero.
\end{enumerate}
{If these equivalent conditions hold, let $\theta_*$ be any phase
satisfying \textup{(ii)}. The realization in \textup{(i)} can then be
chosen with $\sigma=0$ and $\mathcal O=\{\bar g^j\theta_*:j\in\Z\}$.}
\end{corollary}

{Corollary~\ref{cor:free-gaps} chooses the gap orbit as part of
the realization. Theorem~\ref{thm:realization} also allows the orbits
and the ratios at their gap ends to be prescribed.}

\subsection[Limiting secant slopes]{\texorpdfstring{{Limiting secant slopes}}{Limiting secant slopes}}
{For an increasing circle homeomorphism $g$ and $x\in E\subset\T$, let $D_E(x)$ be the set of limits of
$(g(z)-g(y))/(z-y)$ as $y<z$ in $E$ tend to $x$ in a local lift.
Write $D_E^+(x)$ and $D_E^-(x)$ for the limits obtained by fixing
one point at $x$ and approaching from the right or left, respectively.
Subtracting one gives the corresponding chord slopes on the graph of
$u=g-\Id$.

On a wandering interval we compute one-sided slopes using charts
$X_{j+1}=g\circ X_j$. A secant slope of $g$ is the ratio of the
increments of $X_{j+1}$ and $X_j$ over the same parameter interval.
For the chart derivatives in part~\textup{(ii)} this ratio depends
only on the weighted mean
\[
 H(h)=\frac{1}{\nu(I_h)}\int_{I_h}\theta\,d\nu,
 \qquad d\nu(t)=w(t)\,dt,
\]
where $I_h$ is the interval with ends $t_*$ and $t_*+h$.
Let $H^\pm$ denote the sets of limits of $H(h)$ as $h\to0^\pm$.}

\begingroup
\begin{theorem}[Transport of secant slopes]\label{thm:denjoy-osc}
Let $g$ be an orientation-preserving circle homeomorphism. On a lift
put $u=g-\Id$ and $\phi=g+g^{-1}-2\Id$. Fix $x\in\T$ and write
$x_j=g^j(x)$.
\begin{enumerate}
\item \emph{Transport.}
Assume $\phi\in C^1(\T)$ and let $E\subset\T$ be closed, with
$x\in E$ and $g(E)=E$. Let $P(s)$ be the Jacobi field \eqref{eq:intro-orbit-jacobi} along
$(x_j)$ with $P_0(s)=1$ and $P_1(s)=s$.
Then, for every $j\in\Z$, $P_j(s)>0$ on the convex hull of $D_E(x)$.
The map $M_j(s)=P_{j+1}(s)/P_j(s)$ is strictly increasing there and
\begin{equation}\label{eq:secant-transport}
 D_E(x_j)=M_j(D_E(x)),\qquad D_E^\pm(x_j)=M_j(D_E^\pm(x)).
\end{equation}
If $D_E(x)$ contains two distinct slopes, no regular embedded $C^1$
curve contains $\iota_u(E)$ locally at any $\iota_u(x_j)$.

\item \emph{Local charts.}
Let $X_0$ be an increasing homeomorphism from an open interval
about $t_*$ onto a neighborhood of $x$, with $X_0(t_*)=x$.
For each $j\in\Z$, assume that $X_j=g^j\circ X_0$ is absolutely continuous
on a neighborhood of $t_*$ with
\[
 X'_j(t)=w(t)\bigl(A_j+B_j\theta(t)\bigr)\quad\text{almost everywhere}.
\]
Here $w$ is locally integrable and positive almost everywhere, $\theta$
is measurable with values in a compact interval $J$, and $A,B$ are
linearly independent solutions of $v_{j+1}+v_{j-1}=b_jv_j$ for a
real sequence $(b_j)_{j\in\Z}$. Assume $A_j+B_js>0$ for every $j\in\Z$
and $s\in J$. Then
\begin{equation}\label{eq:chart-secants}
 D_{\T}^\pm(x_j)=
 \left\{\frac{A_{j+1}+B_{j+1}s}{A_j+B_js}:s\in H^\pm\right\}.
\end{equation}
Each set is a compact interval, nondegenerate exactly when the
corresponding $H^\pm$ is. The function $\phi$ is affine near $x_j$,
with slope $b_j-2$.
\end{enumerate}
\end{theorem}
\endgroup

\paragraph*{Sketch proof of Theorem~\ref{thm:denjoy-osc}.}
\begin{itemize}
\item \emph{Limits of horizontal displacements.}
Let $y<z$ tend to $x$. Dividing the separation of their $j$th iterates
by $z-y$ normalizes the displacement at time zero to one. The orbit
equation for these displacements has coefficient $2$ plus the divided
difference of $\phi$, which tends to $2+\phi'(x_j)$. For each fixed
$j$, the bi-Lipschitz bound for $g^j$ keeps the normalized displacement
bounded away from zero.
\item \emph{Transport of two slopes.}
The limit at time one determines the entire normalized Jacobi field. {The limiting secant slope of $g$ at $x_j$ is $P_{j+1}(s)/P_j(s)$.} Pullback by $g^{-j}$ gives all slopes in \eqref{eq:secant-transport}. For two solutions $P(s),P(t)$ of \eqref{eq:intro-orbit-jacobi} along
the same orbit, the discrete Wronskian
\[
 W_j=P_j(s)P_{j+1}(t)-P_{j+1}(s)P_j(t)
\]
satisfies $W_j=W_{j-1}$ by the equation, and $W_0=t-s$. Thus for two
limiting slopes $s<t$,
\[
 M_j(t)-M_j(s)=\frac{t-s}{P_j(t)P_j(s)}>0 .
\]
Their images remain distinct at every iterate.
\item \emph{Oscillation inside a gap.}
Integrate $X_i'=w(A_i+B_i\theta)$ between $t_*$ and $t_*+h$ for $i=j,j+1$. The common factor $\int w$ cancels in the chord slope, leaving the fractional linear function in \eqref{eq:chart-secants} evaluated at the weighted mean of $\theta$. Independence of $A,B$ makes this function strictly monotone.

Since the same recurrence gives $X_{j+1}'+X_{j-1}'=b_jX_j'$ almost
everywhere near $t_*$, integration shows that $\phi$ is affine near
$x_j$ with slope $b_j-2$.
\end{itemize}

\subsection{Invariant circles}\label{intro:circles}
Let $N(u)$ be the set of points where $u$ is not differentiable.
We first ask how large $N(u)$ can be in a wandering interval $I$.
{The iterates of $I$ are disjoint, although their lengths need
not decay at a prescribed rate. Theorem~\ref{thm:wandering} bounds the
critical Hausdorff measure of $N(u)\cap I$ using only their total
length and the regularity of $\phi$. At $r=1$ the conclusion is the
almost-everywhere differentiability of a Lipschitz function.}

For an integer $k\ge0$ and $0<\beta<1$ we write
$C^{k+\beta}=C^{k,\beta}$ when the $k$th derivative is
$\beta$-H\"older continuous. At integer orders $C^k$ denotes
continuous differentiability through order $k$.

\begin{theorem}[Dimension bound on a wandering interval]\label{thm:wandering}
Suppose $1\le r\le3$, $\phi\in C^r$, and $F_\phi$ preserves a Lipschitz graph with orientation-preserving circle map $g$. On each wandering interval $I$,
\[
 \mathcal H^{2/(r+1)}(N(u)\cap I)=0.
\]
\end{theorem}

\begin{remark}\label{rem:higher-regularity}
{For $3<r<\infty$} the unconditional estimate gives $\mathcal H^{1/2}(N(u)\cap I)=0$. The exponent $2/(r+1)$ holds if $\phi^{(k)}(g^j x)=0$ for $x\in N(u)\cap I$, $j\in\Z$, and every integer $3\le k<r$. {See Proposition~\ref{prop:higher-order-bound}.}
\end{remark}

{The invariant circle of Theorem~\ref{thm:smooth} has Denjoy
dynamics and is nondifferentiable on one orbit. These two properties
address questions of Mather (1986, 1998), Sinai (1999) and Arnaud (2010,  2016).}
\begin{itemize}
\item \emph{Mather.} For area-preserving monotone twist maps of high differentiability, Mather asks whether \textquotedblleft intransitive circles of irrational rotation number which wind once around the annulus exist\textquotedblright{} \cite[p.~167]{Mat86}. Each orbit meets a given wandering interval at most once, so no orbit
is dense in the circle. {Lemma~\ref{lem:compact-annulus-extension} realizes the circle
in the interior of a compact annulus with invariant boundary.} {The same example belongs to every finite differentiability
class in Mather's Problem~3.1.3. Its construction uses smooth
cutoffs. The real-analytic case is a separate question
\cite[pp.~181--182]{MY}.}
\item \emph{Sinai.} Motivated by the last invariant curves adjoining stochastic layers, Sinai poses the problem \textquotedblleft to construct or to prove the existence of non-smooth invariant curves of twist maps.\textquotedblright{} \cite[\S I, item~4]{Sinai}. His convention composes the two elementary maps in the opposite order. With $D(x,y)=(x+y,y)$ and $K_\phi(x,y)=(x,y+\phi(x))$, we have
\[
 F_\phi=K_\phi\circ D,\qquad
 K_\phi^{-1}\circ F_\phi\circ K_\phi=D\circ K_\phi.
\]
{In Sinai's coordinates this gives $k=1$, $V'=\phi$, and the
graph function $u-\phi$. It has the same singular orbit since $\phi$
is smooth. Item~4 asks for existence. Whether this curve bounds a
stochastic layer is a further question.}
\item \emph{Arnaud.} For $C^\infty$ conservative twist maps, Questions~2.11 and~2.12 ask, respectively, for \textquotedblleft an invariant continuous graph on which the dynamics is Denjoy\textquotedblright{} and for \textquotedblleft an invariant irrational continuous graph that is not $C^1$\textquotedblright{} \cite[p.~8]{Ar16}. Both properties hold on the circle of Theorem~\ref{thm:smooth}, where neither one-sided derivative exists at the points of one orbit.
\end{itemize}

Herman's $C^{3-\varepsilon}$ constructions have a $C^1$ graph and allow any prescribed irrational rotation number \cite[Chap.~III]{Her}. Arnaud constructed a $C^2$ map, at any prescribed irrational rotation number, whose invariant circle has a single orbit of corners and bounds an instability zone \cite[Theorem~1]{Ar14}.

{For $1<r\le3$, Theorem~\ref{thm:wandering} gives
$\dim_H(N(u)\cap I)\le 2/(r+1)$ on every wandering interval $I$
of the induced circle map. The interval coordinates
used in Theorems~\ref{thm:smooth} and~\ref{thm:finite} also give
an auxiliary invariant graph whose Aubry--Mather Cantor set has
zero projected length. Proposition~\ref{prop:positive-placement}
deforms this graph in the proof of Theorem~\ref{th:main}.

Theorems~\ref{thm:smooth}, \ref{thm:finite} and~\ref{th:main} first
use the rotation number}
\begin{equation}\label{in:frequency}
 \alpha_*=[0;a_1,a_2,\ldots],\qquad
 a_{2n+1}=2(n+2)^4,\quad a_{2n+2}=2\qquad(n\ge0).
\end{equation}

\begin{theorem}[One singular orbit]\label{thm:smooth}
For the irrational number $\alpha_*$ in \eqref{in:frequency}, there is a $C^\infty$ map $F_\phi$ of the form \eqref{in:map} with an invariant Lipschitz graph $\Gamma=\iota_u(\T)$ of rotation number $\alpha_*$. Some wandering interval $I$ of the induced map $g$ contains a point $x_*$ such that
\[
 N(u)=\{g^j(x_*):j\in\Z\}.
\]
At each point of this orbit both one-sided derivatives of $u$ fail to exist.
\end{theorem}

\begin{theorem}[Dimension at finite regularity]\label{thm:finite}
For the irrational number $\alpha_*$ in \eqref{in:frequency} and every $1\le r<\infty$, there is a $C^r$ map $F_\phi$ of the form \eqref{in:map} with an invariant Lipschitz graph $\Gamma=\iota_u(\T)$ of rotation number $\alpha_*$. Some wandering interval $I$ of the induced map $g$ has the following properties.
\begin{enumerate}
\item The set $E=N(u)\cap I$ is a Cantor set and $N(u)=\bigcup_{j\in\Z}g^j(E)$.
\item With $d=2/(r+1)$ one has
\[
 \dim_H E=\dim_H N(u)=d,\qquad \mathcal H^d(N(u))=0 .
\]
\end{enumerate}
The perturbation has exact regularity $C^r$, in the sense that $\phi\notin C^s$ for every $s>r$.
\end{theorem}

Thus, for $1\le r\le3$, the dimension in Theorem~\ref{thm:wandering}
is optimal even though the Hausdorff measure at that dimension is zero.

{
\begin{remark}[Rotation numbers]\label{rem:rotation-families}
Appendix~\ref{app:frequencies} shows that in
Theorems~\ref{thm:smooth}, \ref{thm:finite} and~\ref{th:main}
one may replace $\alpha_*$ by any $\alpha$ in a set
$\mathcal S\subset(0,1)$ of Lebesgue measure zero such that
\[
 \dim_H(\mathcal S\cap J)=1
 \qquad\text{for every nonempty open interval }J\subset(0,1).
\]
The numbers in $\mathcal S$ have unbounded partial quotients and
irrationality exponent two. The same constructions apply to a second
family that contains Liouville numbers. {Proposition~\ref{prop:frequency-length} gives the positive-length
Aubry--Mather set at the same frequencies.} The map may depend on
$\alpha$. For each of these frequencies the nondifferentiability set in
Theorem~\ref{thm:smooth} is a single orbit, the one in
Theorem~\ref{thm:finite} has dimension $2/(r+1)$, and the
Aubry--Mather set $M_s$ in Theorem~\ref{th:main} has dimension one.
\end{remark}
}

\begin{corollary}[Secants on the singular orbits]\label{cor:secants}
In Theorems~\ref{thm:smooth} and~\ref{thm:finite}, the left and right secant slopes of $u$ at a point of $N(u)$ have the same nondegenerate compact interval of accumulation values. This interval depends only on the iterate $g^j(I)$ containing the point. On the recurrent Cantor set the graph function is strictly differentiable.
\end{corollary}

\noindent Fayad and Krikorian ask for a $C^r$ annulus twist map,
$r\in[2,\infty)\cup\{\omega\}$, with \textquotedblleft an invariant
$C^0$ but not $C^1$ curve with minimal restricted dynamics\textquotedblright{}
\cite[\S4.4.1, Question~26]{FK18}. Here $C^\omega$ denotes real analyticity.
Minimality requires every orbit to be dense in the whole curve. Avila and Fayad
constructed such a curve for a $C^1$ twist map \cite{AF}.
{It gives a negative answer in class $C^1$ to Arnaud's
Question~2.13 concerning a graph with a dense orbit \cite[p.~8]{Ar16}.}

The singularities in Theorems~\ref{thm:smooth} and~\ref{thm:finite}
lie in the wandering intervals. On the recurrent Cantor set the
graph is strictly differentiable. For the minimal dynamics required
in Question~26, a single failure of $C^1$ regularity would instead
force distinct limiting chord slopes on a dense set, by
\eqref{eq:minimal-secant-density}.

\paragraph*{Sketch proofs of Theorems~\ref{thm:wandering}--\ref{thm:finite}.}
\begin{itemize}
\item \emph{The upper bound on a wandering interval.}
{At a nondifferentiability point $x$ the Green bundles at
$\iota_u(x)$ are distinct. We identify the difference of their
slopes with the point capacity $\Delta(x)$ of the Jacobi form
(Lemma~\ref{sharp:capacity}).} For $1<r\le3$, average the Jacobi forms of two nearby orbits. The trapezoidal rule integrates every affine function exactly. We apply its error estimate to $\phi'$. Subtracting the affine Taylor polynomial (the constant term for $r\le2$) gives
\[
 {\frac{\Delta(x)+\Delta(z)}2\,|z-x|^2}\le C\nu_I([x,z])^{r+1}
 \qquad(x<z\text{ in } I),\qquad
 \nu_I(B)=\sum_{j\in\Z}|g^j(B)|.
\]
The measure $\nu_I$ vanishes on $N(u)\cap I$. Covering the sets $\{\Delta\ge1/k\}\cap N(u)\cap I$ gives zero $\mathcal H^{2/(r+1)}$-measure. At $r=1$, almost-everywhere differentiability of Lipschitz functions suffices.
\item \emph{The interval construction for Theorems~\ref{thm:smooth} and~\ref{thm:finite}.}
For the continued fraction \eqref{in:frequency}, products of the multiplier along the orbit of $0$ stay bounded at the returns $q_{2n}$ and reach $e^{M_n}$ between consecutive returns, with $M_n\asymp n^5$. Along the orbit of $1/2$ the products are their reciprocals. Interpolating on the two families of gaps matches the one-sided values at all four jumps of the Jacobi coefficient.
\item \emph{Oscillating slopes.}
Near the singular parameters the derivatives of the first family of interval charts are proportional to $A_j(1+T_j\Theta/4)$. The independent fields $A$ and $AT$ satisfy the same recurrence. The oscillating one-sided averages of $\Theta$ thus give a nondegenerate interval of secant slopes by Theorem~\ref{thm:denjoy-osc}, while the recurrence makes $\phi=g+g^{-1}-2\Id$ locally affine there.
\item \emph{The size of the singular set.}
For one singular parameter, the radii $R_n=e^{-M_n-n^{9/2}}$ make the gap lengths summable and the corrections to $\phi'$ tend to zero at every derivative order. For finite $r$, choose a Cantor parameter set of dimension $d=2/(r+1)$ and zero $\mathcal H^d$-measure. Its neighborhood estimate \eqref{sc:global-tube} gives summability at the cutoff scale required for $\phi\in C^r$. The bi-Lipschitz interval charts preserve this dimension, and a countable union over the gap iterates gives the whole nondifferentiability set.

The perturbation is locally affine along each singular orbit. At any higher regularity the dimension bound, with the same Taylor cancellation, would contradict the dimension attained in Theorem~\ref{thm:finite}.
\end{itemize}

\subsection[Aubry--Mather and nonminimizing Cantor sets]{\texorpdfstring{{Aubry--Mather and nonminimizing Cantor sets}}{Aubry--Mather and nonminimizing Cantor sets}}\label{intro:cantor}
A point in a wandering interval has a neighborhood disjoint from the
minimizing support. To study the regularity of the support itself, we
apply Theorem~\ref{thm:denjoy-osc} to chords joining two points of the recurrent Cantor set.

Arnaud proved that an irrational minimizing measure has zero Lyapunov
exponents if and only if its support is $C^1$-regular almost everywhere
for that measure \cite[Theorem~1]{ArAnn11}. {At a point of this support, $C^1$-regularity means that the
Bouligand paratingent cone is contained in a line
\cite[p.~1574]{ArAnn11}.} In
\cite[p.~1573]{ArAnn11}, an Aubry--Mather set is a topologically
minimal ordered set. The formulation in \cite[p.~1657]{ArICM10} uses
the discrete action. {In Theorems~\ref{thm:main} and~\ref{thm:positive} the Cantor
sets are minimal and ordered. Each orbit minimizes the action of
every finite segment with fixed ends, and the unique invariant
probability attains $\beta_S(\alpha)$ by
Proposition~\ref{prop:calibration}.}

These two theorems answer the following questions of Arnaud about
minimizing measures.
\begin{itemize}
\item \emph{Zero Lyapunov exponents.} In Question~6 of her ICM address Arnaud asks, \textquotedblleft Do any examples of minimizing measures with zero Lyapunov exponents that are not supported in a $C^1$ curve exist?\textquotedblright{} \cite[p.~1672]{ArICM10}. The formulation for containment of the
irrational Aubry--Mather set in a $C^1$ graph appears in
\cite[p.~1575]{ArAnn11}.
\item \emph{Nonzero Lyapunov exponents.} Question~5 on the same page asks about a minimizing measure with nonzero exponents for which the support is \textquotedblleft not uniformly hyperbolic\textquotedblright{}. Arnaud gives the following formulation in \cite[p.~1576, after Theorem~4]{ArAnn11}: \textquotedblleft Is it possible to build an irrational nonuniformly hyperbolic Aubry-Mather set for an exact symplectic $C^1$ twist map?\textquotedblright{}
\end{itemize}
Both constructions allow an arbitrary irrational rotation number.

\begin{theorem}[Zero exponents and distinct secant lines]\label{thm:main}
For every irrational $\alpha$ and every $0<\sigma<1$, there is a $C^1$ map $F_\phi$ of the form \eqref{in:map} with an invariant Lipschitz graph $\Gamma=\iota_u(\T)$ and {an Aubry--Mather Cantor set} $\mathcal M=\iota_u(K)\subset\Gamma$ of rotation number $\alpha$. Let $\mu$ be the invariant probability on $\mathcal M$.
\begin{enumerate}
\item The horizontal projection $K$ has length $\sigma$.
\item Both Lyapunov exponents of $\mu$ vanish. More precisely, for either sign,
\begin{equation}\label{eq:main-growth}
 \lim_{n\to\infty}
 \sup_{\substack{z\in\Gamma,\ V\in T_z(\T\times\R)\\\|V\|=1}}
 \left|\frac1n\log\|DF_\phi^{\,\pm n}(z)V\|\right|=0 .
\end{equation}
\item At a dense set of points of $\mathcal M$, chords with both ends in $\mathcal M$ have at least two distinct limiting lines. Consequently no regular embedded $C^1$ curve contains $\mathcal M$.
\end{enumerate}
\end{theorem}

Arnaud and Le Calvez constructed a Lipschitz Denjoy subsystem for a
$C^1$ map without twist. Its two exponents vanish, and chords across
gaps have limiting slopes $1$ and $-1$ at every point of its Cantor
set \cite[Proposition~1.6 and its proof]{ArLC17}.
In Theorem~\ref{thm:main} the Cantor set minimizes the action of an
exact twist map and has prescribed positive projected length. The
set of points admitting two distinct limiting secant lines is dense
and has measure zero for the minimizing probability \cite[Theorem~1]{ArAnn11}.
Avila and Fayad \cite{AF} constructed a $C^1$ symplectic twist map
with a nondifferentiable invariant circle on which every orbit is dense.

\begin{theorem}[A positive exponent and a bounded tangent orbit]\label{thm:positive}
For every irrational $\alpha$ and every $\chi>0$, there is a $C^1$ map $F_\phi$ of the form \eqref{in:map} with an invariant Lipschitz graph $\Gamma=\iota_u(\T)$ and {an Aubry--Mather Cantor set} $\mathcal M=\iota_u(K)\subset\Gamma$ of rotation number $\alpha$. Let $\mu$ be the invariant probability on $\mathcal M$.
\begin{enumerate}
\item The Lyapunov exponents of $\mu$ are $-\chi$ and $\chi$. At some $z_*\in\mathcal M$ there is a nonzero vector $V_*\in T_{z_*}(\T\times\R)$ such that
\[
 \sup_{j\in\Z}\|DF_\phi^j(z_*)V_*\|<\infty .
\]
In particular $\mathcal M$ is not uniformly hyperbolic.
\item The set $\mathcal M$ has Hausdorff dimension zero. The function $\phi'|_K$ satisfies no H\"older condition of positive order.
\item There is no continuous $DF_\phi$-invariant line field on $\mathcal M$. On a dense $G_\delta$ subset of $\mathcal M$ of $\mu$-measure zero,
\[
 \liminf_{n\to\infty}\frac{\log\|DF_\phi^n(z)\|}{n}=0,
 \qquad
 \limsup_{n\to\infty}\frac{\log\|DF_\phi^n(z)\|}{n}=\chi .
\]
\end{enumerate}
\end{theorem}

{Arnaud also asks whether an essential irrational invariant circle
can carry a measure with a positive exponent \cite[p.~1576]{ArAnn11}.
In Theorem~\ref{thm:positive} the circle is $\Gamma$ and the unique
invariant probability has support $\mathcal M\subsetneq\Gamma$.
It is nonuniformly hyperbolic in the sense of \cite[Theorem~4]{ArAnn11},
recalled in Section~\ref{sec:hyperbolicity}. For a $C^{1+\beta}$
symplectic twist map, $\beta>0$, Arnaud and Berger proved that the
invariant probability on an irrational invariant circle has zero
exponents \cite[Corollary~1.5]{AB16}.}

Marmi and Yoccoz recorded the following question of Herman at the 1998 CIME school in Cetraro. It concerns area-preserving twist diffeomorphisms of class $C^r$, $r\ge3$ \cite[Problem~3.1.4, p.~183]{MY}.
\begin{quote}
\itshape
\textquotedblleft does the union of the action-minimising sets which are not closed curves and do not contain periodic orbits have Hausdorff dimension 0?\textquotedblright
\end{quote}
{The union is taken for a single map. Marmi and Yoccoz also record
Herman's counterexample at lower regularity. MacKay proved that a
uniformly hyperbolic cantorus has Hausdorff dimension zero
\cite{MacKay87}. Fathi proved dimension zero for the union of ordered
orbits with uniformly hyperbolic closures \cite[Theorem~2.1]{h-Fathi}.}

According to Fathi, at Durham in 1988 Sinai asked about the dimension of the union of the Cantor sets \textquotedblleft including the non-hyperbolic ones\textquotedblright{} \cite[p.~250]{h-Fathi}. Theorem~\ref{th:main} gives a lower bound for this dimension by
constructing {a single Aubry--Mather Cantor set} of positive projected
length.

{To prescribe the length, start with an increasing bi-Lipschitz circle
map $g_0$ whose minimal Cantor set $K_0$ has length zero. Suppose
$\phi_0=g_0+g_0^{-1}-2\Id$ is smooth. Let $\pi_0$ collapse each closed
gap of $K_0$ and satisfy $\pi_0g_0=\mathcal{R}\pi_0$, where
$\mathcal{R}=\mathcal{R}_\alpha$. A smooth change of horizontal
coordinate preserves sets of length zero. Instead, shorten each gap
by a factor $1-s$ and distribute the remaining length $s$ according
to a nonatomic probability $m$ on the rotation circle. For the
resulting Cantor set $K_s$ and semiconjugacy $\pi_s$, this means
\[
 (\pi_s)_*(\mathbf{1}_{K_s}\,dx)=s\,m,
 \qquad |K_s\cap\pi_s^{-1}(\mathcal A)|_1=s\,m(\mathcal A)
 \quad(\mathcal A\subset\T\text{ Borel}).
\]
Write $Q_0=\phi_0'$ and, on the lift, set
$\Psi(\theta)=Q_0(\min\pi_0^{-1}(\{\theta\}))$.
If $g_s$ is the circle map after this change of coordinates, put
$\phi_s=g_s+g_s^{-1}-2\Id$. Proposition~\ref{prop:positive-placement}
shows that $\phi_s$ is $C^1$ if and only if
\[
 m(\mathcal{R}(\mathcal A))+m(\mathcal{R}^{-1}(\mathcal A))
   =\int_{\mathcal A}(2+\Psi)\,dm
 \qquad(\mathcal A\subset\T\text{ Borel}).
\]
When this holds, $\phi_s'$ is Lipschitz, and the derivative matrices
agree in standard coordinates at corresponding points of the two
graphs. If $Q_0'|_{K_0}=0$, then $\phi_s$ is $C^\infty$.
Otherwise $\phi_s\in C^{1,1}\setminus C^2$ for every $0<s<1$.

{For continuous $\Psi$ the same identity is necessary and
sufficient to realize the pair $(\Psi,m)$ at any prescribed projected
length $0<s<1$ (Proposition~\ref{prop:phase-inverse}). The gap ends
then have equal values of $\phi_s'$. A nonconstant $\Psi$ therefore
precludes $C^2$ regularity (Proposition~\ref{prop:rigidity}).}

In our smooth examples $Q_0$ takes only finitely many values on the
perfect set $K_0$, so $Q_0'|_{K_0}=0$. For fixed compatible $m$, the
map $s\mapsto\phi_s$ is locally Lipschitz in every $C^k$ norm,
including at $s=0$ (Proposition~\ref{prop:smooth-length-deformation}).
This deformation also applies to the invariant graph with a single
singular orbit (Proposition~\ref{prop:joint-example}). For
Theorem~\ref{th:main} we perturb the smooth map in a gap to remove the invariant circle
while preserving the dynamics on the Aubry--Mather set.}

\begingroup
\begin{theorem}[An Aubry--Mather Cantor set of prescribed projected length]\label{th:main}
Fix the irrational number $\alpha_*$ in \eqref{in:frequency}.
For every $0<s<1$, there is a $C^\infty$ exact positive twist map
$F_\phi$ of the form \eqref{in:map} on the open cylinder with no
essential invariant circle and with an Aubry--Mather Cantor set $M_s$
of rotation number $\alpha_*$. Its horizontal projection
$K_s=\pi_1(M_s)$ has length $s$, and
\[
 s\le\mathcal H^1(M_s)<\infty,\qquad \dim_H M_s=1.
\]
The same set $M_s$, with the same dynamics, is an Aubry--Mather set
in the interior of a compact annulus for a $C^\infty$ exact positive
twist diffeomorphism with invariant boundary circles.
\end{theorem}
\endgroup

{Let $\mathcal U(F)$ denote the union in Herman's question. For
either realization of Theorem~\ref{th:main}, the minimizing hull
constructed in Section~\ref{sec:thm-eight-finish} has associated
phase points dense in $M_s$. Thus $M_s\subset\mathcal U(F)$. Since
$M_s$ is a Lipschitz graph over a set of length $s>0$,
\[
 \dim_H\mathcal U(F)\ge \dim_H M_s=1 .
\]
This gives a negative answer to Problem~3.1.4. In particular $M_s$
is not uniformly hyperbolic \cite{MacKay87}.}

\begin{corollary}[Coexistence at the same rotation number]\label{cor:coexistence}
{The map in Theorem~\ref{th:main} may be chosen so that for each
irrational $\omega\in(0,1)$ it also has a uniformly hyperbolic,
topologically minimal Cantor set $\Lambda_\omega$, disjoint from
$M_s$, of rotation number $\omega$. Every orbit of $\Lambda_\omega$
admits a variation at one site that strictly lowers its two-edge
action. Every invariant probability $\eta$ on $\Lambda_\omega$
satisfies $A_S(\eta)>\beta_S(\omega)$, where $S$ generates the
chosen map. The same assertions hold for the compact-annulus realization
with its own generating function. In particular $M_s$ and
$\Lambda_{\alpha_*}$ have the same rotation number.}
\end{corollary}

\begingroup
\begin{remark}[Topological minimality and action minimization]\label{rem:coexistence}
For an area-preserving monotone twist map, Mather proved that when
an irrational angular rotation number lies in the interior of the twist interval and no invariant circle has that rotation number, uncountably many Denjoy minimal sets have that rotation number \cite{Mat85}. In
Corollary~\ref{cor:coexistence}, the two sets $M_s$ and
$\Lambda_{\alpha_*}$ are topologically minimal for the same map
and have the same rotation number. The latter set is uniformly
hyperbolic and projects into a single gap of $K_s$. A one-site
variation lowers the action on each of its orbits, while $M_s$ still
minimizes the action for the same map. Before the gap perturbation,
Proposition~\ref{prop:same-rotation} forces every compact minimal set
at $\alpha_*$ onto the invariant graph, where all orbits minimize.
\end{remark}
\endgroup

\paragraph*{Sketch proofs of Theorems~\ref{thm:main}--\ref{th:main}.}
\begin{itemize}
\item \emph{Two secants at zero exponent.}
For the circle diffeomorphism $\bar g$ of Avila and Fayad \cite{AF}, the fields $p_j=D\bar g^j(\theta)$ grow subexponentially. At selected phases we use the Wronskian of two solutions of
\eqref{eq:phase-jacobi}, with $\psi=D\bar g+D(\bar g^{-1})-2$, to construct a second normalized positive field with
\[
 q_1=p_1-\frac{1}{R^+(p)},\qquad
 R^+(p)=\sum_{j\ge0}\frac{1}{p_jp_{j+1}},
\]
where $R^+(p)$ is uniformly bounded. {Choose the phases to approach a point $\theta_\infty$ outside the union of their orbits} and write $\pi^{-1}(\{\theta_\infty\})=\{x_\infty\}$. The secants of $g$ across the corresponding gaps have a limiting slope strictly below $D\bar g(\theta_\infty)$. Every neighborhood of $x_\infty$ meets $K$ in positive length. Secants joining a differentiability point of $g$ in $K$ to a second point of $K$ give the limit $D\bar g(\theta_\infty)$.
\item \emph{A bounded vector at positive exponent.}
For Theorem~\ref{thm:positive}, take an almost Mathieu potential at its lowest spectral energy and choose the coupling so that the exponent is $\chi$. At one phase the positive solution obtained from finite ground states is bounded in both directions. Realization identifies $(p_j,p_{j+1}-p_j)$ with a tangent orbit. Its boundedness excludes uniform hyperbolicity, while the minimizing measure retains the prescribed exponents.

{A continuous invariant line would have exponent $\chi$ or
$-\chi$. Unique ergodicity would make its contraction uniform in one
time direction, which in dimension two is incompatible with the
bounded two-sided tangent orbit. Removing the gaps with $|j|\le N$
leaves a cover of the projected support by $2N+1$ arcs of total
length $O((1+\sqrt N)e^{-\sqrt N})$. This gives dimension zero.}
\item \emph{Prescribing the length of the projection.}
For the step multiplier of Section~\ref{sec:arith},
Lemma~\ref{lem:conformal} gives a probability $m$ satisfying
$m(\mathcal{R}(\mathcal{A}))=\int_{\mathcal{A}}\lambda\,dm$. The trace
$\Psi=\lambda+(\lambda\circ \mathcal{R}^{-1})^{-1}-2$ off the split phases gives
\eqref{eq:phase-measure-jacobi}. Proposition~\ref{prop:positive-placement}
{gives $(\pi_s)_*(\mathbf{1}_{K_s}\,dx)=s\,m$ for the
rotation factor $\pi_s$. Taking total masses gives $|K_s|_1=s$.
Since $M_s$ is the graph of a Lipschitz function over $K_s$, its
Hausdorff dimension is also one.}
\item \emph{Removing the circle and producing a nonminimizing set.}
{Add a nonnegative potential supported in one gap.} Its second derivative can force \eqref{eq:negative}, excluding every essential invariant circle, while the action on each edge of $M_s$ still attains equality in \eqref{eq:cal}.

For Corollary~\ref{cor:coexistence}, choose the new potential to be quadratic and strictly concave in a smaller interval. A contraction there codes orbits by their integer displacements. {Irrational rotation codings yield $\Lambda_\omega$}, and the negative second variation at a single site lowers the action along every coded orbit.
\end{itemize}

\paragraph{Organization of the paper.}
{{Section~\ref{sec:basics} relates calibration on an
invariant graph to Mather's $\alpha$- and $\beta$-functions. It derives
the Jacobi equation from the second variation and introduces the Green
bundles. Section~\ref{sec:hyperbolicity} recalls the Lyapunov
exponents of an invariant measure and uniform hyperbolicity of its
support.} The proof of
\hyperref[proof:jacobi-realization]{Theorem~\ref*{thm:realization}}
occupies Sections~\ref{sec:jacobi-gap-lengths}--\ref{sec:jacobi-graph-growth}.
We choose the lengths of the gaps, recover the prescribed coefficient
on the minimal set and compute derivative growth on the graph.
Section~\ref{app:jac-criteria} proves
\hyperref[app:jac-criteria]{Corollary~\ref*{cor:free-gaps}},
using the bounded positive solution constructed in
Appendix~\ref{app:jac-spectrum}.

Section~\ref{sec:secant-transport-proof} proves
\hyperref[sec:secant-transport-proof]{Theorem~\ref*{thm:denjoy-osc}}
by following the separation of two orbits. The comparison estimate in
Section~\ref{sec:wandering-proof} gives
\hyperref[sec:wandering-conclusion]{Theorem~\ref*{thm:wandering}}
in Section~\ref{sec:wandering-conclusion}.
Section~\ref{sec:arith} constructs the interval coordinates for the
examples. Section~\ref{sec:singular} proves
\hyperref[proof:single-orbit]{Theorem~\ref*{thm:smooth}} for a single
singular orbit and \hyperref[proof:finite-dimension]{Theorem~\ref*{thm:finite}}
for a singular set of prescribed dimension, followed by
\hyperref[proof:singular-secants]{Corollary~\ref*{cor:secants}} on
the one-sided limiting slopes.

Section~\ref{sec:zero} proves
\hyperref[sec:zero]{Theorem~\ref*{thm:main}} by exhibiting two
limiting secant lines in the minimizing support. Section~\ref{sec:positive}
proves \hyperref[sec:positive]{Theorem~\ref*{thm:positive}} using
the Jacobi equation with prescribed Lyapunov exponent from
Appendix~\ref{app:jac-spectrum}. Section~\ref{sec:positive-length-realization}
proves Proposition~\ref{prop:positive-placement} on changing projected
length, Proposition~\ref{prop:smooth-length-deformation} on the dependence
of the perturbation on that length, and Proposition~\ref{prop:phase-inverse}
on realizing a prescribed distribution.

The proof of \hyperref[proof:prescribed-length]{Theorem~\ref*{th:main}}
begins in Section~\ref{sec:placement}, where we construct the set of
positive projected length. Section~\ref{sec:thm-eight-finish} completes
the proof by removing the invariant circle and passing to a compact
annulus. Sections~\ref{sec:geometry} and~\ref{sec:herman-growth} prove
Proposition~\ref{prop:herman-additional} on regularity and derivative
growth. Section~\ref{sec:coexistence-proof} proves
\hyperref[sec:coexistence-proof]{Corollary~\ref*{cor:coexistence}} by
constructing a second minimal set at the same rotation number.
Appendix~\ref{app:frequencies} gives the additional rotation numbers
in Remark~\ref{rem:rotation-families}.}

\section{Graphs, action and the variational equation}\label{sec:basics}

\subsection{Circle dynamics}
We work with lifts. We denote an increasing circle
homeomorphism and its chosen lift by the same letter $g$, so that
$g(x+1)=g(x)+1$. All differences of points or iterates are taken on $\R$. The rotation number of the lift is
$\lim_{n\to\infty}(g^n(x)-x)/n$. A semiconjugacy to an irrational
rotation satisfies
\[
 \pi(x+1)=\pi(x)+1,\qquad \pi\circ g=\mathcal{R}_\alpha\circ\pi,
 \qquad \mathcal{R}_\alpha(t)=t+\alpha,
\]
with $\pi$ continuous and nondecreasing. Since $\pi-\Id$ is bounded,
$g^n(x)-x-n\alpha$ is bounded and the rotation number is $\alpha$.
The same notation is used for a semiconjugacy to an irrational circle
homeomorphism $\bar g$ conjugate to $\mathcal{R}_\alpha$.

On the lift, write $J_t=\pi^{-1}(\{t\})$. If $J_t$ has positive
length, its interior projects to a \emph{wandering interval} on the
circle, since its iterates are pairwise disjoint. The phases $t\bmod 1$
with $|J_t|>0$ form a countable set, since the corresponding disjoint
open arcs contain distinct rational points.

Suppose that at least one $J_t$ has positive length. The phases of all
such intervals are dense by minimality of the base. Let $K$ be the
complement of their interiors on the circle, and let $K_*$ consist of
the points represented by $x$ for which $J_{\pi(x)}=\{x\}$. Then
$K=\overline{K_*}$. Indeed, as $s$ tends to $t$ from the left or the
right through phases for which $J_s$ consists of a single point, that
point tends to $\min J_t$ or $\max J_t$, respectively.

Every nonempty closed invariant subset projects onto the whole base
and thus contains $K_*$ and its closure $K$. Since $K$ is invariant,
it is the unique minimal set. The same one-sided limits show that $K$
has no isolated points. Every open arc meeting $K$ meets the interior
of some $J_t$ with $|J_t|>0$. Hence $K$ is a Cantor set. We call this
circle dynamics \emph{Denjoy dynamics} \cite[Chap.~II]{Her79}.

The base is conjugate to an irrational rotation and thus has a unique
invariant probability, which is nonatomic. Every $g$-invariant
probability projects to this measure and gives zero mass to the union
of the intervals $J_t$ of positive length, since their phases form a
countable set. On the remaining phases $t$, the single point of $J_t$
depends measurably on $t$. Thus the projected measure determines the
$g$-invariant probability uniquely. Its support is contained in $K$
and, being closed, invariant and nonempty, contains $K$.

\subsection{Ordered insertion of intervals}
\begin{figure}[htbp]
\centering
\setlength{\unitlength}{1pt}%
\begin{picture}(282,88)
  % Two local pieces of the circle on which g acts.
  \put(10,66){\line(1,0){84}}
  \put(184,66){\line(1,0){88}}
  {\linethickness{1.4pt}%
   \put(28,66){\line(1,0){48}}
   \put(198,66){\line(1,0){60}}}
  \put(28,66){\circle*{3}}\put(76,66){\circle*{3}}
  \put(198,66){\circle*{3}}\put(258,66){\circle*{3}}
  \put(52,78){\makebox(0,0){$[P(\theta),P^+(\theta)]$}}
  \put(228,78){\makebox(0,0){$\pi^{-1}(\{\bar g(\theta)\})$}}
  \put(101,66){\vector(1,0){76}}
  \put(139,75){\makebox(0,0){$g$}}
  % The sides of each interval collapse to the same phase.
  \put(28,64){\line(2,-3){24}}\put(76,64){\line(-2,-3){24}}
  \put(198,64){\line(5,-6){30}}\put(258,64){\line(-5,-6){30}}
  \put(52,28){\vector(0,-1){6}}\put(228,28){\vector(0,-1){6}}
  \put(77,43){\makebox(0,0){$\pi$}}\put(256,43){\makebox(0,0){$\pi$}}
  \put(10,18){\line(1,0){84}}\put(184,18){\line(1,0){88}}
  \put(52,18){\circle*{3}}\put(228,18){\circle*{3}}
  \put(101,18){\vector(1,0){76}}
  \put(139,27){\makebox(0,0){$\bar g$}}
  \put(52,6){\makebox(0,0){$\theta$}}
  \put(228,6){\makebox(0,0){$\bar g(\theta)$}}
\end{picture}
\caption{The collapse map on two successive gaps. Their boundary points lie in $K$ and retain their order under $g$.}
\label{fig:collapse-gaps}
\end{figure}
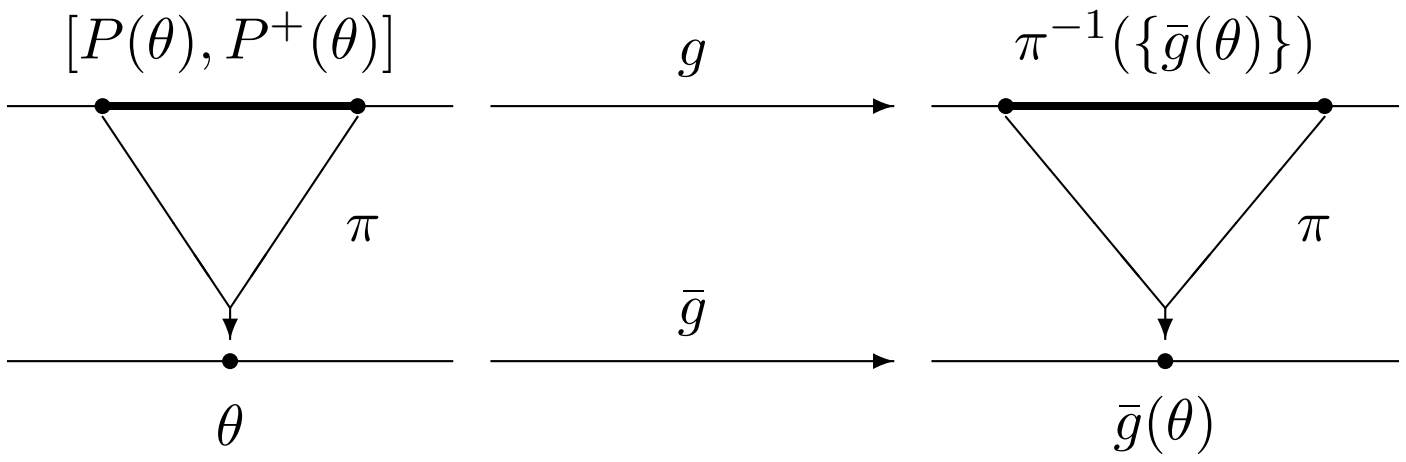

To insert the gaps, we prescribe a measure on the phase circle.
Its atoms specify the lengths of the inserted intervals, as in
Figure~\ref{fig:collapse-gaps}. Its nonatomic part determines the
horizontal length of the Cantor set that remains.
\begin{lemma}\label{lem:ordered-insertion}
Let $\nu$ be a probability of full support on the phase circle with
nonatomic part $\nu_c$. Suppose its atoms form a nonempty union of
orbits of a homeomorphism $\bar g$ conjugate to an irrational rotation.
Extend $\nu$ periodically to $\R$. Fix the value of $P$ at any one
phase and put
\begin{equation}\label{eq:insertion-cdf}
 P(t)-P(s)=\nu([s,t))\quad(s<t),\qquad
 P^+(t)=P(t)+\nu(\{t\}).
\end{equation}
There is a unique continuous nondecreasing collapse $\pi$ such that
$\pi^{-1}(\{t\})=J_t=[P(t),P^+(t)]$ on the lift. Let $K$ be the
complement on the circle of the interiors of these intervals. Then
\begin{equation}\label{eq:insertion-measures}
 \pi_*dx=\nu,\qquad \pi_*(\mathbf{1}_K\,dx)=\nu_c,\qquad
 |K\cap[x,y]|=\nu_c([\pi x,\pi y])\quad(x\le y).
\end{equation}
The pushforwards are on the circle and the last equality is on its
lift. Increasing homeomorphisms $J_t\to J_{\bar g(t)}$ for the phases
with $|J_t|>0$, chosen equivariantly under integer translation, extend uniquely
to an increasing circle lift $g$ satisfying $\pi g=\bar g\pi$. Its
unique minimal set is the Cantor set $K$, and its unique invariant
probability is $P_*m_{\bar g}$, where $m_{\bar g}$ is the invariant
probability of the base.
\end{lemma}
\begin{proof}
The distribution function $P$ is left continuous, has right limit
$P^+$ and commutes with unit translation. Full support gives
$P^+(s)<P(t)$ for $s<t$. For any horizontal coordinate $x$, the phase
$t=\sup\{s:P(s)\le x\}$ satisfies $P(t)\le x\le P^+(t)$. Thus the
intervals partition the line in phase order. Their index $\pi(x)$ is
nondecreasing, onto and therefore continuous. Changing the additive
constant of $P$ translates the horizontal coordinate.

The preimage of $[s,t)$ is $[P(s),P(t))$ and has length $\nu([s,t))$.
Subtracting the lengths of the intervals $J_u$ for the atoms
$u\in[s,t)$ leaves $\nu_c([s,t))$. This proves the pushforward identities on arcs
and hence on Borel sets. For $x\in J_s$, $y\in J_t$ with $x\le y$, replacing
$P(s),P(t)$ by $x,y$ gives the same length inside $K$. This gives the last
identity, also when $s=t$.

For a non-atom $t$, send the unique point of $J_t$ to the unique point
of $J_{\bar g(t)}$. Together with the prescribed maps this gives an increasing bijection of $\R$ commuting with unit
{translation, hence a circle lift $g$. The preceding subsection
identifies $K$ as the unique minimal set and gives unique ergodicity.
The gap maps take left ends to left ends, so $gP=P\bar g$. Thus
$P_*m_{\bar g}$ is the invariant probability. Replacing $P$ by $P^+$
gives the same probability, since they differ only on the countable
set of atoms of $\nu$.}
\end{proof}

\subsection{Invariant graphs and calibration}
Let $S(x,X)$ be a $C^2$ generating function invariant under simultaneous
integer translations. Its defining equations are
\[
 y=-S_1(x,X),\qquad Y=S_2(x,X).
\]
If $S_{12}<0$, the first equation determines $X$ locally and
$\partial X/\partial y=-1/S_{12}>0$. The map is a global cylinder
diffeomorphism if $X\mapsto-S_1(x,X)$ is onto $\R$ for each $x$ and
$x\mapsto S_2(x,X)$ is onto $\R$ for each $X$. Strict monotonicity gives
uniqueness in each direction.

For the family \eqref{in:map}, choose a periodic primitive $V$ of the
zero-mean perturbation $\phi$. Both range conditions follow from the
quadratic term of the generating function. The calibration below uses
only first derivatives of this function and applies also when $\phi$ is
Lipschitz. We have
\begin{equation}\label{eq:standard-S}
 S(x,X)=\tfrac12(X-x)^2+V(X),\qquad S_{12}=-1.
\end{equation}
The identity $Y\,dX-y\,dx=dS$ on the graph of the map gives exactness.
For $\phi\in C^1$, exterior differentiation gives preservation of
area. For Lipschitz $\phi$, preservation of Lebesgue area follows directly:
$(x,y)\mapsto(x+y,y)$ translates each horizontal circle and
$(X,y)\mapsto(X,y+\phi(X))$ translates each vertical line.
Fubini's theorem gives area preservation for both maps.

{\paragraph{Mather's action functions.}
Fix the lift of the twist map $F$ and write $(X,Y)=F(x,y)$ on
the cover. The displacement $d=X-x$ and the edge action $S(x,X)$
descend to the annulus. For an invariant probability $\nu$ for
which both are integrable, put
\[
 \rho(\nu)=\int(X-x)\,d\nu,\qquad A_S(\nu)=\int S(x,X)\,d\nu .
\]
Identify $H^1(\T;\R)$ with $\R$ by $c\mapsto c[dx]$. Mather's
functions for this generating function and lift are given by
\begin{equation}\label{eq:mather-functions}
 \beta_S(\omega)=\inf_{\rho(\nu)=\omega}A_S(\nu),\qquad
 \alpha_S(c)=-\inf_\nu\bigl(A_S(\nu)-c\rho(\nu)\bigr).
\end{equation}
{Both infima range over the invariant probabilities just specified.
In particular, mixtures are admissible, and both $A_S$ and $\rho$ are
affine in the measure. Set $\beta_S(\omega)=+\infty$ if no such
probability has mean rotation $\omega$.}
For the discrete action see Mather \cite[\S\S2--3]{Mat89}, and for
the sign convention and convex duality see \cite[Theorem~1,
pp.~178--179]{Mat91}. Taking the infimum first at fixed rotation gives
\[
 \alpha_S(c)=\sup_{\omega}\{c\omega-\beta_S(\omega)\}.
\]
Thus $c\in\partial\beta_S(\omega)$, the set of supporting slopes of
$\beta_S$ at $\omega$, exactly when $\alpha_S(c)+\beta_S(\omega)=c\omega$.
A measure $\nu$ with $A_S(\nu)=\beta_S(\rho(\nu))$ is action
minimizing at its rotation number. It is $c$-minimizing if
$A_S(\nu)-c\rho(\nu)=-\alpha_S(c)$.

For \eqref{eq:standard-S} the displacement is $y$. Since $V$ is
bounded, a uniform upper bound on either $A_S(\nu)$ or
$A_S(\nu)-c\rho(\nu)$ gives a uniform second-moment bound in $y$.
A minimizing sequence is therefore tight. Each weak limit is
invariant, uniform integrability preserves its mean rotation, and
lower semicontinuity of the action gives a minimum. On a compact
annulus the same conclusions follow from compactness and continuity.
In particular, in both cases the infima above are attained whenever
the class of competitors is nonempty.
Mixtures of invariant probabilities give convexity of $\beta_S$.
The same compactness argument with $\rho(\nu_n)\to\omega$ gives
lower semicontinuity. Hence in these settings
\[
 \beta_S(\omega)=\sup_{c\in\mathbb R}\{c\omega-\alpha_S(c)\}.
\]}

A lifted sequence $(x_j)_{j\in\Z}$ is
\emph{minimizing} if, for each $m<n$, it minimizes
$\sum_{j=m}^{n-1}S(x_j,x_{j+1})$ among all real chains $(z_m,\ldots,z_n)$
with $z_m=x_m$ and $z_n=x_n$. The phase point represented by its $j$th edge is
$(x_j,-S_1(x_j,x_{j+1}))$ modulo integer horizontal translation.
The sequence is \emph{ordered} if each of its translates $(x_{j+k}+l)_j$, $k,l\in\Z$, is everywhere above or everywhere below it, allowing equality.

{At an irrational rotation number the support of an ergodic
action-minimizing probability is an essential invariant circle or a
Cantor set. Its orbits are ordered and minimize the action on every
finite segment \cite{Mat82,Mat89}. In the Cantor case we call the
support $M$ an \emph{Aubry--Mather Cantor set} and $\pi_1(M)$ the
\emph{projected Aubry--Mather set}. A nonempty compact invariant set
is \emph{topologically minimal} if every orbit is dense in it.}

\begin{proposition}[Invariant graph formula and calibration]\label{in:herman}\label{prop:calibration}
Let $g$ be an increasing bi-Lipschitz circle lift and put
\begin{equation}\label{eq:basic}
 u=g-\Id,\qquad \phi=g+g^{-1}-2\Id .
\end{equation}
Then $u,\phi$ are periodic, $\int_\T\phi=0$, and
$F_\phi(\iota_u(x))=\iota_u(g(x))$. Conversely, for an invariant graph of $F_\phi$
take the induced lift $g(x)=x+u(x)$. If it is increasing, it satisfies
\eqref{eq:basic}.
{Put $U(x)=\int_0^x u(t)\,dt$ and $c=\int_0^1u(t)\,dt$. Then
\begin{equation}\label{eq:cal}
 S(x,X)+U(x)-U(X)\ge-\alpha_S(c),
 \qquad\text{with equality precisely when }X=g(x).
\end{equation}
All graph orbits minimize finite segments. The $c$-minimizing
probabilities are exactly the invariant probabilities supported on
the graph. If $\omega$ is its rotation number, then
$\alpha_S(c)+\beta_S(\omega)=c\omega$.}
\end{proposition}

\begin{proof}
Periodicity follows from the lift identity. Changing variables
$t=g(x)$ over a period and integrating $uu'=(u^2)'/2$ gives
\[
 \int_0^1(g^{-1}(t)-t)\,dt
 =-\int_0^1u(x)(1+u'(x))\,dx=-\int_0^1u(x)\,dx.
\]
The first coordinate on the graph is $x+u(x)=g(x)$. Invariance of
the second coordinate says $u(g(x))=u(x)+\phi(g(x))$, which is
equivalent to \eqref{eq:basic}.

Put $B(x,X)=S(x,X)+U(x)-U(X)$. Its $X$-derivative is
$g^{-1}(X)-x$ and vanishes only at its minimum $X=g(x)$.
We also have $B_1(x,g(x))=0$. The chain rule now gives
$\frac{d}{dx}B(x,g(x))=0$ wherever $g$ is differentiable. Since
$x\mapsto B(x,g(x))$ is locally Lipschitz, it is constant. {Denote this value by $b_0$ and integrate $B_2$} from $g(x)$ to $X$. If $L$ is a common Lipschitz constant for $g$ and $g^{-1}$, then
\[
 {B(x,X)-b_0=}\int_{g(x)}^X\bigl(g^{-1}(t)-x\bigr)\,dt
 \ \ge\ \frac{|X-g(x)|^2}{2L}.
\]
Indeed $|g^{-1}(t)-x|\ge |t-g(x)|/L$, and the sign of the integrand
agrees with the orientation of the integral.

For a chain $x_m,\dots,x_n$, the $U$-terms telescope. Hence
\[
 \sum_{j=m}^{n-1}S(x_j,x_{j+1})
 \ \ge\ {(n-m)b_0+U(x_n)-U(x_m)}.
\]
An orbit of $g$ attains this bound on every edge and therefore minimizes among all chains from $x_m$ to $x_n$ of the same length.

{Since $U(x)-cx$ is periodic and bounded, invariance gives
\[
 A_S(\nu)-c\rho(\nu)=\int B(x,X)\,d\nu\ge b_0 .
\]
The continuous function $B-b_0$ is nonnegative and vanishes precisely
on graph edges. Hence equality holds exactly for invariant
probabilities on the graph, and compactness supplies such a
probability. Thus $b_0=-\alpha_S(c)$. Every invariant probability
on the graph has mean rotation $\omega$. Indeed, invariance gives
$\int(g(x)-x)\,d\nu_x=\int (g^n(x)-x)/n\,d\nu_x$, where
$\nu_x$ is its horizontal projection, and the integrand tends
uniformly to $\omega$. Taking the minimum over $\rho(\nu)=\omega$
now gives $\beta_S(\omega)=c\omega-\alpha_S(c)$.}
\end{proof}

For any nondecreasing degree-one hull $v$, integration of
\eqref{eq:cal} with $(x,X)=(v(t),v(t+\alpha))$ gives
\begin{equation}\label{eq:hull}
 {\int_0^1 S(v(t),v(t+\alpha))\,dt\ge c\alpha-\alpha_S(c),}
\end{equation}
since $U(v(t))-ct$ is periodic. When $g$ has irrational
rotation number $\alpha$, the generalized inverse of its
collapse map to $\mathcal{R}_\alpha$, given on the lift by
$v(t)=\min\pi^{-1}(\{t\})$, satisfies $g(v(t))=v(t+\alpha)$ and
{{attains equality, with average action $\beta_S(\alpha)$.} In the Denjoy case $v$ takes values in $K$, and its
image contains $K_*$, the dense set of points with singleton phase
preimages. Hence the closure of the hull in phase space is
$\iota_u(K)$. The probability $(\iota_u\circ v)_*dt$, where $dt$ is
normalized Lebesgue measure on the phase circle, has this same support:
it is invariant by the hull identity, and the dynamics on $\iota_u(K)$
is minimal. Every edge of the full invariant graph is calibrated. }

\begingroup
\begin{lemma}[Calibration for a general generating function]\label{lem:general-calibration}
{Let $S\in C^2(\mathbb R^2)$ be invariant under simultaneous integer
translation, with $S_{12}<0$. Suppose the twist map generated by $S$
preserves the graph of a continuous function $u$. Let $g$ be the
induced increasing lift determined by $-S_1(x,g(x))=u(x)$.
For $U'=u$ and $c=\int_0^1u(x)\,dx$, inequality \eqref{eq:cal}
holds with this $S$, with equality precisely at $X=g(x)$.}
\end{lemma}
\endgroup
\begin{proof}
{Set $B(x,X)=S(x,X)+U(x)-U(X)$.}
The generating equations on the graph give
\[
 B_1(x,g(x))=0,\qquad
 B_2(x,X)=S_2(x,X)-S_2(g^{-1}(X),X).
\]
The latter has the sign of $g^{-1}(X)-x$, so $X=g(x)$ is the unique
minimum. To prove that $b(x)=B(x,g(x))$ is constant without
differentiating $g$, bound its increment by
\[
 B(x+h,g(x+h))-B(x,g(x+h))\le b(x+h)-b(x)
 \le B(x+h,g(x))-B(x,g(x)).
\]
Both outer increments are $o(|h|)$ by continuity of
$g$ and $B_1$ and the identity $B_1(x,g(x))=0$.
{Thus $b$ is constant. Integrating $B$ against any admissible
invariant probability cancels the periodic part of $U$ and gives
$A_S(\nu)-c\rho(\nu)\ge b$. Equality is attained by an invariant
probability on the compact graph, so $b=-\alpha_S(c)$.}
\end{proof}

\begin{proposition}[Minimal sets at the rotation number of a graph]\label{prop:same-rotation}
Suppose $F_\phi$ preserves an invariant Lipschitz graph $\Gamma$ with irrational rotation number $\alpha$. Every compact minimal invariant set carrying an invariant probability of mean rotation $\alpha$ is contained in $\Gamma$. All of its orbits are globally action minimizing.
\end{proposition}
\begin{proof}
Let $\pi$ be a nondecreasing
degree-one lift of the semiconjugacy to the irrational rotation, so $\pi(g(x))=\pi(x)+\alpha$ \cite[Chap.~II]{Her79}. A compact minimal set meeting $\Gamma$ is contained in it, since their intersection is closed and invariant. Suppose that a compact minimal set $C$ is disjoint from $\Gamma$. For $(X,Y)=F_\phi(x,y)$ one has
\[
 Y-u(X)=g^{-1}(X)-x,\qquad X-g(x)=y-u(x).
\]
These differences have the same sign because $g$ is increasing. Each side of the graph is invariant. By minimality, $C$ lies entirely on one side.

Suppose $C$ is above $\Gamma$.
Compactness gives $X-g(x)\ge\varepsilon>0$ on $C$. For an invariant
{probability $\nu$ on $C$ set $\delta_\pi(x,y)=\pi(X)-\pi(g(x))\ge0$.}
Since $\pi-\Id$ is periodic and $\pi(g(x))=\pi(x)+\alpha$,
\[
 {\int\delta_\pi\,d\nu=\rho(\nu)-\alpha} .
\]
{Minimality gives $C=\supp\nu$. At mean rotation $\alpha$ the preceding
integral vanishes, {so continuity and nonnegativity give $\delta_\pi=0$ on $C$.}
Consequently $\pi$ is constant on each lifted interval
$[g(x_j),x_{j+1}]$, with value $\pi(x_j)+\alpha=\pi(x_{j+1})$.
The phases of these intervals are distinct modulo one since $\alpha$
is irrational. Their projections therefore lie in disjoint phase
preimages, and each has length at least $\varepsilon$.}
Their lengths sum to at most one, a contradiction. {On the lower side the same argument uses $-\delta_\pi$.}
Calibration on $\Gamma$ gives the last assertion. In the Denjoy case its unique compact minimal subset is the graph over the recurrent Cantor set.
\end{proof}

\subsection{Jacobi fields}
{Assume $\phi\in C^1(\T)$ and write $\xi_j=g^j(x)$.
The second variation gives the Jacobi form
\cite[Lemma~3.1]{Ang88}, \cite[\S1]{BM04}.} In the family \eqref{in:map} the orbit equation and its linearization are
\begin{align}
 \xi_{j+1}+\xi_{j-1}&=2\xi_j+\phi(\xi_j),\label{sharp:orbit-equation}\\
 v_{j+1}+v_{j-1}&=(2+\phi'(\xi_j))v_j.\label{eq:Jacobi-main}
\end{align}
On the segment $m\le j\le n$, vary the configuration to $\xi_j+t v_j$
with $v_m=v_n=0$. From \eqref{eq:standard-S} the coefficient of $v_j$
in the first variation, for $m<j<n$, is
$2\xi_j-\xi_{j-1}-\xi_{j+1}+\phi(\xi_j)$.
The second derivative of the action at $t=0$ is
\[
 \sum_{j=m}^{n-1}(v_{j+1}-v_j)^2+
 \sum_{j=m+1}^{n-1}\phi'(\xi_j)v_j^2 .
\]
In particular it is nonnegative along every minimizing configuration.
We can also obtain the Jacobi equation directly from the derivative
of the map. If $(v_j,w_j)$ is transported by $DF_\phi$ along the
orbit, the two coordinates satisfy
\begin{equation}\label{eq:linearized-jacobi}
 w_j=v_{j+1}-v_j,\qquad w_j-w_{j-1}=\phi'(\xi_j)v_j.
\end{equation}
Thus every solution of \eqref{eq:Jacobi-main} gives a tangent orbit and
conversely. The fixed change of coordinates $(v,w)\mapsto(v+w,v)$
identifies this tangent action with the transfer matrices for the
pairs $(v_{j+1},v_j)$. The corresponding operator and its form are
\begin{align}
 (\mathcal J_xv)_j&=(2+\phi'(\xi_j))v_j-v_{j-1}-v_{j+1},\label{sharp:jacobi}\\
 \mathcal E_x(v)&=\langle\mathcal J_xv,v\rangle
 =\sum_{j\in\Z}\big((v_{j+1}-v_j)^2+\phi'(\xi_j)v_j^2\big).
 \label{sharp:quadratic-form}
\end{align}
For finitely supported $v$, expanding the squares gives
\[
 \sum_j(v_{j+1}-v_j)^2=2\sum_jv_j^2-2\sum_jv_jv_{j+1}.
\]
This gives \eqref{sharp:quadratic-form}. The bound
$|\mathcal E_x(v)|\le (4+\|\phi'\|_\infty)\|v\|_2^2$ extends the
identity by truncation to $\ell^2(\Z)$. In this notation a Jacobi field
satisfies $\mathcal J_xv=0$ at every $j\in\Z$ and may be unbounded.

\paragraph{{Green bundles.}}
{Let $F$ be an exact positive $C^1$ twist map and $z$ a nonisolated
point of a compact $F$-invariant ordered set $M$. Here $\pi_1$ is
injective on $M$ and a lift of $F$ preserves the horizontal order
on the lift of $M$. With $\mathcal V(z)=\ker D\pi_1(z)$, put
\begin{equation}\label{eq:green-definitions}
 G_k(z)=DF^k(F^{-k}z)\mathcal V(F^{-k}z),\qquad
 G_\pm(z)=\lim_{n\to\infty}G_{\pm n}(z).
\end{equation}
Thus $G_n(z)$ comes from the vertical at $F^{-n}z$ and $G_{-n}(z)$
from the vertical at $F^nz$. The limits are nonvertical lines,
invariant under $DF$. Write $s_\pm(z)$ for their slopes in the
$(x,y)$ coordinates, so that $G_\pm(z)=\mathbb R(1,s_\pm(z))$.
As $n$ increases, the slopes of $G_{-n}(z)$ increase to $s_-(z)$
and those of $G_n(z)$ decrease to $s_+(z)$.

The directions in the Bouligand paratingent cone $P_M(z)$ are the
limits of secant lines through pairs of distinct points of $M$ tending
to $z$. Every such direction has slope in $[s_-(z),s_+(z)]$
\cite[Proposition~1 and Theorem~6]{ArAnn11}. For an invariant graph
see also \cite[Propositions~6--7]{Ar09}. In particular, $G_-(z)=G_+(z)$
implies that all these secants tend to the common Green line.
For $M=\iota_u(E)$ as in Theorem~\ref{thm:denjoy-osc}\textup{(i)},
the slopes of the paratingent directions at $z=\iota_u(x)$ form
the set $\{d-1:d\in D_E(x)\}$.}

\subsection[Lyapunov exponents and hyperbolicity]{\texorpdfstring{{Lyapunov exponents and hyperbolicity}}{Lyapunov exponents and hyperbolicity}}\label{sec:hyperbolicity}
{Let $F$ be a $C^1$ area-preserving diffeomorphism of the annulus and
$\mu$ an ergodic $F$-invariant probability with compact support.
On this support $DF$ and $DF^{-1}$ are bounded, so the two-sided
multiplicative ergodic theorem applies \cite[\S4.1]{Viana14}. The
Lyapunov exponents of $\mu$, counted with multiplicity, are $-\chi$
and $\chi$, where
\[
 \chi=\lim_{n\to\infty}\frac{1}{n}\log\|DF^n(z)\|\ge0
 \qquad\text{for }\mu\text{-almost every }z .
\]
Their sum is zero because $|\det DF|=1$. When $\chi>0$, the measure
is \emph{hyperbolic}. At almost every $z$ there are two distinct
lines $E^s_\mu(z)$ and $E^u_\mu(z)$, measurable in $z$ and
$DF$-invariant, with
\[
 \lim_{n\to\pm\infty}\frac{1}{n}\log\|DF^n(z)v\|=
 \begin{cases}
  -\chi,&0\ne v\in E^s_\mu(z),\\
  \phantom{-}\chi,&0\ne v\in E^u_\mu(z).
 \end{cases}
\]
These are the stable and unstable Oseledets lines. The same theorem
applied to \eqref{eq:jacobi-exponent} gives $\pm L_{\bar g}(\psi)$
for the Jacobi equation.

A compact invariant set $Y$ is \emph{uniformly hyperbolic} if at every
$z\in Y$ the tangent plane splits into continuous $DF$-invariant
lines $E^s(z)\oplus E^u(z)$ and there are constants $C\ge1$ and
$0<\tau<1$ such that, for $n\ge0$ and $z\in Y$,
\[
 \|DF^n(z)|_{E^s(z)}\|\le C\tau^n,\qquad
 \|DF^{-n}(z)|_{E^u(z)}\|\le C\tau^n .
\]
The projections onto these lines are uniformly bounded on $Y$.
Consequently a vector with bounded forward iterates lies in $E^s$,
and one with bounded backward iterates lies in $E^u$.
A nonzero tangent vector bounded in both directions at a single
point of $Y$ therefore rules out uniform hyperbolicity.
Following Arnaud \cite[Theorem~4, p.~1576]{ArAnn11}, we call a
Mather measure \emph{nonuniformly hyperbolic} when its exponents
are nonzero and its support fails to be uniformly hyperbolic.
On an irrational Aubry--Mather set the Green bundles of a hyperbolic
Mather measure satisfy $G_-(z)=E^s_\mu(z)$ and $G_+(z)=E^u_\mu(z)$
at $\mu$-almost every $z$ \cite[Proposition~5, p.~1587]{ArAnn11}.}

\subsection{Dimension estimates}\label{sec:dimension-tools}
For $d>0$ and a set $E$, put
\[
 \mathcal H^d(E)=\lim_{\delta\downarrow0}
   \inf\left\{\sum_i(\diam U_i)^d:
        E\subset\bigcup_i U_i,\ \diam U_i\le\delta\right\},
\]
where the covers are countable. Its Hausdorff dimension is
$\dim_H E=\inf\{d>0:\mathcal H^d(E)=0\}$. With this normalization $\mathcal H^1$
is length on the line. An $L$-Lipschitz map multiplies each covering
diameter by at most $L$, and hence $\mathcal H^d$ by at most $L^d$.
Bi-Lipschitz maps therefore preserve Hausdorff dimension.

A countable union of $\mathcal H^d$-null sets is $\mathcal H^d$-null. Indeed,
for any $\varepsilon>0$, cover the $k$th set at cost below
$\varepsilon 2^{-k}$. For the lower bound, let $\nu$ be a probability
carried by $E\subset\T$. If $\nu(J)\le C|J|^d$ on all sufficiently
short intervals, then every cover by such intervals satisfies
\[
 1\le\sum_J\nu(J)\le C\sum_J|J|^d .
\]
Any set of sufficiently small diameter $r$ on the circle lies in
an arc of length at most $2r$. Applying the bound to such arcs gives
$\mathcal H^d(E)\ge (2^d C)^{-1}>0$, hence $\dim_H E\ge d$.

\section{Realization of the Jacobi equation}\label{sec:realize}

\phantomsection\label{proof:jacobi-realization}
\noindent\emph{Proof of Theorem~\ref{thm:realization}.}
We first use a positive solution {on each orbit in $\mathcal O$} to choose the
lengths of its gaps. We then define the circle map on these gaps so
that the derivative of $\phi$ has the prescribed values on $K$.
This identifies {the Lyapunov exponents of the minimizing measure}. Unique
ergodicity gives the growth estimate on the whole invariant graph.

\subsection{Gap lengths}\label{sec:jacobi-gap-lengths}
Choose one phase $\theta_{i,0}$ {on each orbit in $\mathcal O$}, write $\theta_{i,j}=\bar g^j\theta_{i,0}$, and choose a positive solution $p_{i,j}$ on that orbit. The index $i$ ranges over an initial segment of the positive integers, possibly infinite. Put $b_{i,j}=p_{i,j+1}/p_{i,j}$. Equation~\eqref{eq:phase-jacobi} gives
\begin{equation}\label{eq:data}
 b_{i,j}+ b_{i,j-1}^{-1}=2+\psi(\theta_{i,j}).
\end{equation}
Both terms on the left are positive. Applying \eqref{eq:data} at
$j$ and at $j+1$ therefore bounds $b_{i,j}$ and $b_{i,j}^{-1}$ by
$\|2+\psi\|_\infty$, uniformly in $i$ and $j$.

{The growth assumption gives
$C_i=\sup_{j\in\Z}p_{i,j}e^{-|j|/i}<\infty$ for each $i$.
Replacing $p_{i,j}$ by $p_{i,j}/C_i$ leaves all ratios $b_{i,j}$
unchanged and gives $p_{i,j}\le e^{|j|/i}$.} Then
\[
 U_m=\sup_{i,\,|j|\le m}\log^+p_{i,j}=o(m).
\]
Indeed, for fixed $I$ the indices $i\ge I$ contribute at most
$m/I$. The contribution of the finitely many indices $i<I$ is $o(m)$
by the growth hypothesis. Divide by $m$ and let $I\to\infty$.

Set
\[
 e_m=\sup_{k\ge m}\frac{U_k+\sqrt k}{k},\qquad
 B_m=\sum_{r=1}^m e_r .
\]
The tail suprema $e_m$ decrease to zero, and
$B_m\ge m e_m\ge U_m+\sqrt m$. There are at most $2m$ pairs
$(i,j)$ with $i+|j|=m$. Since $\sum_m 2m e^{-\sqrt m}<\infty$,
we may choose $c_\ell>0$ so that
\begin{equation}\label{eq:chosen-lengths}
 \ell_{i,j}=c_\ell p_{i,j} e^{-B_{i+|j|}},\qquad
 \sum_{i,j}\ell_{i,j}=1-\sigma,\qquad
 \ell_{i,j}\le c_\ell e^{-\sqrt{i+|j|}} .
\end{equation}
The length ratio differs from the prescribed derivative by a factor
\begin{equation}\label{eq:length-error}
 d_{i,j}=\frac{\ell_{i,j+1}}{b_{i,j}\ell_{i,j}}
 =\exp(B_{i+|j|}-B_{i+|j+1|})\longrightarrow1
 \quad(i+|j|\to\infty).
\end{equation}
In particular $d_{i,0}=e^{-e_{i+1}}\le1$.

\subsection{The circle map}
Apply Lemma~\ref{lem:ordered-insertion} to the probability
\[
 \nu=\sigma\,d\theta+\sum_{i,j}\ell_{i,j}\delta_{\theta_{i,j}}.
\]
Write $I_{i,j}=[P(\theta_{i,j}),P^+(\theta_{i,j})]$ for the inserted
intervals and $K$ for the residual Cantor set. The last identity in
\eqref{eq:insertion-measures} becomes
\begin{equation}\label{eq:pi-increments}
 \Leb(K\cap[x,x'])=\sigma\bigl(\pi(x')-\pi(x)\bigr)\qquad(x<x').
\end{equation}
Thus $\Leb(K)=\sigma$, and $\pi$ sends horizontal length on $K$ to
$\sigma\,d\theta$. The same projection sends the invariant probability
$P_*m_{\bar g}$ to $m_{\bar g}$, since $\pi P=\Id$.

On $I_{i,j}=[l,r]$, set $g(l)=\min I_{i,j+1}$ and integrate
\[
 Dg(x)=b_{i,j}\exp\!\left(t_{i,j}\eta\left(\frac{x-l}{r-l}\right)\right),\qquad
 \eta(s)=s(1-s),\qquad
 \int_0^1e^{t_{i,j}\eta(s)}\,ds=d_{i,j}.
\]
The integral is continuous and strictly increasing in $t$ because $\eta>0$ on $(0,1)$. Its limit at $-\infty$ is zero by dominated convergence, and its limit at $+\infty$ is infinite by restriction to $[1/4,3/4]$. Thus $t_{i,j}$ is well defined, bounded, and tends to zero as $i+|j|\to\infty$.

The normalization gives $g(r)=\max I_{i,j+1}$, and
$D^+g(l)=D^-g(r)=b_{i,j}$, where $D^+$ denotes the right derivative and $D^-$ the left derivative. In particular
\begin{equation}\label{eq:gap-limit}
 \sup_{\operatorname{int} I_{i,j}}|Dg-b_{i,j}|\longrightarrow0\qquad(i+|j|\to\infty).
\end{equation}

These maps extend by Lemma~\ref{lem:ordered-insertion} to an increasing lift $g$ semiconjugate to $\bar g$. It is bi-Lipschitz. Indeed, the derivatives on gaps are bounded above and away from zero. For $s<t$, the horizontal increment $P(t)-P(s)$ and its image increment $g(P(t))-g(P(s))$ are
\[
 \sigma(t-s)+\sum_{\theta_{i,j}\in[s,t)}\ell_{i,j},\qquad
 \sigma(\bar g(t)-\bar g(s))+\sum_{\theta_{i,j}\in[s,t)}\ell_{i,j+1},
\]
where the sums include {all lifts of the phases in $\mathcal O$ lying in} $[s,t)$.
Each atomic term is multiplied by $b_{i,j}d_{i,j}$, uniformly bounded
above and away from zero by \eqref{eq:data}--\eqref{eq:length-error}.
If $\sigma>0$, the ratio of the nonatomic terms lies between
$\min D\bar g$ and $\max D\bar g$. Adding the inequalities for the
individual terms gives the two Lipschitz bounds.

The bounds extend to every pair of points of $K$, since each such point
has the form $P(s)$ or $P^+(s)=\lim_{t\downarrow s}P(t)$. If a closed
interval meets $K$, subdivide it at the first and last points of $K$
that it contains. The outer pieces lie in the closures of gaps. An
interval disjoint from $K$ lies in a single gap.

\subsection{The derivative trace}
Define
\[
 H(x)=
 \begin{cases}
  \psi(\pi(x)), & x\in K,\\
  Dg(x)+D(g^{-1})(x)-2,& x\notin K.
 \end{cases}
\]
For $x\in\operatorname{int} I_{i,j}$, the point $g^{-1}(x)$ is in the
preceding gap, and $D(g^{-1})(x)=1/Dg(g^{-1}(x))$. By \eqref{eq:data}
the limits of $H$ from inside $I_{i,j}$ at $\min I_{i,j}$ and
$\max I_{i,j}$ both equal
$b_{i,j}+b_{i,j-1}^{-1}-2=\psi(\theta_{i,j})$.
Since $i+|j-1|\ge i+|j|-1$, estimate \eqref{eq:gap-limit} applies to
both gaps, and the derivatives of $g$ are bounded away from zero. Thus
\[
 \sup_{\operatorname{int} I_{i,j}}|H-\psi(\theta_{i,j})|\longrightarrow0 .
\]
{Consider a sequence tending to $x\in K$. Along $K$ the values of $H$
converge by continuity of $\psi\circ\pi$. A subsequence in a fixed
gap tends to one of its ends, where the one-sided limit was computed
above. For a subsequence in distinct gaps $I_{i,j}$, one has
$i+|j|\to\infty$, since only finitely many gaps have $i+|j|$ bounded.
The preceding uniform estimate and continuity of $\psi\circ\pi$ again
give $H\to\psi(\pi(x))$. This proves continuity.}

If $\sigma>0$, equation~\eqref{eq:pi-increments} writes $\pi$ as a constant plus the integral of $\mathbf{1}_K/\sigma$. Thus $\pi$ is Lipschitz and $D\pi=\mathbf{1}_K/\sigma$ almost everywhere. Remove from $K$ the null set where either $g$ or $g^{-1}$ fails to
be differentiable. Since $g^{\pm1}$ are Lipschitz and preserve $K$,
we may also remove the null set where $D\pi=1/\sigma$ fails at one of
$x,g(x),g^{-1}(x)$. The chain rule for
$\pi\circ g^{\pm1}=\bar g^{\pm1}\circ\pi$ then gives
\begin{equation}\label{eq:base-derivatives}
 D(g^{\pm1})(x)=D(\bar g^{\pm1})(\pi(x))\qquad\text{for almost every }x\in K .
\end{equation}
The hypothesis on $\psi$ now gives $Dg+D(g^{-1})-2=H$ almost everywhere on $K$ as well. When $\sigma=0$ the open gaps already have full length. In both cases the Lipschitz function $\phi=g+g^{-1}-2\Id$ has derivative $H$ almost everywhere. Absolute continuity and continuity of $H$ give $\phi\in C^1(\T)$ and \eqref{eq:trace}.

{By Proposition~\ref{prop:calibration}, $u=g-\Id$ gives an
invariant graph $\Gamma$ and every graph orbit is globally minimizing.
Its lifted configurations are ordered since $g^j$ preserves the order
of $x$ and $g^k(x)+l$ for all $j,k,l\in\mathbb Z$.
Lemma~\ref{lem:ordered-insertion} gives its unique invariant probability
$\mu=(\iota_u\circ P)_*m_{\bar g}$, with support $\mathcal M=\iota_u(K)$.
The lift semiconjugacy gives rotation number $\alpha$. For
$c=\int_0^1u(x)\,dx$, Proposition~\ref{prop:calibration} yields
\[
 A_S(\mu)=\beta_S(\alpha)=c\alpha-\alpha_S(c).
\]
Every minimizer at $\alpha$ thus attains the $c$-minimum and is
supported on $\Gamma$. Unique ergodicity gives uniqueness at fixed
rotation as well.
}\subsection{Growth on the complete graph}\label{sec:jacobi-graph-growth}
Put $T(v,w)=(v+w,v)$. At $\iota_u(x)$ the derivative of \eqref{in:map} gives
\[
 T\,DF_\phi(\iota_u(x))\,T^{-1}
 =\begin{pmatrix}2+\phi'(g(x))&-1\\1&0\end{pmatrix}.
\]
For $x\in K$, \eqref{eq:trace} identifies this matrix with
$A_{\psi}(\bar g(\pi(x)))$. Iteration gives the same conjugacy for
the $n$-step derivative, with initial phase $\bar g(\pi(x))$.
Conjugation by $T$ changes the logarithm of the norm by at most
$\log(\|T\|\|T^{-1}\|)$, independently of $n$. Since the initial
phase is distributed according to $m_{\bar g}$ under $\mu$, the
Lyapunov exponents of $\mu$ are $\pm L_{\bar g}(\psi)$.

\begingroup
\begin{lemma}[Uniform upper bound for a cocycle]\label{lem:uniform-cocycle}
Let $A$ be a continuous $\mathrm{SL}(2,\R)$ cocycle over a uniquely
ergodic homeomorphism $S$ of a compact metric space $X$. Write $m$
for its invariant probability, $b_n(x)=\log\|A^{(n)}(x)\|$ and $L$
for the upper Lyapunov exponent. Then
\begin{equation}\label{eq:uniform-upper}
 \lim_{n\to\infty}\frac1n\max b_n
 =\inf_{k\ge1}\frac1k\int b_k\,dm=L .
\end{equation}

\end{lemma}
\endgroup
\begin{proof}
{The subadditive ergodic theorem gives
$L=\inf_{k\ge1}k^{-1}\int b_k\,dm$. The functions $b_n$ are
continuous and subadditive, so Furman's uniform upper estimate
\cite[Theorem~1 and Corollary~2]{a-Furman} gives
$\limsup_n n^{-1}\max_X b_n\le L$. For the reverse bound,
$\max_X b_n\ge\int b_n\,dm\ge nL$ for every $n$.
}\end{proof}

{Apply Lemma~\ref{lem:uniform-cocycle}} to the derivative on the whole uniquely ergodic graph $\Gamma$. For the inverse iterates, $DF^{-n}(F^nz)=DF^n(z)^{-1}$, and the two singular values of a determinant-one matrix are reciprocal. Since $F^n(\Gamma)=\Gamma$, the two maxima agree for each $n$. This proves \eqref{eq:whole-graph-growth} and completes the proof of Theorem~\ref{thm:realization}.

\subsection{The spectral criterion and a regularity obstruction}\label{app:jac-criteria}

\begin{proof}[Proof of Corollary~\ref{cor:free-gaps}]
A bounded positive solution satisfies the growth hypothesis of
Theorem~\ref{thm:realization} on its orbit. Conversely, choose a lifted gap $(x,b)$ in a realization, and let $\ell_j$ denote
the length of its $j$th image. Disjointness gives
$\ell_j\to0$ as $|j|\to\infty$.

On the lift choose $y_k\downarrow x$ within the gap. Set
\[
 d_{k,j}=g^j(y_k)-g^j(x),\qquad
 M_k=\max_{j\in\Z}d_{k,j}=d_{k,n_k}.
\]
For each $k$, the bound $0<d_{k,j}\le\ell_j$ gives
$d_{k,j}\to0$ as $|j|\to\infty$, so the maximum is attained.
For fixed $N$, continuity of the finitely many iterates $g^j$,
$|j|\le N$, gives $\max_{|j|\le N} d_{k,j}\to0$ as $k\to\infty$.
Consequently $\limsup_{k\to\infty} M_k\le\sup_{|j|>N}\ell_j$.
Letting $N\to\infty$ gives $M_k\to0$.

The mean value theorem applied to the difference of the two orbit equations gives
\[
 d_{k,j+1}+d_{k,j-1}=(2+\phi'(t_{k,j}))d_{k,j},
 \qquad g^j(x)\le t_{k,j}\le g^j(x)+M_k .
\]
Uniform continuity of $\phi'$ and the trace identity at $g^j(x)\in K$ give $\phi'(t_{k,j})-\psi(\bar g^j\pi(x))\to0$ uniformly in $j$. Pass to a subsequence on which $\bar g^{n_k}\pi(x)\to\theta_*$ and $d_{k,n_k+j}/M_k\to p_j$ for each $j\in\Z$. The equation at $n_k+j$ gives \eqref{eq:phase-jacobi} at $\theta_*$. We have $p_0=1$ and $0\le p_j\le1$. A zero would force its two neighbors, and hence the whole solution, to vanish.

Let $d(\theta)$ be the infimum of $Q_{\psi,\theta}$ on finitely supported
unit vectors. Translating a test vector by one index gives
$d(\bar g\theta)=d(\theta)$. For two phases $\theta,\eta$, minimality
gives $n_k$ with $\bar g^{n_k}\theta\to\eta$. For every finitely supported unit vector $v$, continuity of the
finitely many potential terms gives
\[
 d(\theta)=d(\bar g^{n_k}\theta)\le Q_{\psi,\bar g^{n_k}\theta}(v)
 \longrightarrow Q_{\psi,\eta}(v).
\]
Taking the infimum over $v$ gives $d(\theta)\le d(\eta)$.
Interchanging the phases proves $d(\theta)=\delta_{\bar g}(\psi)$.

{Let $p$ be a bounded positive solution at $\theta$. For finitely
supported $v$, put $w_j=v_j/p_j$. Substituting
$(2+\psi(\bar g^j\theta))p_j=p_{j-1}+p_{j+1}$ in the diagonal
terms and collecting adjacent pairs gives
\[
 Q_{\psi,\theta}(v)=\sum_j p_jp_{j+1}(w_{j+1}-w_j)^2\ge0 .
\]
For $\eta_N(j)=\max(0,1-|j|/N)$ this gives}
\begin{equation}\label{eq:jac-cutoff}
 Q_{\psi,\theta}(\eta_Np)=
 \sum_j p_jp_{j+1}\bigl(\eta_N(j+1)-\eta_N(j)\bigr)^2
 \le 2\|p\|_\infty^2/N,\qquad \|\eta_Np\|_2\ge p_0 .
\end{equation}
Thus the bottom is zero. Conversely choose a conjugacy $h$ with $h\mathcal{R}_\alpha=\bar g h$. Each finite quotient for $(\bar g,\psi)$ at $h(t)$ equals that for $(\mathcal{R}_\alpha,\psi\circ h)$ at $t$. When their bottom is zero, Lemma~\ref{lem:positive-field} in Appendix~\ref{app:jac-spectrum} gives a bounded positive solution at a phase $t_*$ of the rotation. It solves the prescribed equation at $h(t_*)$.
\end{proof}

\begin{proposition}\label{prop:rigidity}
If $K_0\subset\T$ is a Cantor set and $f\in C^1(\T)$ takes equal values at the two ends of every complementary interval, then $f|_{K_0}$ is constant. In particular, a nonconstant trace potential $\psi$ in Theorem~\ref{thm:realization} forces $\phi\notin C^2(\T)$.
\end{proposition}
\begin{proof}
Fix $x\in K_0$. Since $K_0$ is perfect and nowhere dense, there
are complementary gaps $(a_n,b_n)$ with $a_n,b_n\to x$ in a local lift. On each gap,
Rolle's theorem gives a zero of $Df$. By continuity $Df(x)=0$.
To compare the values of $f$ at any two points of $K_0$, integrate
$Df$ along the interval between them on the lift. Its integral on
$K_0$ vanishes, and its integral on each intervening gap $(a,b)$ is
$f(b)-f(a)=0$. Thus $f|_{K_0}$ is
constant. Applying this implication to $f=\phi'$ and using
$\pi(K)=\T$ in \eqref{eq:trace} gives the last assertion.
\end{proof}

\section{Secant slopes on an invariant graph}\label{sec:secants}

\subsection{Proof of Theorem~\ref{thm:denjoy-osc}}\label{sec:secant-transport-proof}
{For part~\textup{(i)}, assume $\phi\in C^1(\T)$.}
Both $g$ and $g^{-1}$ are increasing. For $y<z$ their
increments are positive and, by $g+g^{-1}=2\Id+\phi$, their sum is
$2(z-y)+\phi(z)-\phi(y)$. Each increment is therefore at most
$L(z-y)$, where $L=2+\|\phi'\|_\infty$. To follow a chord under
iteration, we normalize the separation of the two lifted orbits by
their initial separation. For $y<z$ this gives
\[
 d_j(y,z)=\frac{g^j(z)-g^j(y)}{z-y},\qquad
 L^{-|j|}\le d_j(y,z)\le L^{|j|}.
\]
Subtracting \eqref{sharp:orbit-equation} for the two orbits gives
\[
 d_{j+1}+d_{j-1}=\left(2+
 \frac{\phi(g^j(z))-\phi(g^j(y))}{g^j(z)-g^j(y)}\right)d_j.
\]
If $y,z\to x$ and $d_1(y,z)\to s$, the coefficient tends to
$2+\phi'(x_j)$ for each $j$. Induction, first forward and then
backward from $d_0=1,d_1\to s$, gives $d_j\to P_j(s)\ge L^{-|j|}$.
{The secant slope of $g$ between $g^j(y)$ and $g^j(z)$ equals
$d_{j+1}(y,z)/d_j(y,z)$ and tends to $P_{j+1}(s)/P_j(s)$.} This gives one
inclusion in \eqref{eq:secant-transport}. For the reverse inclusion,
take two sequences of distinct points in $E$ tending to $x_j$ whose chord slopes converge. Applying $g^{-j}$ gives points in $E$ tending to $x$. Their chord slopes are bounded and have a convergent subsequence. Since $g^j$ preserves order, the same argument applies to
one-sided secants through $x$.

{If $x$ is isolated in $E$, all three sets of slopes in
\eqref{eq:secant-transport} are empty. Otherwise $D_E(x)$ is compact
and nonempty, by the bound on $d_1$. For each $j$, the recurrence
makes $P_j(s)$ affine in $s$. Its lower bound $L^{-|j|}$ on
$D_E(x)$ therefore holds throughout the convex hull.
For $s<t$ in this hull the Wronskian of $P(s),P(t)$ is constant in
$j$ and equals $P_0(s)P_1(t)-P_1(s)P_0(t)=t-s$. Thus
\[
 M_j(t)-M_j(s)=\frac{t-s}{P_j(t)P_j(s)}>0.
\]} Subtracting one gives the corresponding slopes of the chords of the
graph of $u$. If a regular embedded $C^1$ curve contains the graph
over $E$ near $x_j$, the line through any two distinct points of the graph
tends to the tangent line of the curve at $\iota_u(x_j)$ as both points approach $\iota_u(x_j)$. Indeed,
the difference quotient of a local parametrization is the average
of its derivative between the two parameter values. The derivative
is continuous and nonzero at the limiting point. This proves~\textup{(i)}.

{For part~\textup{(ii)}, use compatible local lifts of
$X_i=g^i\circ X_0$ and fix $j$. Restrict to a neighborhood of $t_*$
on which the three derivative formulas for $i=j-1,j,j+1$ hold.} {The same $H(h)$ applies to either sign of $h$, since reversing
the limits of integration changes the signs of both integrals in
the weighted average. The fundamental theorem of calculus gives}
\[
 X_i(t_*+h)-X_i(t_*)=
 \left(\int_{t_*}^{t_*+h}w(t)\,dt\right)
             \bigl(A_i+B_i H(h)\bigr)
 \qquad(i=j,j+1).
\]
The common integral is nonzero for $h\ne0$. Taking the quotient gives
\[
 \frac{g(X_j(t_*+h))-g(X_j(t_*))}{X_j(t_*+h)-X_j(t_*)}
 =\frac{A_{j+1}+B_{j+1}H(h)}{A_j+B_jH(h)} .
\]
The function $H(h)$ is continuous on each punctured half-interval and
takes values in $J$. For instance,
$H^+=\bigcap_{\delta>0}\overline{H((0,\delta))}$, with $\delta$ small
enough for the charts to be defined. Each closure is a nonempty compact
interval by continuity, so their intersection is again a nonempty
compact interval. The same argument applies on the left.

To determine when the limiting slopes are distinct, differentiate
the fractional linear function in the last quotient. We obtain
\[
 \frac{d}{ds}\left(\frac{A_{j+1}+B_{j+1}s}{A_j+B_js}\right)
 =\frac{A_jB_{j+1}-B_jA_{j+1}}{(A_j+B_js)^2}.
\]
The numerator is the discrete Wronskian of the two solutions $A,B$ of $v_{j+1}+v_{j-1}=b_jv_j$. Their independence
makes it nonzero, so the quotient is strictly monotone on $J$.
It maps each interval of accumulation values of $H$ onto the
corresponding interval of limiting slopes in \eqref{eq:chart-secants}.
Finally, $X_{j+1}'+X_{j-1}'=b_jX_j'$ a.e. on this neighborhood.
Integrating and using $X_{j\pm1}=g^{\pm1}\circ X_j$ yields
$g(v)+g^{-1}(v)=b_jv+\mathrm{const}$ near $x_j$. Equation
\eqref{eq:basic} gives the asserted slope of $\phi$.\qed

{The following consequence of Theorem~\ref{thm:denjoy-osc}
explains the minimality condition in Question~26 of \cite{FK18}.}

\begingroup
\begin{proposition}[Limiting slopes under minimal dynamics]\label{prop:minimal-secant-density}
Assume the hypotheses of Theorem~\ref{thm:denjoy-osc}\textup{(i)}
with $E=\T$, and suppose $g$ is minimal. Let $S$ be the set of
points $x$ for which $D_{\T}(x)$ contains two distinct slopes.
Then
\begin{equation}\label{eq:minimal-secant-density}
 u\notin C^1(\T)\quad\Longleftrightarrow\quad \overline S=\T .
\end{equation}
\end{proposition}
\endgroup

\begin{proof}
$D_{\T}(x)$ is a nonempty compact set since $g$ is Lipschitz.
If it is a singleton at every $x$, all two-point chord slopes near $x$
tend to $g'(x)$. For $x_n\to x$, choose $0<h_n<1/n$ so that the slope
from $x_n$ to $x_n+h_n$ differs from $g'(x_n)$ by at most $1/n$.
Both $x_n$ and $x_n+h_n$ tend to $x$, hence $g'(x_n)\to g'(x)$. Thus $u=g-\Id$
is $C^1$. Conversely, if $u$ is $C^1$, the mean value theorem gives a
single limiting slope at every point.

By \eqref{eq:secant-transport} and the strict monotonicity of
$M_j$, the set $S$ is invariant. If $S$ is nonempty, it contains a full orbit, which is dense by
minimality of $g$.
\end{proof}

\subsection[Green bundles and the Jacobi form]{\texorpdfstring{{Green bundles and the Jacobi form}}{Green bundles and the Jacobi form}}\label{pre:jacobi-fields}
{In this and the next subsection $g$ is an orientation-preserving
circle homeomorphism with $\phi=g+g^{-1}-2\Id\in C^1(\T)$, computed
on a lift. In particular both $g$ and $g^{-1}$ are Lipschitz.
For the Jacobi form \eqref{sharp:quadratic-form} define the point capacity}
\begin{equation}\label{sharp:delta}
 \Delta(x)=\inf\{\mathcal E_x(v):v_0=1,\ v\text{ finitely supported}\}.
\end{equation}
\begin{lemma}[Positive fields and capacity]\label{sharp:capacity}
Let $p$ be any positive Jacobi field at $x$ with $p_0=1$. Such fields
exist at every $x$. Write
\[
 R^+(p)=\sum_{j\ge0}(p_jp_{j+1})^{-1},\qquad
 R^-(p)=\sum_{j<0}(p_jp_{j+1})^{-1}.
\]
With $1/\infty=0$ one has
\begin{align}
 \Delta(x)&=1/R^+(p)+1/R^-(p),\label{sharp:two-resistances}\\
 \mathcal E_x(v)&\ge\Delta(x)v_0^2,\qquad v\in\ell^2(\Z;\R).
 \label{sharp:capacity-bound}
\end{align}
{At $z=\iota_u(x)$ the slopes of the Green bundles satisfy
\begin{equation}\label{eq:green-capacity}
 s_-(z)=p_1-1-1/R^+(p),\qquad
 s_+(z)=p_1-1+1/R^-(p),\qquad
 \Delta(x)=s_+(z)-s_-(z).
\end{equation}
The possible first entries $q_1$ of positive Jacobi fields with
$q_0=1$ fill $[1+s_-(z),1+s_+(z)]$. For the slopes realized by secants
in Theorem~\ref{thm:denjoy-osc}, this gives
$\operatorname{diam}D_E(x)\le\Delta(x)$.
The function $\Delta$ is upper semicontinuous. Wherever the two
Green bundles coincide, $u$ is strictly differentiable and its
derivative is their common slope $p_1-1$. In particular,}
\begin{equation}\label{sharp:singular-inclusion}
 N(u)\subset\{x:\Delta(x)>0\}.
\end{equation}
\end{lemma}
\begin{proof}
Take $E=\T$ in Theorem~\ref{thm:denjoy-osc}(i). The slopes are bounded,
so at least one is realized and its normalized field is positive.
For a finitely supported $v$, expansion of the squares and
$\mathcal J_xp=0$ give the ground state identity
\begin{equation}\label{sharp:positive-identity}
 \mathcal E_x(v)=\sum_j p_jp_{j+1}
 \left(\frac{v_{j+1}}{p_{j+1}}-\frac{v_j}{p_j}\right)^2.
\end{equation}
Indeed, on expanding the right-hand side the mixed terms are
$-2v_jv_{j+1}$ and the coefficient of $v_j^2$ is
$(p_{j+1}+p_{j-1})/p_j=2+\phi'(g^j x)$, as on the left.

With $v_0=1$ and $v_j=0$ for $|j|\ge n$, the two half-paths can be
minimized independently. On $[0,n]$ the successive increments of
$v_j/p_j$ sum to $-1$. Writing these increments as $a_j$ and $c_j=p_jp_{j+1}$ gives
\[
 1=\left(\sum_{j=0}^{n-1}a_j\right)^2
 \le \left(\sum_{j=0}^{n-1}c_ja_j^2\right)
      \left(\sum_{j=0}^{n-1}c_j^{-1}\right).
\]
Taking $a_j=-c_j^{-1}/\sum_{i=0}^{n-1}c_i^{-1}$ gives equality. The same computation on
$[-n,0]$, followed by $n\to\infty$, gives \eqref{sharp:two-resistances}.
For a finitely supported $v$ with $v_0\ne0$, apply the
definition of $\Delta(x)$ to $v/v_0$. If $v_0=0$, use the
nonnegativity in \eqref{sharp:positive-identity}. Truncating any
$v\in\ell^2$ preserves its zeroth entry and gives convergence of
$\mathcal E_x$ by boundedness of $\mathcal J_x$. This proves
\eqref{sharp:capacity-bound}.
For each finitely supported test sequence $v$, the map
$x\mapsto\mathcal E_x(v)$ is continuous. Taking the infimum over
the tests with $v_0=1$ gives upper semicontinuity of $\Delta$.

If $q$ is another normalized positive solution of \eqref{eq:Jacobi-main} along the same orbit, the constant Wronskian
$c=p_jq_{j+1}-q_jp_{j+1}$ gives successive increments of $q_j/p_j$
equal to $c/(p_jp_{j+1})$. Conversely these increments and $q_0=1$ determine a field with
$q_1=p_1+c$. The quotients remain positive at every finite index
precisely for $-1/R^+(p)\le c\le 1/R^-(p)$, since the finite
reciprocal sums strictly increase to their limits on either side.
{To identify the two extreme slopes in phase space, recall from
\eqref{eq:linearized-jacobi} that a normalized field $q$ represents
the tangent vector $(1,q_1-1)$. Membership in $G_{-n}(z)$ amounts
to $q_n=0$, and membership in $G_n(z)$ amounts to $q_{-n}=0$.
Summing the same Wronskian identity up to these indices gives the
respective slopes
\[
 p_1-1-\left(\sum_{j=0}^{n-1}(p_jp_{j+1})^{-1}\right)^{-1},
 \qquad
 p_1-1+\left(\sum_{j=-n}^{-1}(p_jp_{j+1})^{-1}\right)^{-1}.
\]
Letting $n\to\infty$ in \eqref{eq:green-definitions} proves
\eqref{eq:green-capacity}. Arnaud's paratingent estimate
\cite[Proposition~1]{ArAnn11} applied to the whole invariant graph
now gives strict differentiability when the two slopes agree and
hence \eqref{sharp:singular-inclusion}.}
\end{proof}

\subsection{Comparison on a wandering interval}\label{sec:wandering-proof}
Fix a lift of a wandering interval $I$ of $g$. On each lift $g^j$ is
increasing, so the pullback of length under $g^j$ assigns mass
$g^j(z)-g^j(x)$ to $[x,z]\subset I$. Summing these pullbacks gives the
finite nonatomic measure
\begin{equation}\label{sharp:orbit-measure}
 \nu_I(B)=\sum_{j\in\Z}|g^j(B)|,\qquad B\subset I\text{ Borel}.
\end{equation}
Since the intervals $g^j(I)$ are disjoint, $\nu_I(I)\le1$.
We also have $\nu_I(N(u)\cap I)=0$. Indeed, $N(u)$ is Borel since
in the Cauchy criterion for the difference quotients at $x$ one may,
by continuity, restrict to nonzero rational increments. Its Lebesgue
measure is zero by almost-everywhere differentiability of $u$.
Each $g^j$ is Lipschitz, so applying its Lipschitz bound to interval
covers shows that $g^j(N(u)\cap I)$ also has length zero.

\begin{proposition}[Comparison of two orbits]\label{sharp:upper}
Suppose $s>0$ and, for $a=g^j(x)$, $x\in N(u)\cap I$, $j\in\Z$, one has
\begin{equation}\label{sharp:orbit-hypothesis}
 \left|\frac{\phi'(a)+\phi'(a+h)}2-
 \frac{\phi(a+h)-\phi(a)}h\right|\le C h^s,\qquad 0<h\le1 .
\end{equation}
Then $\mathcal H^{2/(s+2)}(N(u)\cap I)=0$.
\end{proposition}
\begin{proof}
For $x<z$ in a lift of $I$ write $\xi_j=g^j(x)$, $\zeta_j=g^j(z)$,
$h_j=\zeta_j-\xi_j$. Then $\sum_jh_j=\nu_I([x,z])\le1$, so
$h\in\ell^2$. Subtracting the orbit equations gives
$h_{j+1}+h_{j-1}-2h_j=\phi(\zeta_j)-\phi(\xi_j)$. Inserting this
identity into \eqref{sharp:quadratic-form} and averaging the resulting
expressions at $x,z$ gives
\begin{equation}\label{sharp:two-orbit-identity}
 \frac{\mathcal E_x(h)+\mathcal E_z(h)}2
 =\sum_j h_j^2\left(\frac{\phi'(\xi_j)+\phi'(\zeta_j)}2
       -\frac{\phi(\zeta_j)-\phi(\xi_j)}{h_j}\right).
\end{equation}
Indeed $\sum(h_{j+1}-h_j)^2=2\sum h_j^2-2\sum h_jh_{j+1}$;
both sums converge absolutely because $h\in\ell^2$. Shifting indices
in one copy of the mixed sum gives the discrete integration by parts
used in \eqref{sharp:two-orbit-identity}. {Apply \eqref{sharp:capacity-bound} at both $x$ and $z$.
For $x\in N(u)\cap I$ and every $z>x$ in the lifted interval,
hypothesis \eqref{sharp:orbit-hypothesis} gives
\begin{equation}\label{sharp:key-estimate}
 \frac{\Delta(x)+\Delta(z)}2\,|z-x|^2
 \le C\sum_jh_j^{s+2}\le C\nu_I([x,z])^{s+2}.
\end{equation}
The last bound uses $h_j\ge0$ and $\sum_j h_j=\nu_I([x,z])$.}

Put $d=2/(s+2)$. On $E_\epsilon=I\cap N(u)\cap\{\Delta\ge\epsilon\}$,
\eqref{sharp:key-estimate} gives $\nu_I([x,x+h])\ge c_\epsilon h^d$
for $x\in E_\epsilon$ and $[x,x+h]\subset I$. Enclose $E_\epsilon$
in an open $O\subset I$ with $\nu_I(O)<\eta$. By the $5r$ covering
lemma, $E_\epsilon$ is covered by the fivefold enlargements of disjoint
intervals $B_i=B(x_i,r_i)\subset O$ with centres in $E_\epsilon$ and
$r_i<\delta$.

{Indeed, choose disjoint intervals greedily in successive dyadic
classes of radii. Every discarded interval meets a chosen one of at
least half its radius and lies in its fivefold enlargement. Applying
the one-sided lower bound on $[x_i,x_i+r_i/2]\subset B_i$ gives}
\[
 \sum_i (10r_i)^d\le C_\epsilon\sum_i\nu_I(B_i)\le C_\epsilon\eta.
\]
The fivefold enlargements cover $E_\epsilon$ and have diameter
less than $10\delta$. Letting $\delta\downarrow0$ and then
$\eta\downarrow0$ gives $\mathcal H^d(E_\epsilon)=0$.
Equation~\eqref{sharp:singular-inclusion} gives
$N(u)\cap I=\bigcup_{n\ge1}E_{1/n}$, and countable subadditivity
yields the assertion.
\end{proof}

\subsubsection[Proof of Theorem~\ref{thm:wandering}]{Proof of Theorem~\ref{thm:wandering}}\label{sec:wandering-conclusion}
For $1<r\le3$ set $f=\phi'$, $s=r-1$. Taylor's estimate gives
\begin{equation}\label{sharp:flat-taylor}
 |f(a+t)-P_a(t)|\le C_r|t|^s,\qquad |t|\le1,
\end{equation}
where $P_a(t)=f(a)$ if $s\le1$, and $P_a(t)=f(a)+f'(a)t$ otherwise.
The bound for integer $s$ follows from boundedness of the corresponding
derivative. For $P(t)=A+Bt$, both $(P(0)+P(h))/2$ and
$h^{-1}\int_0^hP(t)\,dt$ equal $A+Bh/2$.
Subtract $P_a$ inside the two averages in \eqref{sharp:orbit-hypothesis}.
The remainder vanishes at $0$, so their difference has modulus at most
\[
 C_r\left(\frac{h^s}{2}+\frac1h\int_0^h t^s\,dt\right)
 = C_r\left(\frac12+\frac1{s+1}\right)h^s .
\]
This proves \eqref{sharp:orbit-hypothesis} with $s=r-1$. For $r=1$ Rademacher's theorem suffices. Thus
\begin{equation}\label{sharp:upper-conclusion}
 \mathcal H^{2/(r+1)}(N(u)\cap I)=0,\qquad
 \dim_{\mathrm H}(N(u)\cap I)\le2/(r+1),\quad 1\le r\le3.
\end{equation}
This proves Theorem~\ref{thm:wandering}.

\begingroup
\begin{proposition}[The estimate at higher regularity]\label{prop:higher-order-bound}
Let $3<r<\infty$ and $\phi\in C^r(\T)$. Assume that $F_\phi$ preserves
a Lipschitz graph of $u$ and that the induced circle map $g$ is
orientation preserving. For every wandering interval $I$ of $g$,
\[
 \mathcal H^{1/2}(N(u)\cap I)=0.
\]
If, in addition,
\begin{equation}\label{sharp:affine-condition}
 \phi^{(k)}(g^j x)=0
 \quad(x\in N(u)\cap I,\ j\in\Z,\ 3\le k<r,\ k\in\Z),
\end{equation}
then $\mathcal H^{2/(r+1)}(N(u)\cap I)=0$.
\end{proposition}
\endgroup

\begin{proof}
Theorem~\ref{thm:wandering} at regularity three gives
$\mathcal H^{1/2}(N(u)\cap I)=0$. The term of order two in the
comparison of orbits can be read off exactly. For $f=\phi'$ two
integrations by parts give
\[
 \frac{f(a)+f(a+h)}2-\int_0^1 f(a+th)\,dt
   =\frac{h^2}{2}\int_0^1 t(1-t)\phi^{(3)}(a+th)\,dt .
\]
{Since $\int_0^1 t(1-t)\,dt=1/6$ and $\phi^{(3)}$ is uniformly
continuous, the trapezoidal error is $\phi^{(3)}(a)h^2/12+o(h^2)$ uniformly in $a$.
At a point where $\phi^{(3)}(a)\ne0$, this error cannot be
$O(h^{r-1})$ for $r>3$.}

{Under \eqref{sharp:affine-condition}, take $a$ to be a lift
of $g^jx$ with $x\in N(u)\cap I$.} Taylor's formula gives, uniformly in $a$,
\[
 |f(a+t)-f(a)-f'(a)t|\le C|t|^{r-1}\qquad(|t|\le1).
\]
For integral $r$, expand $f$ to order $r-2$ using its bounded
$(r-1)$st derivative. Otherwise expand to order $\lfloor r-1\rfloor$
using the H\"older continuity of the last derivative. In either
expansion all coefficients of degree at least two vanish by
\eqref{sharp:affine-condition}. The trapezoidal average integrates
affine functions exactly, hence its error is $O(|h|^{r-1})$.
Proposition~\ref{sharp:upper} now gives
$\mathcal H^{2/(r+1)}(N(u)\cap I)=0$.
\end{proof}

\addtocontents{toc}{\protect\columnbreak}
\section{Jacobi fields on the two jump orbits}\label{sec:arith}
Throughout Sections~\ref{sec:arith} and~\ref{sec:realization} we take
$\alpha=\alpha_*$ as in \eqref{in:frequency}. We use the returns of the
rotation and the maxima of a Jacobi solution to choose the lengths of
the intervals on the orbits of $0$ and $1/2$. The same choice enters the proof of Theorem~\ref{th:main}.
\subsection{Returns and maxima}\label{ar:return-subsection}
Let $\mathcal{R}_\alpha(\theta)=\theta+\alpha$ on $\T$. Starting with the
right-continuous function $\sigma=2\mathbf{1}_{[0,1/2)}-1$, we define
the multiplier $\lambda$, its Jacobi coefficient $\chi$, and the
normalized positive solution $U$ along the orbit of $0$ by
\begin{equation}\label{ar:fields}
 \lambda=e^\sigma,\qquad
 \chi(\theta)=\lambda(\theta)+\lambda(\theta-\alpha)^{-1}-2,
 \qquad U_0=1,\quad U_{j+1}=\lambda(j\alpha)U_j .
\end{equation}
Write $S_j=\log U_j$, $\theta_j=j\alpha$, and
$\widehat\theta_j=1/2+j\alpha$ modulo one. The two orbits are disjoint.
Since $\lambda(\theta+1/2)=\lambda(\theta)^{-1}$, their normalized
products are $U_j$ and $U_j^{-1}$. The jumps of $\chi$ lie in
$\{0,\alpha,1/2,1/2+\alpha\}$. Superscripts $+$ and $-$ denote
right and left limits.

Let $p_i/q_i$ be the convergents, with
$(p_{-1},q_{-1})=(1,0)$ and $(p_0,q_0)=(0,1)$. Put $Q_n=q_{2n}$.
Their numerators and denominators satisfy
\[
 p_{i+1}=a_{i+1}p_i+p_{i-1},\qquad q_{i+1}=a_{i+1}q_i+q_{i-1}.
\]
If $t=[a_{i+1};a_{i+2},\ldots]$, then
$\alpha=(p_it+p_{i-1})/(q_it+q_{i-1})$.
Since $p_{i-1}q_i-p_iq_{i-1}=(-1)^i$ and $t>a_{i+1}$, this gives
\begin{equation}\label{ar:convergents}
 0<(-1)^i(q_i\alpha-p_i)<1/q_{i+1}.
\end{equation}
All partial quotients in \eqref{in:frequency} are even.
The recurrence $q_{i+1}=a_{i+1}q_i+q_{i-1}$ therefore makes $Q_n$
odd and $q_{2n+1}$ even. From $q_{i+1}\le(a_{i+1}+1)q_i$ we obtain
\begin{equation}\label{ar:denominator-growth}
 \log Q_{n+1}=O(n\log(n+2)).
\end{equation}

\begin{lemma}[Products at returns]\label{ar:grid}
For every irrational $\alpha$, every $z\in\T$ and either choice of side,
the products $P_0=1$, $P_{j+1}=\lambda((z+j\alpha)^\pm)P_j$ satisfy
$e^{-4}\le P_{\pm q_i}\le e^4$.
When the odd-indexed partial quotients are even, $S_j\ge0$ for every $j\in\Z$.
\end{lemma}
\begin{proof}
Put $q=q_i$, $p=p_i$. The $q$ points $z+kp/q$, $0\le k<q$,
form a grid of spacing $1/q$. The number in either half circle (with
one end included) differs from $q/2$ by at most $1/2$. To pass to
$z+k\alpha$, move each grid point by $k(\alpha-p/q)$. These
displacements have the same sign and have magnitude less than $1/q$.

At most one point can cross each end of the half circle. A crossing at one end adds a point and a crossing at the other removes
one. The number of points in the half circle therefore changes by at most
one, whichever end of the half circle is included. Since
a sum of $q$ signs equals twice the count in the positive half minus
$q$, its absolute value is at most three, which gives the asserted
bound of four. For the backward product we apply the same estimate to the block
starting at $z-q\alpha$ and take its reciprocal.

For the positivity assertion, the half-interval criterion
\cite[Theorem~1]{BR} says that at least $j/2$ of the first $j$ points
$k\alpha$, $1\le k\le j$, lie in $[0,1/2)$ if the odd-indexed partial
quotients are even. Thus $\sum_{k=1}^j\sigma(k\alpha)\ge0$.
For $j>0$ irrationality gives $\sigma(-j\alpha)=-\sigma(j\alpha)$, so
\[
 S_j=1+\sum_{k=1}^{j-1}\sigma(k\alpha),\qquad
 S_{-j}=\sum_{k=1}^j\sigma(k\alpha)=S_{j+1}-1.
\]
\end{proof}

Set $M_n=\max_{0\le j<Q_{n+1}}S_j$ and choose $k_n$ with $S_{k_n}=M_n$ in that range.
\begin{lemma}[Maxima between returns]\label{ar:peaks}
For all sufficiently large $n$,
\begin{equation}\label{ar:increments}
 M_n-M_{n-1}\asymp n^4,\qquad M_n\asymp n^5,\qquad
 Q_n<k_n<Q_{n+1}<k_{n+1}.
\end{equation}
The distance from $k_n$ to either adjacent return is at least $M_n-4$,
and $|S_{-k_n}-M_n|\le2$.
\end{lemma}
\begin{proof}
Put $h=Q_n$, $H=q_{2n+1}$, $a=a_{2n+1}$, and
$\varepsilon=h\alpha-p_{2n}\in(0,1/H)$. Then
$H=ah+q_{2n-1}$ and $Q_{n+1}=2H+h$.
At time $lh+i$ the orbit point is
\[
 (lh+i)\alpha\equiv \frac{i p_{2n}}h+
                 \left(l+\frac ih\right)\varepsilon\pmod 1,
                 \qquad 0\le i<h .
\]
For $0\le l\le L=\lfloor a/8\rfloor$ the displacement from the rational
grid belongs to $[0,1/(2h))$. Since $h$ is odd, the grid has $(h+1)/2$
points in $[0,1/2)$ and its last point below $1/2$ is $1/2-1/(2h)$.
No point crosses either boundary. Each block thus has the signs of the
initial rational block and their sum is one.
Choosing $i<h$ with $S_i=M_{n-1}$ gives
$S_{Lh+i}=L+M_{n-1}$.

For $lh+i<2H+h$ one has $l\le2a+2$. Each complete block contributes
at most four by Lemma~\ref{ar:grid}. The remaining prefix differs
from the initial prefix only at grid points within $4/h$ of either
jump, since $l\varepsilon\le3/h$ for large $n$. At most eighteen signs
change, each by two. Consequently
\[
 \lfloor a/8\rfloor\le M_n-M_{n-1}\le 8a+44 .
\]
Summing proves the growth estimates. Since $M_n>M_{n-1}$, we have $k_n\ge h$. At both $Q_n$ and
$Q_{n+1}$ we have $|S_j|\le4$. As $|S_{j+1}-S_j|=1$, at least
$M_n-4$ steps separate $k_n$ from each of these returns. Reflection
$S_{-j}=S_{j+1}-1$ gives the last assertion.
\end{proof}

\begin{lemma}[Bounds on interpolation blocks]\label{ar:blocks}
For all sufficiently large $n$, on $J_n^+=[k_n,k_{n+1}]\cap\Z$ and $J_n^-=-J_n^+$,
$1\le U_j\le e^{M_{n+1}+2}$. Both the cardinality of each block
and its largest absolute index are at most $\exp(O(n\log(n+2)))$.
Each block contains the return $\pm Q_{n+1}$ and its neighbours,
where $e^{-5}\le U_j\le e^5$.
\end{lemma}
\begin{proof}
The bounds follow from \eqref{ar:denominator-growth},
Lemma~\ref{ar:peaks}, reflection and $|S_{j+1}-S_j|=1$.
\end{proof}

\subsection{Positive solutions and oscillating densities}\label{sec:oscillating-densities}
Fix a nonempty compact null set $E\subset[1/3,2/3]$. Over $\theta_j$
the interval has common parameter $t\in[0,1]$ and length coordinate
\begin{equation}\label{pf:length-coordinate}
 x_j(t)=\int_0^t\rho_j(v)\,dv,\qquad w_j=x_j(1),\qquad
 C_j(t)=\frac{\rho_{j+1}(t)+\rho_{j-1}(t)}{\rho_j(t)}-2 .
\end{equation}
The densities must satisfy two requirements. The lengths $w_j$ must
be summable, and the coefficient $C_j\circ x_j^{-1}$ must be smooth
even where the successive density ratios oscillate.

\begin{lemma}[Dirichlet interpolation]\label{pf:dirichlet}
For a positive sequence $A$, put
\[
 \psi_j^A=\frac{A_{j+1}+A_{j-1}}{A_j}-2,\qquad
 d_j=\frac{1}{A_jA_{j+1}},\qquad
 c(l,h)=\left(\sum_{l\le i<h}d_i\right)^{-1}.
\]
On $l<j<h$, the solution of
$z_{j+1}+z_{j-1}=(2+\psi_j^A)z_j$ with prescribed values at $l,h$ is
\begin{equation}\label{pf:density-interpolation}
 \frac{z_j}{A_j}=(1-\tau_j)\frac{z_l}{A_l}+\tau_j\frac{z_h}{A_h},
 \qquad \tau_j=c(l,h)\sum_{l\le i<j} d_i .
\end{equation}
It is positive for positive boundary values.
\end{lemma}
\begin{proof}
For $y_j=z_j/A_j$ one has
\begin{equation}\label{pf:flux}
 A_j\bigl(z_{j+1}+z_{j-1}-(2+\psi_j^A)z_j\bigr)
 =\frac{y_{j+1}-y_j}{d_j}-\frac{y_j-y_{j-1}}{d_{j-1}} .
\end{equation}
For a solution of the recurrence the two terms on the right are
equal. Denoting their common value by $J$, we obtain
$y_{i+1}-y_i=Jd_i$. Summation from $l$ to $h-1$ gives
$J=c(l,h)(y_h-y_l)$. Summation to $j-1$ now gives
\eqref{pf:density-interpolation}, a convex combination of the two
normalized boundary values.
\end{proof}

Set $L_0=0$, $L_{j+1}-L_j=(U_jU_{j+1})^{-1}$. Then $|L_j|\le |j|$.
The increments are bounded below at $\pm q_i$ by Lemma~\ref{ar:grid},
so $L_j\to\pm\infty$ in the respective directions. Thus among the
solutions $U_j(a+bL_j)$ for the coefficient $\chi(\theta_j)$, only
multiples of $U$ are positive on both half-lines. To obtain two independent positive solutions we modify the coefficient
at $j=0$. For this purpose set
\begin{equation}\label{pf:AT}
 A_j=U_j(1+|L_j|),\qquad
 W=\sum_{i\in\Z}(A_iA_{i+1})^{-1},\qquad
 T_j=W^{-1}\sum_{i<j}(A_iA_{i+1})^{-1}.
\end{equation}
Apply \eqref{pf:flux} with reference sequence $U$ and $z=A$.
The consecutive differences of $A_j/U_j=1+|L_j|$, divided by
$L_{j+1}-L_j$, equal $-1$ for $j<0$ and $1$ for $j\ge0$.
Thus the difference of the two fluxes vanishes except at $j=0$,
where it equals two. Since $U_0=A_0=1$, the coefficient becomes
\begin{equation}\label{pf:modified-coefficient}
 \psi_j^A=\chi(\theta_j)+2\mathbf{1}_{\{j=0\}} .
\end{equation}
The sums on the two half-lines telescope, since
\[
 \frac{1}{A_iA_{i+1}}=
 \begin{cases}
 (1+L_i)^{-1}-(1+L_{i+1})^{-1}, & i\ge0,\\
 (1-L_{i+1})^{-1}-(1-L_i)^{-1}, & i<0 .
 \end{cases}
\]
Hence
\begin{equation}\label{pf:T-explicit}
 W=2,\qquad T_j=\tfrac12(1+L_j/(1+|L_j|)),\qquad
 0<T_j<T_{j+1}<1 .
\end{equation}
{By \eqref{pf:flux}, $A$ and $AT$ solve the Jacobi equation with
coefficient $2+\psi_j^A$. Both are positive, and their Wronskian
$A_jA_{j+1}(T_{j+1}-T_j)=1/W$ is nonzero.}

Put $E_0=E\cup\{0,1\}$ and set $D=0$ on $E_0$.
On each component $(a,b)$ of $[0,1]\setminus E_0$, put
\[
 D(t)=\frac{(t-a)(b-t)}{b-a},\qquad
 \tfrac12\dist(t,E_0)\le D(t)\le\dist(t,E_0).
\]
The bound gives continuity across $E_0$. On each component $|D'|\le1$,
$D|D''|\le1$, and $D^{(i)}=0$ for $i\ge3$.

\begin{lemma}[Oscillating averages on a null set]\label{pf:oscillation}
For every nonempty compact null set $E\subset[1/3,2/3]$, there are
a bounded Borel function $\Theta:[0,1]\to[-1,1]$ and a sequence
$\delta_n\downarrow0$ such that $\Theta=0$ on $E_0$, $\Theta$ is
smooth on $[0,1]\setminus E_0$, and
\begin{equation}\label{pf:theta-weight}
 D^m|\Theta^{(m)}|\le C_m
 \qquad(m\ge0,\ D>0).
\end{equation}
The constants $C_m$ can be chosen independently of $E$ and of the
sequence $\delta_n$. Moreover,
\begin{equation}\label{pf:mean}
 \sup_{\substack{t_*\in E\\ \epsilon\in\{-1,1\}}}
 \left|\frac{2}{\delta_n}\int_0^{\delta_n/2}\Theta(t_*+\epsilon v)\,dv
       -(-1)^n\right|\le 2^{-n}.
\end{equation}
\end{lemma}
\begin{proof}
Fix a smooth function $\eta:[0,\infty)\to[0,1]$ equal to one on
$[0,1]$ and zero on $[2,\infty)$. Choose $0<\delta_1<1/6$ and
then choose recursively
\begin{equation}\label{pf:oscillation-scales}
 0<\delta_{n+1}<\frac{\delta_n}{4},\qquad
 \Leb\{D<2\delta_{n+1}\}
       \le 2^{-n-2}\delta_n.
\end{equation}
Such a choice is possible because $\{D=0\}=E_0$ has measure zero.
For $D(t)>0$, set
\begin{equation}\label{pf:theta-definition}
 \Theta(t):=1+2\sum_{n\ge1}(-1)^n
                         \eta\bigl(D(t)/\delta_n\bigr),
\end{equation}
and set $\Theta=0$ on $E_0$. The sum is locally finite off $E_0$.
It equals $(-1)^n$ when
$2\delta_{n+1}\le D\le\delta_n$. On
$\delta_n<D<2\delta_n$, it is a convex combination of
$(-1)^{n-1}$ and $(-1)^n$. Thus $|\Theta|\le1$.

The transition regions $\delta_n<D<2\delta_n$ are disjoint.
Thus at a point where $D>0$ at most one summand contributes to a
derivative of positive order. On that region $D\asymp\delta_n$,
so the chain rule and the bounds on the derivatives of $D$ give
\eqref{pf:theta-weight}.

For $0\le v\le\delta_n/2$ one has $D(t_*\pm v)\le v$, so the deviation
of the average from $(-1)^n$ is at most
$4\Leb\{D<2\delta_{n+1}\}/\delta_n$. This proves \eqref{pf:mean}.
\end{proof}

Let $U_j^-$ be the left-limit multiplier product at $\theta_0=0$,
normalized by $U_0^-=1$. The two products differ only in the step
at the origin, so $U_j^-/U_j=1$ for $j\le0$ and $e^{-2}$ for
$j\ge1$. Choose a smooth nonnegative partition of unity
$\eta_0,\eta_1,\eta_c$ with the respective functions equal to one
near $0,1,[1/3,2/3]$. Set
\begin{equation}\label{pf:raw}
 P_j=\eta_0U_j^-+\eta_1U_j+\eta_cA_j(1+T_j\Theta/4),
 \qquad H_j=P_j/A_j .
\end{equation}
For fixed $t$ the weights of $U^-,U,A,AT$ in $P_j$ are independent
of $j$. All four sequences satisfy the recurrence with coefficient
$\psi_j^A$ for $j\notin\{0,1\}$, so $P$ satisfies it there as well. Uniformly in $j$ one has
\begin{equation}\label{pf:H}
 c(1+|L_j|)^{-1}\le H_j\le C,\qquad
 D^m|H_j^{(m)}|\le C_m \quad (D>0).
\end{equation}
Indeed $U_j^-/A_j,U_j/A_j$ lie between $e^{-2}/(1+|L_j|)$ and one,
while $1+T_j\Theta/4\in[3/4,5/4]$. The derivatives satisfy
\eqref{pf:theta-weight}.

\subsection{Cutoffs and physical derivatives}\label{pf:cutoff-construction}
Choose a positive nonincreasing smooth function $Z$ on $[0,\infty)$
equal to one on $[0,1]$ and to $v^{-1}$ on $[2,\infty)$.
For $0<R\le1$ put $Z_R=Z(D/R)$. For any radii $R_n\downarrow0$ let
\begin{equation}\label{pf:radiusassumption}
 \Lambda_n=\max\{\log(R_{n-1}/R_n),\log(R_n/R_{n+1})\}.
\end{equation}
Choose $n_0$ so that $k_{n_0},Q_{n_0}>2$ and Lemmas~\ref{ar:peaks} and \ref{ar:blocks} apply.
Prescribe
\[
 \rho_j=P_j\quad (|j|<k_{n_0}),\qquad
 \rho_{\pm k_n}=P_{\pm k_n}Z_{R_n}\quad(n\ge n_0).
\]
We extend the densities between successive prescribed indices by
\eqref{pf:density-interpolation} with reference sequence $A$. For
each fixed block the boundary densities are bounded above and away
from zero. The interpolation formula gives the same property at each
fixed $j$ in the block, so $x_j$ is bi-Lipschitz. At every interior
index the recurrence gives
\begin{equation}\label{pf:block-coefficient}
 C_j=\chi(\theta_j).
\end{equation}

\paragraph*{Mass on a block.}
On $J=J_n^\pm$, \eqref{pf:AT} and Lemma~\ref{ar:blocks}
give $A_j\le\exp(M_{n+1}+O(n\log(n+2)))$. At $j=\pm k_n$ one has
$\log A_j=M_n+O(n\log(n+2))$. Write $l=\min J$ and $h=\max J$. By Lemma~\ref{ar:blocks} we can
choose adjacent indices $i,i+1$ in $J$ at the return so that
$U_i,U_{i+1}\le e^5$.
At these two indices $A_i\le e^5(1+|i|)$ and
$A_{i+1}\le e^5(1+|i+1|)$. Thus
$c(l,h)=(\sum_{l\le j<h}(A_jA_{j+1})^{-1})^{-1}\le A_iA_{i+1}$, and
\begin{equation}\label{pf:conductance}
 c(l,h)\le \exp(O(n\log(n+2))).
\end{equation}
At either end $i$ of $J$, \eqref{pf:H} and the monotonicity of $Z$ give
$\rho_i/A_i\le C Z_{R_n}$, since $R_{n+1}\le R_n$.
By \eqref{pf:density-interpolation} the same bound holds throughout
$J$. Integrating $\rho_j\le C A_j Z_{R_n}$ and summing over the block gives
\begin{equation}\label{pf:mass}
 \sum_{j\in J}w_j\le\exp(M_{n+1}+O(n\log(n+2)))\int_0^1Z_{R_n}(t)\,dt .
\end{equation}

\paragraph*{The three cutoffs at a prescribed index.}
Fix $j=\pm k_n$ with $n>n_0$. Let $l<j<h$ be the adjacent prescribed
indices and put $c_l=c(l,j)$ and $c_h=c(j,h)$. Write $Z_i^*$ for the
cutoff at $i$. At $j=k_n$ the three cutoffs, in order, are
$Z_{R_{n-1}},Z_{R_n},Z_{R_{n+1}}$. At $j=-k_n$ the order is reversed.
In both cases $Z_j^*=Z_{R_n}$.

For fixed $t$, put $Y_i=\rho_i(t)/A_i$. By
\eqref{pf:density-interpolation} the weighted increments on the two
blocks meeting at $j$ are
\[
 \frac{Y_{j+1}-Y_j}{d_j}=c_h(Y_h-Y_j),\qquad
 \frac{Y_j-Y_{j-1}}{d_{j-1}}=c_l(Y_j-Y_l).
\]
Subtracting the second increment from the first and using
\eqref{pf:flux} with $z_i=\rho_i(t)$ gives
\[
 A_j\rho_j(C_j-\chi(\theta_j))=c_l(Y_l-Y_j)+c_h(Y_h-Y_j).
\]
Here $\psi_j^A=\chi(\theta_j)$ since $j\ne0$. {For each fixed $t$, the sequence $P_i(t)$ satisfies the uncut
recurrence at every $l<i<h$: the interval $[l,h]$ lies entirely on
one side of $\{0,1\}$. By \eqref{pf:flux},
$(H_{i+1}-H_i)/d_i$ is therefore constant for $l\le i<h$.
Summing the increments on $[l,j]$ and $[j,h]$ gives}
\[
 c_l(H_l-H_j)+c_h(H_h-H_j)=0.
\]
At $i=l,j,h$ we have $Y_i=H_i Z_i^*$. Subtracting $Z_j^*$ times the
identity for $H$ eliminates the terms in $H_jZ_j^*$ and gives
\[
 A_j\rho_j(C_j-\chi(\theta_j))
    =c_lH_l(Z_l^*-Z_j^*)+c_hH_h(Z_h^*-Z_j^*).
\]
Since $\rho_j=A_jH_jZ_j^*$, we obtain
\begin{equation}\label{pf:nodeidentity}
 E_j:=C_j-\chi(\theta_j)
 =A_j^{-2}\sum_{i\in\{l,h\}}c_i\frac{H_i}{H_j}
       \left(\frac{Z_i^*}{Z_j^*}-1\right).
\end{equation}
In particular $E_j=0$ on $D\le R_{n+1}$, where all three cutoffs
equal one. For $D\ge2R_{n-1}$ each cutoff is its radius divided by
$D$. The ratios in \eqref{pf:nodeidentity} can therefore differ from
one even outside the transition intervals.

\paragraph*{Derivatives in the parameter.}
To estimate the derivatives of the cutoff ratios, fix $t$ with
$D(t)>0$. For an integer $m\ge0$ we use the pointwise bound
\[
 [f]_{m,D}=\sum_{q=0}^mD(t)^q|f^{(q)}(t)|,\qquad
 [fg]_{m,D}\le C_m[f]_{m,D}[g]_{m,D}.
\]
The inequality follows from the product rule. For $F=Z$ or $F=1/Z$ the
explicit formulas on $[0,1]$ and $[2,\infty)$ and positivity on $[1,2]$
give $v^p|F^{(p)}(v)|\le C_p F(v)$. A term of the $q$th derivative
of $F(D/R)$, for $q\ge1$, is a numerical multiple of
\[
 R^{-p}F^{(p)}(D/R)\prod_{\nu=1}^{p}D^{(i_\nu)},
 \qquad i_\nu\ge1,\qquad \sum_{\nu=1}^p i_\nu=q .
\]
Since $D^{i-1}|D^{(i)}|\le C_i$ on each component of $\{D>0\}$,
multiplication by $D^q$ bounds this term by
$C_q(D/R)^p|F^{(p)}(D/R)|$. Thus
$[Z_R^{\pm1}]_{m,D}\le C_m Z_R^{\pm1}$ uniformly in $R$.
Moreover $Z_R\asymp\min(1,R/D)$ there. For $R'\in\{R_{n-1},R_{n+1}\}$ the product estimate gives
\[
 \left[\frac{Z_{R'}}{Z_{R_n}}-1\right]_{m,D}
 \le 1+C_m\frac{Z_{R'}}{Z_{R_n}}
 \le C'_m\max(1,R'/R_n)\le C'_m\frac{R_{n-1}}{R_n}.
\]
The radius ratio occurs to the first power at every fixed derivative order.

It remains to bound $H_j^{-1}$ in the same norm. Differentiating
$H_jH_j^{-1}=1$ to order $q\ge1$ gives
\[
 D^q|(H_j^{-1})^{(q)}|
 \le H_j^{-1}\sum_{p=1}^q\binom qp
       D^p|H_j^{(p)}|\,D^{q-p}|(H_j^{-1})^{(q-p)}|.
\]
Starting from $H_j^{-1}\le C(1+|L_j|)$, induction using \eqref{pf:H}
gives $[H_j^{-1}]_{m,D}\le C_m(1+|L_j|)^{m+1}$.
Inserting this bound and $[H_i]_{m,D}\le C_m$ into
\eqref{pf:nodeidentity} yields
\[
 [E_j]_{m,D}\le C_m A_j^{-2}(c_l+c_h)(1+|L_j|)^{m+1}
                      \frac{R_{n-1}}{R_n}.
\]
Here $A_j\ge U_j\ge e^{M_n-2}$, $|L_j|\le|j|$, and
$\log(1+|j|)=O(n\log(n+2))$. Apply \eqref{pf:conductance} on both
adjacent blocks and use $R_{n-1}/R_n\le e^{\Lambda_n}$.
For the inverse density the product rule gives
$[\rho_j^{-1}]_{m,D}\le C_m A_j^{-1}Z_{R_n}^{-1}(1+|L_j|)^{m+1}$.
Since $A_j^{-1}Z_{R_n}^{-1}=H_j/\rho_j$ and $H_j\le C$, the resulting
bounds are
\begin{align*}
 [E_j]_{m,D}
 &\le \exp\bigl(-2M_n+\Lambda_n+O_m(n\log(n+2))\bigr),\\
 [\rho_j^{-1}]_{m,D}
 &\le \rho_j^{-1}\exp\bigl(O_m(n\log(n+2))\bigr).
\end{align*}

\paragraph*{Derivatives in the length coordinate.}
Write $e_j(x_j(t))=E_j(t)$. On $D\ge R_{n+1}$ we have
$D Z_{R_n}\ge c\min(D,R_n)\ge cR_{n+1}$. Also
$A_j=U_j(1+|L_j|)$ and \eqref{pf:H} gives $A_jH_j\ge c U_j$.
Lemma~\ref{ar:peaks} gives $U_{\pm k_n}\ge e^{M_n-2}$. Consequently
\[
 \rho_j(t)D(t)=A_jH_j(t)Z_{R_n}(t)D(t)
       \ge c e^{M_n}R_{n+1}\qquad(D(t)\ge R_{n+1}).
\]
On each component of $\{D>0\}$,
\[
 \partial_{x_j}=\rho_j^{-1}\partial_t,\qquad
 e_j''(x_j(t))=\rho_j^{-2}E_j''-\rho_j^{-3}\rho_j'E_j'.
\]
In general, $(\rho_j^{-1}\partial_t)^m E_j$ is a sum of constant
multiples of
\[
 E_j^{(a_0)}\prod_{\nu=1}^{m}\partial_t^{a_\nu}(\rho_j^{-1}),
 \qquad a_\nu\ge0,\qquad a_0+\cdots+a_m=m .
\]
Indeed each application of $\rho_j^{-1}\partial_t$ differentiates one
factor and adds one inverse density. The two weighted bounds above
contribute $D^{-a_0-\cdots-a_m}\rho_j^{-m}=(\rho_jD)^{-m}$.
Using the lower bound on $\rho_jD$ now yields, for both signs,
\begin{equation}\label{pf:physical}
 \|e_{\pm k_n}^{(m)}\|_\infty
 \le \exp\bigl(-2M_n+\Lambda_n+O_m(n\log(n+2))\bigr)
              (e^{M_n}R_{n+1})^{-m},\qquad m\ge0 .
\end{equation}
For fixed $j$ the support lies in the compact set
$x_j(\{D\ge R_{n+1}\})\subset(0,w_j)\setminus x_j(E)$.
The density is smooth and positive near this set. On its complement
$e_j$ vanishes, so extension by zero gives a smooth function on $\R$.
The constants in \eqref{pf:physical} are uniform in $n$, the sign of
$j$ and the component of $\{D>0\}$ for each fixed $m$.

For a singleton $E$, write $R_n=e^{-M_n-h_n}$, $h_n>0$, and
$\Delta M_n=M_{n+1}-M_n$. Since $D$ is comparable to the distance
to the three points of $E_0$, $|\{D<v\}|\le Cv$. The region $D<R$
and each shell $2^iR\le D<2^{i+1}R$ contribute at most $CR$ to
$\int_0^1 Z_R\,dt$. Thus this integral is at most $CR(1+|\log R|)$.
Equations~\eqref{pf:mass} and~\eqref{pf:physical} now read
\begin{align*}
 \sum_{j\in J_n^\pm} w_j
 &\le (1+M_n+h_n)
       \exp\!\bigl(-h_n+\Delta M_n+O(n\log(n+2))\bigr),\\
 \|e_{\pm k_n}^{(m)}\|_\infty
 &\le \exp\!\bigl(-2M_n+\Lambda_n+m(\Delta M_n+h_{n+1})
                         +O_m(n\log(n+2))\bigr).
\end{align*}
The factor in the second line comes from
$e^{M_n}R_{n+1}=e^{-\Delta M_n-h_{n+1}}$. In
Section~\ref{sec:scales} we choose $h_n$ so that the first bound is
summable in $n$ and the second tends to zero for every fixed $m$.

Fix $j$ and consider the nodes used to determine $\rho_{j-1},\rho_j$
and $\rho_{j+1}$ by \eqref{pf:density-interpolation}. There are
finitely many such nodes. On $\{D<\varepsilon_j\}$ all their cutoffs
equal one if $\varepsilon_j>0$ is chosen smaller than the radii used
at these nodes. Each block interior avoids the two exceptional indices
$0,1$. Thus $P$ satisfies the same recurrence there and has the same
boundary values. Uniqueness in Lemma~\ref{pf:dirichlet} gives
$\rho_i=P_i$ for $i=j-1,j,j+1$ on this neighborhood of $E_0$.

Near $E$ these three densities are mixtures of $A$ and $AT$ with
coefficients independent of $i$, so $C_j=\psi_j^A$ even for $j=0,1$.
Near $0$ and $1$ they equal $U_i^-$ and $U_i$, respectively, giving
the corresponding one-sided values of $\chi$. Elsewhere the densities
are smooth and positive, so $x_j$ has a smooth local inverse there.
This proves smoothness of $C_j\circ x_j^{-1}$ at every fixed index.

\begin{figure}[htbp]
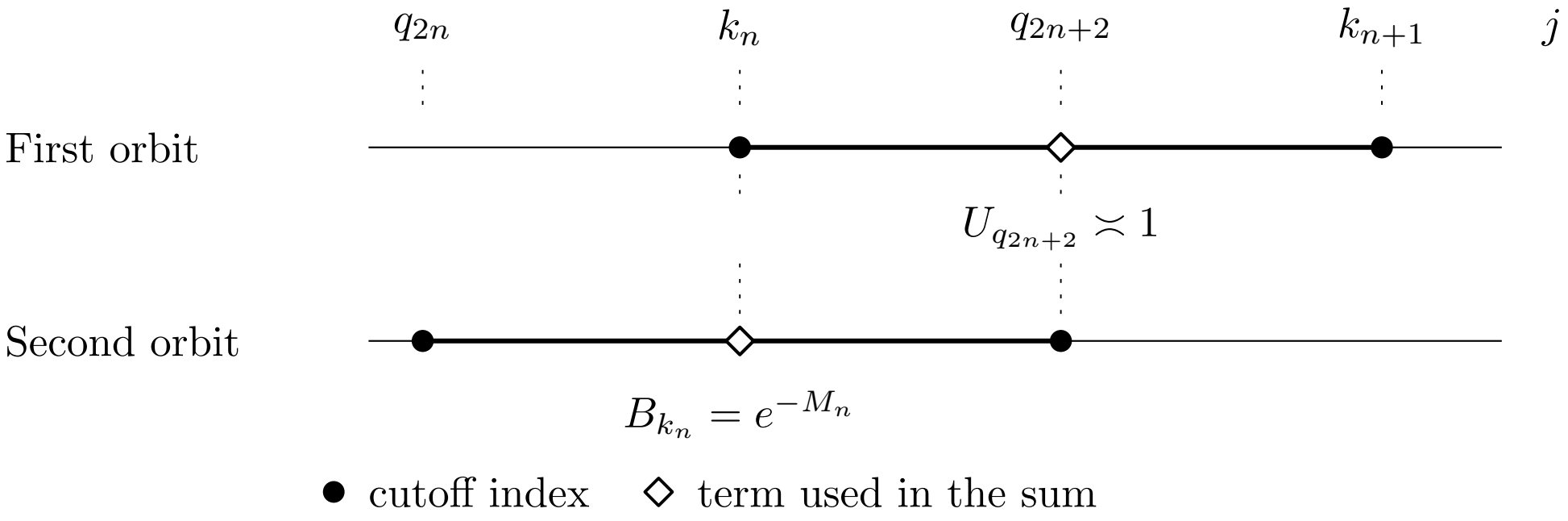

\centering\SinaiNodesBW
\caption{The two sets of interpolation indices. A return bounds the conductance on a first-orbit block, and a maximum bounds it on a second-orbit block.}
\label{fig:two-orbit-blocks}
\end{figure}

\paragraph{The second orbit.}\label{sec:reciprocal}
On the orbit of $1/2$ the positive solution is $B_j=U_j^{-1}$, and
its left limit is $B_j^-=(U_j^-)^{-1}$. We now prescribe the densities
at the returns $\pm Q_n$. Each intervening block contains a maximum
of $U$, as shown in Figure~\ref{fig:two-orbit-blocks}. With a smooth $\vartheta$
equal to one near zero and zero near one, $0\le\vartheta\le1$, put
\[
 \widehat P_j=\vartheta B_j^-+(1-\vartheta)B_j,\quad
 \widehat H_j=\widehat P_j/B_j,\quad
 \widehat D(t)=t(1-t),\quad \widehat R_n=e^{-\sqrt{M_n}}.
\]
Here $B_j\le1$, and $B_j^-/B_j$ equals one for $j\le0$ and $e^2$ for
$j\ge1$. All derivatives of $\widehat H_j^{\pm1}$ are uniformly bounded.
Prescribe $\widehat\rho_j=\widehat P_j$ at $|j|<Q_{n_0}$ and
$\widehat\rho_{\pm Q_n}=\widehat P_{\pm Q_n}Z(\widehat D/\widehat R_n)$
at the remaining prescribed indices. Interpolate with reference $B$.
Use hats on $x_j,w_j,C_j,e_j$ for these data, with
$\widehat e_j=(\widehat C_j-\chi(\widehat\theta_j))\circ\widehat x_j^{-1}$.
The one-sided boundary coefficients agree with $\chi(\widehat\theta_j^\pm)$.

For $\widehat J=[Q_n,Q_{n+1}]\cap\Z$ or its reflection,
$\int_0^1 Z(\widehat D/R)\,dt\le CR(1+|\log R|)$, by integration
over $\min(t,1-t)\lessgtr R$. Convexity gives
\begin{equation}\label{pf:recipmass}
 \sum_{j\in\widehat J}\widehat w_j
 \le \exp(O(n\log(n+2)))\widehat R_n(1+|\log\widehat R_n|)
 \le e^{-cn^{5/2}} .
\end{equation}
Take $i=k_n$ on the positive block and $i=-k_n$ on its reflection.
Both $i$ and $i+1$ are in the block by the distance estimate of
Lemma~\ref{ar:peaks}. Since $S_{-k_n}\ge M_n-2$ and
$|S_{i+1}-S_i|=1$, both $U_i$ and $U_{i+1}$ are at least $e^{M_n-3}$. The conductance across it for $B$
is at most $B_iB_{i+1}\le Ce^{-2M_n}$.

At $j=\pm Q_n$, $n>n_0$, the neighbors carry radii
$\widehat R_{n-1}$ and $\widehat R_{n+1}$ in opposite orders for the two
signs. Apply \eqref{pf:nodeidentity} with $B$ in place of $A$ and
write $\widehat E_j=\widehat C_j-\chi(\widehat\theta_j)$.
Here $B_j\asymp1$ and the two conductances are $O(e^{-2M_{n-1}})$.
The functions $\widehat H_j^{\pm1}$ have bounded derivatives and
$\widehat R_{n-1}\ge\widehat R_n\ge\widehat R_{n+1}$. The parameter
estimate therefore reads
\[
 [\widehat E_j]_{m,\widehat D}
 \le C_m e^{-2M_{n-1}}\frac{\widehat R_{n-1}}{\widehat R_n},
 \qquad
 [\widehat\rho_j^{-1}]_{m,\widehat D}\le C_m\widehat\rho_j^{-1}.
\]
All three cutoffs equal one on $\widehat D\le\widehat R_{n+1}$.
On $\widehat D\ge\widehat R_{n+1}$ one has
$\widehat\rho_j\widehat D\ge c\widehat R_{n+1}$. The same expansion
of $(\widehat\rho_j^{-1}\partial_t)^m$ gives
\[
 \|\widehat e_j^{(m)}\|_\infty
 \le C_m e^{-2M_{n-1}}\frac{\widehat R_{n-1}}{\widehat R_n}
                      \widehat R_{n+1}^{-m}.
\]
Substitution of $\widehat R_i=e^{-\sqrt{M_i}}$ and $M_i\asymp i^5$
gives
\begin{equation}\label{pf:recipbounds}
 \|\widehat e_{\pm Q_n}^{(m)}\|_\infty
 \le \exp(-2M_{n-1}+O_m(1+\sqrt{M_{n+1}}))\longrightarrow0.
\end{equation}
It remains to check the one-sided values at $t=0,1$ on the finitely many
intervals outside the tail estimate. For a fixed triple $j-1,j,j+1$ the
interpolation involves only finitely many boundary values. All the
corresponding cutoffs equal one near $t=0$ and near $t=1$. The indices $0,1$
are prescribed directly, and the uncut data solve the block recurrence
at every interior index. Uniqueness of Dirichlet interpolation thus gives the uncut densities
on these neighborhoods and hence the required one-sided coefficients.

\subsection{The critical cutoff scale}\label{sec:scales}
For the smooth construction take $E=\{1/2\}$ and, for all large $n$, put
\begin{equation}\label{sc:smooth-radii}
 R_n=e^{-M_n-h_n},\qquad h_n=n^{9/2}.
\end{equation}
Lemma~\ref{ar:peaks} gives $\Delta M_n=O(n^4)=o(h_n)$ and
$h_{n+1}=o(M_n)$. Since $h_{n+1}-h_n=O(n^{7/2})$, also
$\Lambda_n=O(n^4)$. The first of the singleton bounds in
Section~\ref{pf:cutoff-construction} is then at most $e^{-h_n/2}$
for large $n$. In the second bound, for each fixed $m$ the exponent is
$-2M_n+O_m(h_n)$. Thus the first-orbit block masses are summable and
all fixed-order derivatives of the corrections tend to zero with the
single choice \eqref{sc:smooth-radii}.

For $1\le r<\infty$ put
\begin{equation}\label{sc:exponents}
 s=r-1,\qquad d=2/(r+1),\qquad b=1-d=s/(s+2),\qquad \tau=19/20.
\end{equation}
Starting with $J_0=[1/3,2/3]$, retain the leftmost and rightmost
subintervals of length $\ell_{m+1}$ in each stage-$m$ interval, where
\begin{equation}\label{sc:lengths}
 \ell_m=|J_0|\,2^{-m/d}e^{-m^\tau}.
\end{equation}
The limit $E$ is a Cantor set: $e^{-1}2^{-1/d}\le\ell_{m+1}/\ell_m<1/2$,
including at $d=1$.
\begin{lemma}[Size of the singular parameter set]\label{sc:tube}
The set $E$ satisfies $\dim_H E=d$, $\mathcal H^d(E)=0$, and
\begin{equation}\label{sc:global-tube}
 |\{D<v\}|\le C v^{1-d}e^{-c(\log(1/v))^\tau}\qquad(0<v<1/4).
\end{equation}
\end{lemma}
\begin{proof}
The stage covers have $d$-content $2^m\ell_m^d=|J_0|^de^{-dm^\tau}$,
which tends to zero.

For the dimension lower bound, assign each stage-$m$ interval mass $2^{-m}$. An interval $J$ with
$\ell_m\le|J|<\ell_{m-1}$ meets at most $2+\ell_{m-1}/\ell_m$ such
intervals. Since $2^{-m}\le C_p\ell_m^p$ for each $p<d$, the mass
bound $\mu(J)\le C'_p|J|^p$ follows. For every countable interval
cover $(J_i)$ of $E$, it gives
\[
 1=\mu(E)\le\sum_i\mu(J_i)\le C'_p\sum_i |J_i|^p.
\]
Thus $\dim_H E\ge p$ for each $0<p<d$, also when $d=1$.

For $\ell_m\le v<\ell_{m-1}$ thicken each interval by $2v$ at each end
and add the $2v$-neighborhoods of $0,1$. Since
$\dist(t,E_0)\le2D(t)$, this covers $\{D<v\}$ and gives
$|\{D<v\}|\le C2^m v$. The lower bound on $\ell_m/\ell_{m-1}$
gives $\ell_m\asymp v$, so
\[
 2^m v=|J_0|^d e^{-dm^\tau}\ell_m^{-d}v
          \le C v^{1-d}e^{-dm^\tau}.
\]
Now $m\asymp\log(1/v)$ proves \eqref{sc:global-tube}, including
the case $d=1$.
\end{proof}

To choose the radii when $s>0$, first consider $R_n=e^{-\gamma M_n}$.
The leading coefficients of $M_n$ in the logarithmic bounds for the
mass and the $C^s$ norm of the correction are $1-\gamma b$ and
$-2-s+s\gamma$, respectively. At $d=2/(s+2)$ both vanish for
$\gamma=1/b$. We use the correction $h_n$ in the radius and the
factor $e^{-m^\tau}$ in the interval lengths to obtain decay in both
estimates.
\begin{proposition}\label{sc:admissible-scales}
For $1<r<\infty$ choose
\begin{equation}\label{sc:choice}
 R_n=\exp[-(M_n-h_n)/b]\quad\text{for sufficiently large }n.
\end{equation}
On each first-orbit block of order $n$,
\begin{equation}\label{sc:joint-bounds}
 \sum_{j\in J_n^\pm} w_j\le C_r e^{-c_r n^{19/4}},
 \qquad \|e_{\pm k_n}\|_{C^{r-1}}\le C_r e^{-c_r n^{9/2}} .
\end{equation}
\end{proposition}
\begin{proof}
{Since $M_{n+1}-M_n\asymp n^4$ and $h_{n+1}-h_n=O(n^{7/2})$,
the radii eventually decrease and $\Lambda_n=O_r(n^4)$.} By \eqref{sc:global-tube},
\begin{equation}\label{sc:z-int}
 \int_0^1Z_R(t)\,dt\le C R^b e^{-c'(\log(1/R))^\tau}.
\end{equation}
Indeed the part $D<R$ has this size. Each shell
$2^iR\le D<2^{i+1}R\le\sqrt R$ contributes at most
\[
 CR^b2^{-i(1-b)}e^{-c2^{-\tau}(\log(1/R))^\tau}.
\]
{For the remaining shells, $2^iR>\sqrt R/2$. The bound
$|\{D<v\}|\le C v^b$ holds for all $v>0$ after enlarging $C$.
Their combined contribution is bounded by
\[
 C R^b\sum_{2^iR>\sqrt R/2}2^{-i(1-b)}
 \le C_b R^{b+(1-b)/2}.
\]
Since $b<1$ and $\tau<1$, this is
$o(R^b e^{-c'(\log(1/R))^\tau})$. Summing the small shells gives
\eqref{sc:z-int}.} By \eqref{pf:mass} the logarithm of
the block mass is at most
\[
 M_{n+1}-M_n+h_n-c'M_n^\tau+O(n\log(n+2))\le-c_r n^{19/4}.
\]

Set $\zeta_n=e^{M_n}R_{n+1}$. Since
$M_{n+1}/M_n\to1$ and $h_{n+1}/M_n\to0$,
\[
 \frac{\log\zeta_n}{M_n}\longrightarrow 1-\frac1b<0.
\]
For $j=\pm k_n$, \eqref{pf:physical} therefore bounds each derivative of order
$q\le\lceil s\rceil$ by
$\exp(-2M_n+C_r n^4)\zeta_n^{-q}$. At integral $s$ the largest of these
bounds occurs at $q=s$.

If $s=m+\beta$ with $0<\beta<1$, apply
\[
 [v]_\beta\le(2\|v\|_\infty)^{1-\beta}\|v'\|_\infty^\beta
\]
to $v=e_j^{(m)}$. Indeed, $|v(x)-v(y)|$ is bounded by both
$2\|v\|_\infty$ and $\|v'\|_\infty |x-y|$. Taking their weighted
geometric mean gives the inequality on every interval, independently
of its length. The resulting power of $\zeta_n^{-1}$ is
$m(1-\beta)+(m+1)\beta=s$. If the error is nonzero, both cases give, using $s/b=s+2$,
\begin{align}
 \log\|e_j\|_{C^s}
 &\le -2M_n-s\log\zeta_n+O_r(n^4)\notag\\
 &=(s+2)(M_{n+1}-M_n-h_{n+1})+O_r(n^4)
 \le-c_r n^{9/2}.\label{sc:norm}
\end{align}
Here $(M_{n+1}-M_n)/h_n=O(n^{-1/2})$, while
$h_n/M_n^\tau=O(n^{-1/4})$. Thus $h_{n+1}$ dominates $M_{n+1}-M_n$ in the derivative estimate,
while $M_n^\tau$ dominates $h_n$ in the mass estimate.
\end{proof}

{When $r=1$, put $R_n=e^{-n^p}$. Here $d=1$, so
\eqref{sc:global-tube}, applied on $D<\sqrt R$, and $Z_R\le C\sqrt R$
on $D\ge\sqrt R$ give
\[
 \int_0^1 Z_R(t)\,dt\le C e^{-c(\log(1/R))^\tau}+C\sqrt R.
\]
Since $M_n\asymp n^5$, the block masses in \eqref{pf:mass} are
summable if $p\tau>5$. At order zero the error in
\eqref{pf:physical} tends to zero if $p-1<5$, since
$\Lambda_n=O(n^{p-1})$. Both inequalities hold for $p=11/2$, giving}
\begin{equation}\label{sc:c1-error}
 \|e_{\pm k_n}\|_\infty\le \exp(-2M_n+O(n^{9/2}))\longrightarrow0.
\end{equation}

\begin{lemma}[Smooth interval data]\label{lem:gap-data}
{With $E=\{1/2\}$ and $\Theta\equiv0$, there are positive smooth
densities on the two jump orbits with the}
one-sided boundary coefficients $\chi(\theta_j^\pm)$ and
$\chi(\widehat\theta_j^\pm)$. Outside finitely many indices, the
differences of the corresponding three-term quotients from their
reference values tend to zero in every $C^m$ length-coordinate norm
and vanish near the interval ends. The maps $x_{j+1}\circ x_j^{-1}$
and $\widehat x_{j+1}\circ\widehat x_j^{-1}$ between successive
intervals, and their inverses, have a common Lipschitz bound. The total
unnormalized length at $|j|>Q_{n+1}$ on the two orbits is at most
$Ce^{-cn^{5/2}}$.
\end{lemma}
\begin{proof}
{Use the singleton radii \eqref{sc:smooth-radii} and set
$\Theta\equiv0$ in \eqref{pf:raw}. Then the uncut densities are
smooth on $[0,1]$. Each cutoff $Z(D/R)$ is constant on a neighborhood
of $E_0$ and is smooth on its complement, so it is smooth on the whole
interval. Formula~\eqref{pf:density-interpolation} preserves this
regularity. The bounds on $H_j$, the flux and the masses still apply.} The estimates
\eqref{pf:physical} and \eqref{pf:recipbounds} at order zero bound
$2+C_j$ and $2+\widehat C_j$ uniformly on the tails. The remaining
indices are finite in number and have bounded three-term quotients.
In the first family,
\[
 \frac{\rho_{j+1}}{\rho_j}\le 2+C_j,\qquad
 \frac{\rho_j}{\rho_{j+1}}\le 2+C_{j+1}.
\]
In each inequality the other summand in the three-term quotient is
positive. Integrating the density inequalities over a common parameter
interval bounds the Lipschitz constants of the gap map and its inverse.
The same argument applies on the second orbit. All blocks of order less
than $n$ lie inside $[-Q_{n+1},Q_{n+1}]$. Sum \eqref{pf:recipmass}
and the first-family bounds $e^{-h_i/2}$ over $i\ge n$.
\end{proof}

\section{Invariant circles and their singular sets}\label{sec:realization}
\subsection{Ordered insertion}\label{gl:ordered-insertion}
We insert the intervals constructed in Section~\ref{sec:arith} in the
order of their rotation phases. Write $S=\sum_j(w_j+\widehat w_j)$
for their total length and $\mathcal O=\{\theta_j,\widehat\theta_j:j\in\Z\}$
{for the union of the rotation orbits of $0$ and $1/2$.}
For a finite nonatomic measure $m_0$ with $0\le m_0(\T)<1$, put
$\kappa=(1-m_0(\T))/S$ and
\begin{equation}\label{gl:placement-measure}
 \nu=m_0+\kappa\sum_{j\in\Z}
       (w_j\delta_{\theta_j}+\widehat w_j\delta_{\widehat\theta_j}).
\end{equation}
Since the atoms are dense, the support of $\nu$ is the whole circle.
Let $\pi$ be the collapsing map given by Lemma~\ref{lem:ordered-insertion}.
Let $I_j$ and $\widehat I_j$ be the interiors of
$\pi^{-1}(\{\theta_j\})$ and $\pi^{-1}(\{\widehat\theta_j\})$, respectively, and
let $K$ be the complement of their union. In the notation of the lemma,
the charts are
\begin{equation}\label{gl:charts}
 X_j(t)=P(j\alpha)+\kappa x_j(t),\qquad
 \widehat X_j(t)=P(1/2+j\alpha)+\kappa\widehat x_j(t).
\end{equation}
The increasing lift determined by $gX_j=X_{j+1}$,
$g\widehat X_j=\widehat X_{j+1}$ satisfies $\pi g=\pi+\alpha$ and
has rotation number $\alpha$. Both gap families are wandering. The
unique minimal Cantor set $K$ has horizontal length $m_0(\T)$.

\subsection{Recovery of the smooth symmetric sum}
For Theorems~\ref{thm:smooth} and~\ref{thm:finite} take $m_0=0$,
so $\kappa=1/S$ and $|K|=0$. {Here $\Theta$ is the oscillating function from
Lemma~\ref{pf:oscillation}. The densities need only be measurable
and locally bounded above and below by positive constants within
each fixed chart. Their three-term quotients $C_j,\widehat C_j$ are
continuous and uniformly bounded in $j$ by
Section~\ref{pf:cutoff-construction}.} Positivity of the densities gives
$\rho_{j+1}/\rho_j\le2+C_j$ and $\rho_j/\rho_{j+1}\le2+C_{j+1}$,
with the same inequalities on the second orbit. Hence
\[
 C^{-1}\rho_j\le\rho_{j+1}\le C\rho_j,\qquad
 C^{-1}\widehat\rho_j\le\widehat\rho_{j+1}\le C\widehat\rho_j .
\]
Integration shows that $g$ is $C$-bi-Lipschitz on every gap.
To obtain the bound on the whole circle, let $[x,y]$ be a lifted arc.
Since $g(K)=K$ and $|K|=0$, only the pieces of $[x,y]$ lying in gaps
contribute to the length of its image. Summing over these pieces gives
\[
  g(y)-g(x)=\sum_J |g([x,y]\cap J)|
     \le C\sum_J |[x,y]\cap J|=C(y-x).
\]
The same argument for $g^{-1}$ gives the reverse inequality with
constant $C^{-1}$.
In particular $u=g-\Id$ and $\phi=g+g^{-1}-2\Id$ are Lipschitz.
For $0\le t_1<t_2\le1$ the chart identities give
\begin{equation}\label{gl:all-labels}
 \phi(X_j(t_2))-\phi(X_j(t_1))
      =\kappa\int_{t_1}^{t_2}C_j(v)\rho_j(v)\,dv ,
\end{equation}
and likewise with hats. Dividing by the chart increment gives
\[
 \frac{\phi(X_j(t_2))-\phi(X_j(t_1))}{X_j(t_2)-X_j(t_1)}
   =\frac{\int_{t_1}^{t_2} C_j(v)\rho_j(v)\,dv}
          {\int_{t_1}^{t_2} \rho_j(v)\,dv}.
\]
Since $\rho_j>0$, this weighted average lies between the minimum
and maximum of $C_j$ on $[t_1,t_2]$. As $t_1,t_2\to t$, continuity
of $C_j$ gives $\phi'(X_j(t))=C_j(t)$ at every interior parameter.
This argument also applies where $X_j$ fails to be differentiable.

\begin{lemma}[Affine cancellation]\label{gl:local-affine}
For each $j$ the function $\phi$ is affine of slope $\psi_j^A$ in a
neighborhood of each point of $X_j(E)$.
\end{lemma}
\begin{proof}
The uncut densities near any fixed $t_*\in E$ are
$A_i(1+T_i\Theta/4)$ for $i=j-1,j,j+1$. Since $A$ and $AT$
satisfy the same Jacobi equation, for $t_1,t_2$ in that neighborhood
\eqref{gl:all-labels} gives
\[
 \phi(X_j(t_2))-\phi(X_j(t_1))
    =\psi_j^A\bigl(X_j(t_2)-X_j(t_1)\bigr).
\]
This is the cancellation in
Theorem~\ref{thm:denjoy-osc}(ii).
\end{proof}

For \eqref{in:frequency}, $0<\alpha<1/2$ and $\psi_0^A=2e$. In particular
$\|\phi'\|_\infty\ge2e$ for every choice of the cutoff radii.

\begin{lemma}[Interpolation at the jump phases]\label{lem:split-jumps}
Let $\pi$ be a continuous nondecreasing map of degree one between circles,
and let $b$ be a right-continuous step function on the phase circle with finitely many jumps. Write $D$ for the set of jumps of $b$. There is a smooth
function $b_*$ on the horizontal circle agreeing with $b\circ\pi$ outside
$\pi^{-1}(D)$ if and only if $|\pi^{-1}(\{\eta\})|>0$ for every $\eta\in D$.
In that case $b_*$ may be chosen constant near each end of
$\pi^{-1}(\{\eta\})$, with the prescribed one-sided value there.
\end{lemma}
\begin{proof}
Suppose $\pi^{-1}(\{\eta\})=\{x\}$ for some $\eta\in D$. Choose two sequences of phases approaching $\eta$ from
opposite sides and take a preimage of each phase. By compactness and
continuity of $\pi$, both sequences of preimages converge to $x$.
The two limits of $b\circ\pi$ are different, which precludes a
continuous extension at $x$.

Conversely, suppose $|\pi^{-1}(\{\eta\})|>0$ for every $\eta\in D$.
For each $\eta\in D$, write $\pi^{-1}(\{\eta\})=[l,r]$ in a lift and choose a smooth function $\xi$ on $[0,1]$ equal to zero
near $0$ and one near $1$. On this interval put
\[
 b_*(v)=b(\eta^-)+\bigl(b(\eta^+)-b(\eta^-)\bigr)
                 \xi\!\left(\frac{v-l}{r-l}\right).
\]
On each component of the complement of $\pi^{-1}(D)$ the function
$b\circ\pi$ is constant. The one-sided values at $l$ and $r$ agree
with the adjacent constants, and the interpolation is constant near both.
\end{proof}
For $\chi$ in \eqref{ar:fields} set $D_0=e-e^{-1}$. Its jumps
(right limit minus left limit), in the order
$0,\alpha,1/2,1/2+\alpha$, are $D_0,-D_0,-D_0,D_0$. Indeed the
jumps of $\lambda$ occur at $0,1/2$, and the jumps of
$1/\lambda(\,\cdot-\alpha)$ occur at their translates by $\alpha$.
The four phases are distinct since $0<\alpha<1/2$. Thus splitting the
orbits of $0$ and $1/2$ gives the smooth reference $\chi_*$ in
Lemma~\ref{lem:split-jumps}. Splitting just one orbit would leave each jump on the other
with a single preimage.

For a gap $J$ put $f_J=C_j\circ X_j^{-1}-\chi_*|_J$, or its hatted
version. Each $f_J$ is smooth and vanishes near the boundary of $J$.
On all but finitely many gaps, $f_J$ is the corresponding error from
\eqref{pf:physical} or \eqref{pf:recipbounds} after the horizontal
change of scale by $\kappa$.

\begin{lemma}[Extension across the complementary set]\label{gl:extension-lemma}
If smooth $f_J$ on disjoint open gaps $J$ vanish near $\partial J$
and $\|f_J\|_{C^s(\overline J)}\to0$ along their enumeration,
$s\ge0$, their zero extensions sum to a $C^s$ function whose
derivatives through order $\lfloor s\rfloor$ vanish on the complement.
\end{lemma}
\begin{proof}
In an integer-order norm every finite tail has norm at most a fixed
multiple of the supremum of its summand norms, by disjoint support.

For $s=m+\beta$, $0<\beta<1$, write $H$ for the supremum of the
$\beta$-H\"older seminorms of the $m$th derivatives in a finite tail,
and let $v$ be the $m$th derivative of its sum. For $x,y$ joined by a
shortest arc within one gap, $|v(x)-v(y)|\le H|x-y|^\beta$.

If the arc crosses the complement, let $a,b$ be the distances to the
first and last complementary points, measured from $x,y$, respectively.
These distances may be zero, and $a+b\le |x-y|$. The boundary values
vanish, so
\[
 |v(x)-v(y)|\le H(a^\beta+b^\beta)
 \le 2^{1-\beta}H\,|x-y|^\beta .
\]
The estimate also covers an arc which leaves and reenters a single
gap. It follows that the partial sums are Cauchy in $C^s$. For each
order up to $\lfloor s\rfloor$ their derivatives vanish on the
complement, and this property passes to the uniform limit.
\end{proof}

{In \eqref{gl:charts} the passage from $x_j$ to $X_j$ multiplies the
supremum norm of the $k$th derivative by $\kappa^{-k}$ and its
$\beta$-H\"older seminorm by $\kappa^{-(k+\beta)}$. Thus
\eqref{sc:joint-bounds} and \eqref{sc:c1-error} give
$\|f_J\|_{C^{r-1}}\to0$ on the first orbit. For the singleton radii
\eqref{sc:smooth-radii}, the bound at each fixed order $k$ is
$\kappa^{-k}\exp(-2M_n+O_k(n^{9/2}))\to0$. On the second orbit
\eqref{pf:recipbounds} gives convergence at every integer order
and hence at each finite H\"older order, by interpolation.
Lemma~\ref{gl:extension-lemma} now gives
\begin{equation}\label{gl:global-coefficient}
 Q=\chi_*+\sum_J\widetilde f_J\in C^{r-1}(\T),
\end{equation}
where $\widetilde f_J$ vanishes off $J$. For the singleton construction,
$Q$ belongs to $C^k$ for every $k$. The Lipschitz function $\phi$ has
derivative $Q$ on the gaps by \eqref{gl:all-labels}. Since $|K|=0$,
absolute continuity gives on every lifted arc
\begin{equation}\label{gl:primitive-increment}
 \phi(y)-\phi(x)=\int_x^y Q(v)\,dv .
\end{equation}
Consequently $\phi'=Q$ everywhere, proving the asserted regularity.}

{Proposition~\ref{in:herman} gives $\int_\T\phi=0$ and
$F_\phi\circ\iota_u=\iota_u\circ g$. The invariant graph winds once
around the annulus, and its induced map has rotation number $\alpha$.
For disjoint open subintervals $U,V\subset I_0$, the wandering
property gives $g^n(U)\cap V=\varnothing$ for every $n\ge0$. The graph dynamics is
therefore intransitive. By Section~\ref{sec:basics}, its unique invariant
probability has support $\iota_u(K)$.}

\subsection{Secants on the gaps and on the minimal set}\label{sec:singular}
Lemma~\ref{gl:local-affine} determines $\phi$ near $X_j(E)$. To
determine the regularity of the graph itself, fix $t_*\in E$ and
compute the secants of $u$ at $X_j(t_*)$.
For $h\ne0$ sufficiently small, put
$b_h=h^{-1}\int_{t_*}^{t_*+h}\Theta(t)\,dt$ and
$\Delta_hX_j=X_j(t_*+h)-X_j(t_*)$.
The finitely many cutoffs entering these two interval charts are one
on a common neighborhood of $t_*$. Integrating the two uncut densities and using $gX_j=X_{j+1}$
gives the exact chord formula
\[
 \frac{\Delta_h(u\circ X_j)}{\Delta_h X_j}+1
  =\frac{\Delta_h X_{j+1}}{\Delta_h X_j}
  =\frac{A_{j+1}}{A_j}\,
     \frac{1+T_{j+1}b_h/4}{1+T_j b_h/4}.
\]
This is \eqref{eq:chart-secants} with $w=\kappa$ and the two
solutions $A,AT/4$. On either side of zero $b_h$ is continuous and
lies in $[-1,1]$. By \eqref{pf:mean}, $-1$ and $1$ are both limits on each side,
so every value of $[-1,1]$ is a one-sided limit by the intermediate value theorem. The displayed ratio increases strictly
with $b_h$ because $T_{j+1}>T_j$.
Put
\[
 {d_j^\pm}=\frac{A_{j+1}}{A_j}
        \frac{1\pm T_{j+1}/4}{1\pm T_j/4}.
\]
Subtracting one from the limiting slopes of $g$ gives, at $x=X_j(t_*)$,
\begin{equation}\label{gl:full-secants}
 \operatorname{Acc}_{y\to x^-}\frac{u(y)-u(x)}{y-x}
 =\operatorname{Acc}_{y\to x^+}\frac{u(y)-u(x)}{y-x}
 =[{d_j^-}-1,{d_j^+}-1].
\end{equation}
{For a chord joining two moving parameters near $t_*$, the same
formula uses the average of $\Theta$ between them. This average
belongs to $[-1,1]$. Since the one-sided limits in \eqref{gl:full-secants}
already fill the interval, it is also the set of all limiting graph
slopes. The identity $A_jA_{j+1}(T_{j+1}-T_j)=1/W$ gives}
\[
 {d_j^+}-{d_j^-} = \frac{1}{2WA_j^2(1-T_j^2/16)}>0.
\]
On either side of $t_*$ the same averages give the extremal limiting
slopes $\kappa A_j(1\pm T_j/4)$ for secants of $X_j$. Away from
$X_j(E)$ the charts in the gap and its successor are smooth local
diffeomorphisms. The same holds everywhere in each hatted gap.

For $z\in K$ write $\eta=\pi(z)$. For $\eta\in\mathcal O$, take $\epsilon=-$ if $z=P(\eta)$ and
$\epsilon=+$ if $z=P^+(\eta)$, using lifted coordinates. The same sign applies
along the orbit since $g$ maps each closed gap increasingly onto its successor.
For $\eta\notin\mathcal O$ either sign gives the same values, as no
$\eta+j\alpha$ is a jump. By
\eqref{gl:global-coefficient}, $\phi'(g^jz)=\chi((\eta+j\alpha)^\epsilon)$
for every $j$. Set $\Pi_0=1$ and
$\Pi_{j+1}=\lambda((\eta+j\alpha)^\epsilon)\Pi_j$. The identity
\[
 \frac{\Pi_{j+1}+\Pi_{j-1}}{\Pi_j}
  =\lambda((\eta+j\alpha)^\epsilon)
    +\lambda((\eta+(j-1)\alpha)^\epsilon)^{-1}
  =2+\phi'(g^jz)
\]
makes $\Pi$ a positive Jacobi field. At $j=\pm q_i$,
Lemma~\ref{ar:grid} gives $\Pi_j\le e^4$ and hence $\Pi_{j+1}\le e^5$.
Each half-line therefore contains infinitely many terms
$(\Pi_j\Pi_{j+1})^{-1}\ge e^{-9}$. {Both sums in \eqref{sharp:two-resistances} diverge. By
\eqref{eq:green-capacity} the Green bundles at $\iota_u(z)$ coincide
and have slope $\Pi_1-1$. All graph secants approaching this point
therefore have this limiting slope.} In particular
\[
 u'(z)=\lambda(\eta^\epsilon)-1 .
\]
{At $x=X_0(t_*)$, Lemma~\ref{gl:local-affine} identifies $A$ as a
normalized Jacobi field along the orbit. We have $A_0=1$,
$A_1=e+1$, $W=2$ and $T_0=1/2$. The two sums $R^+(A),R^-(A)$
both equal one by \eqref{pf:T-explicit}. Thus \eqref{eq:green-capacity}
and $T_1-T_0=1/(2A_1)$ give the Green slopes and the graph slopes
in the same coordinates.
\[
 [d_0^--1,d_0^+-1]
   =[e-1/7,e+1/9]\ \subsetneq\ [e-1,e+1]
   =[s_-(\iota_u(x)),s_+(\iota_u(x))].
\]}

The charts give the same description of the singular set in both constructions:
\begin{equation}\label{gl:exactN}
 N(u)=\bigcup_{j\in\Z}X_j(E),\qquad X_j(E)=g^j(X_0(E)).
\end{equation}

\begin{proof}[Proof of Theorem~\ref{thm:smooth}]
\phantomsection\label{proof:single-orbit}
Take $E=\{1/2\}$ and use the radii in \eqref{sc:smooth-radii}.
By \eqref{gl:exactN}, the singular set is precisely the orbit of
$X_0(1/2)$. At each of its points the interval of limiting slopes in
\eqref{gl:full-secants} has positive length on either side. Two distinct limiting slopes give two
distinct limiting chord lines in the annulus, whereas a regular
$C^1$ arc has a unique tangent line. Thus the circle itself fails
to be a regular $C^1$ curve. These chords lie in wandering arcs;
the graph is strictly differentiable on $K$.
\end{proof}

\begin{proof}[Proof of Theorem~\ref{thm:finite}]
\phantomsection\label{proof:finite-dimension}
For each fixed $j$, the density $\rho_j$ has positive lower and
finite upper bounds. Thus $X_j$ is bi-Lipschitz, with constants that
may depend on $j$. By Lemma~\ref{sc:tube}, $X_j(E)$ is a Cantor set
of dimension $d=2/(r+1)$ and $\mathcal H^d(X_j(E))=0$.
By \eqref{gl:exactN}, $N(u)\cap I_0=X_0(E)$. Countable stability
of Hausdorff dimension gives $\dim_H N(u)=d$, and countable
subadditivity gives $\mathcal H^d(N(u))=0$.

{Suppose $\phi\in C^t$ for some finite $t>r$. At each point of
$g^j(X_0(E))=X_j(E)$ the function $\phi$ is affine on a neighborhood
by Lemma~\ref{gl:local-affine}. In particular all derivatives required
by \eqref{sharp:affine-condition} vanish there. Theorem~\ref{thm:wandering}
for $t\le3$ and Proposition~\ref{prop:higher-order-bound} for $t>3$
would then give
\[
 \frac{2}{r+1}=\dim_H X_0(E)\le\frac{2}{t+1},
\]
contrary to $t>r$.}
\end{proof}

\begin{proof}[Proof of Corollary~\ref{cor:secants}]
\phantomsection\label{proof:singular-secants}
Formula~\eqref{gl:full-secants} gives the two one-sided accumulation intervals. The divergence of both resistance sums gives strict differentiability on $K$.
\end{proof}

\begin{remark}[Sharpness of the dimension bound]\label{rem:sharp-singular-dimension}
{At $\alpha_*$, Theorems~\ref{thm:wandering}
and~\ref{thm:finite}, together with the higher-order estimate of
Section~\ref{sec:wandering-conclusion}, give}
\begin{equation}\label{sharp:maximum}
 \max\dim_H(N(u)\cap I)=\frac{2}{r+1}.
\end{equation}
The maximum is taken over $C^r$ perturbations with an invariant Lipschitz graph at this frequency and a wandering interval $I$, subject to \eqref{sharp:affine-condition} when $r>3$. The same argument applies at every rotation number covered by Appendix~\ref{app:frequencies}.
\end{remark}

\begingroup
\begin{proposition}[Accumulation of the singular orbits]\label{prop:singular-limit-sets}
For the examples constructed in Theorems~\ref{thm:smooth}
and~\ref{thm:finite}, let $K$ be the minimal Cantor set of the
induced circle map $g$. The forward and backward limit sets of every
$x\in N(u)$ both equal $K$, and
\[
 \overline{N(u)}=N(u)\cup K \qquad \text{in }\T .
\]
\end{proposition}
\endgroup
\begin{proof}
If $x\in X_j(E)$, then
$g^n(x)\in I_{j+n}$. The boundary of each $I_{j+n}$ lies in $K$,
and $|I_{j+n}|$ tends to zero as $|n|\to\infty$, since their interiors
are disjoint. Each limit set is thus a nonempty closed invariant subset
of $K$, and minimality gives equality.

{Since $N(u)$ is nonempty and invariant by
\eqref{gl:exactN}, the first assertion gives $K\subset\overline{N(u)}$.}
For a convergent sequence of singular points the gap indices either
have a constant subsequence, whose limit belongs to the compact set
$X_j(E)$ for that index, or tend to infinity in absolute value along a
subsequence, whose limit belongs to $K$.
\end{proof}

\begingroup
\begin{lemma}[Realization on a compact annulus]\label{lem:compact-annulus-extension}
Let $\phi\in C^r(\T)$ have mean zero, where $1\le r\le\infty$. For all
sufficiently large $L$, there is a $C^r$ exact positive twist
diffeomorphism of the cylinder that agrees with $F_\phi$ on $|y|<L$
and with $(x,y)\mapsto(x+y,y)$ on $|y|\ge2L$. Its restriction
to $|y|\le3L$ preserves both boundary circles.
\end{lemma}
\endgroup
\begin{proof}
Choose a periodic
primitive $V$ of $\phi$ and a smooth cutoff $0\le\zeta\le1$ equal to one
on $[-1,1]$ and supported in $[-2,2]$. Set
\[
 S_L(x,X)=\tfrac12(X-x)^2+\zeta((X-x)/L)V(X).
\]
With $d=X-x$ its mixed derivative is
\[
 (S_L)_{12}
   =-1-L^{-2}\zeta''(d/L)V(X)-L^{-1}\zeta'(d/L)V'(X).
\]
Choose $L$ so large that the sum of the sup norms of the last two
terms is at most $1/2$. Then $-3/2\le (S_L)_{12}\le-1/2$
for all $x,X$. Thus
$X\mapsto-(S_L)_1(x,X)$ is strictly increasing and equals $X-x$
for $|d|\ge2L$. Given $(x,y)$ it determines $X$ uniquely, and then
$Y=(S_L)_2(x,X)$. For fixed $X$, the map
$x\mapsto(S_L)_2(x,X)$ is strictly decreasing and equals $X-x$
when $|X-x|\ge2L$, so the inverse is defined everywhere. The implicit
function theorem gives the uniform twist bounds
$2/3\le\partial X/\partial y=-1/(S_L)_{12}\le2$.
Diagonal periodicity and $Y\,dX-y\,dx=dS_L$ give an exact positive
twist diffeomorphism of the cylinder.

In terms of $d=X-x$ the defining equations read
\[
  y=d+L^{-1}\zeta'(d/L)V(X),\qquad
 Y=y+\zeta(d/L)\phi(X).
\]
For $|y|<L$, the value $d=y$ solves the first equation and
is the unique solution by the twist bound. The resulting map agrees
with $F_\phi$ there. For $|y|\ge2L$ the same substitution gives the
shear $(x+y,y)$. In particular both complementary components of the
closed annulus $|y|\le3L$ map onto themselves, so the annulus is
invariant.
\end{proof}

{For the invariant graphs of Theorems~\ref{thm:smooth}
and~\ref{thm:finite}, take $L>\|u\|_\infty$. The graph and its wandering
arcs lie in the strip $|y|<L$ on which the two maps agree.}

\section[Aubry--Mather and nonminimizing Cantor sets]{\texorpdfstring{{Aubry--Mather and nonminimizing Cantor sets}}{Aubry--Mather and nonminimizing Cantor sets}}\label{sec:cant-apps}

\subsection{Zero exponents and two secant directions}\label{sec:zero}
\begin{proof}[Proof of Theorem~\ref{thm:main}]
Fix $\alpha\notin\mathbb Q$ and $0<\sigma<1$. By Avila and Fayad \cite[Definition~1, p.~493, and Lemma~5, p.~494]{AF}, there are a $C^1$ circle diffeomorphism $\bar g$ conjugate to $\mathcal{R}_\alpha$, an uncountable set $\mathcal E$ and $C>1$ such that
\begin{equation}\label{eq:af}
 \sum_{j\ge0}(D\bar g^j(\theta))^{-2}< C\qquad(\theta\in\mathcal E).
\end{equation}
Set $\psi=D\bar g+D(\bar g^{-1})-2$ and $p_j(\theta)=D(\bar g^j)(\theta)$. With $\theta_j=\bar g^j(\theta)$, the chain rule gives
\[
 \frac{p_{j+1}}{p_j}=D\bar g(\theta_j),\qquad
 \frac{p_{j-1}}{p_j}=D(\bar g^{-1})(\theta_j).
\]
Adding these identities and multiplying by $p_j$, we obtain \eqref{eq:phase-jacobi}.

\emph{Growth of the transfer matrices.}
Unique ergodicity gives uniform convergence of the Birkhoff averages
\[
 \frac{1}{n}\log p_n(\theta)
   =\frac{1}{n}\sum_{j=0}^{n-1}\log D\bar g(\bar g^j\theta)
\]
to a constant. For each $n$, the derivative $p_n$ has integral one because the lift has degree one. Thus $p_n(\theta)=1$ at some phase, and the uniform limit is zero.
Since $p_{-n}(\theta)=1/p_n(\bar g^{-n}\theta)$, for each $\varepsilon>0$,
\[
 C_\varepsilon^{-1}e^{-\varepsilon |j|}
 \le p_j(\theta)\le C_\varepsilon e^{\varepsilon |j|}
 \qquad (j\in\Z,\ \theta\in\T).
\]

To obtain a second solution, set $r_j=p_jt_j$, where
$t_0=0$ and $t_{j+1}-t_j=(p_jp_{j+1})^{-1}$. Their Wronskian is $p_jr_{j+1}-p_{j+1}r_j=1$. Subtracting the Wronskian identities at two consecutive indices shows that $r$ satisfies the same recurrence as $p$.
Summing the increments of $t$ yields
\[
 |r_j|\le C'_\varepsilon(1+|j|)e^{3\varepsilon |j|}.
\]
The matrix of the two solutions at time $j$ and its initial value are
\[
 \begin{pmatrix}p_j&r_j\\ p_{j-1}&r_{j-1}\end{pmatrix},
 \qquad
 \begin{pmatrix}1&0\\ p_{-1}&-1\end{pmatrix}.
\]
The initial matrix is its own inverse, with $p_{-1}=D\bar g^{-1}(\theta)$
uniformly bounded. The bounds for $p_j,r_j$ thus give uniform subexponential
growth of the transfer matrices in both directions. In particular
$L_{\bar g}(\psi)=0$.

\emph{Two slopes in the minimizing support.}
For $\theta\in\mathcal E$, Cauchy--Schwarz gives
\[
 0<R:=\sum_{j\ge0}\frac1{p_jp_{j+1}}
 \le \left(\sum_{j\ge0}p_j^{-2}\right)^{1/2}
     \left(\sum_{j\ge0}p_{j+1}^{-2}\right)^{1/2}<C
\]
by \eqref{eq:af}. {With $t_j$ and $r_j=p_jt_j$ defined above, $t_j$ increases to $R$
as $j\to+\infty$. Hence $q=p-r/R$ is a solution of the same
Jacobi equation, and
\[
 q_j=\frac{p_j}{R}\sum_{k=j}^\infty\frac1{p_kp_{k+1}}>0
 \quad(j\in\Z),\qquad q_0=1 .
\]
This also gives the required subexponential upper bound on $q_j$ in
both time directions, by the bounds on $p_j$ and $r_j$. At $j=1$
we obtain}
\begin{equation}\label{eq:zero-ratios}
 q_1=D\bar g(\theta)-1/R\le D\bar g(\theta)-C^{-1}.
\end{equation}
Choose $\theta_\infty$ whose every neighborhood meets $\mathcal E$ in uncountably many points. Such a phase exists by compactness. Otherwise finitely many open sets, each meeting $\mathcal E$ in at most countably many points, would cover the circle. Since each orbit is countable, we may choose $\theta_{i,0}\in\mathcal E$ tending to $\theta_\infty$ on pairwise distinct orbits disjoint from the orbit of $\theta_\infty$.

Apply the construction of Theorem~\ref{thm:realization} once, with
$\mathcal O=\bigcup_{i\ge1}\{\bar g^j(\theta_{i,0}):j\in\Z\}$ and the
given $\sigma>0$. On the $i$th orbit use the positive solution $q$
normalized by $q_0=1$ above. Rescaling $q$
in \eqref{eq:chosen-lengths} leaves every ratio $q_{j+1}/q_j$ unchanged.
All the selected gaps thus belong to a single graph. The singular values of a real $2\times2$ matrix $A$ of determinant one have product one. Hence
\[
 \|A\|^{-1}\le\|AV\|\le\|A\|\qquad(\|V\|=1).
\]
Apply this to the derivative on the whole graph in \eqref{eq:whole-graph-growth} to obtain \eqref{eq:main-growth}.

There is a unique $x_\infty$ with $\pi(x_\infty)=\theta_\infty$. Both ends $l_i,r_i$ of the gap over $\theta_{i,0}$ approach $x_\infty$, since each accumulation point must project to $\theta_\infty$ by continuity of $\pi$. By \eqref{eq:length-error} and \eqref{eq:zero-ratios},
\[
 \frac{g(r_i)-g(l_i)}{r_i-l_i}
 =q_1(\theta_{i,0}) e^{-e_{i+1}}
 \le D\bar g(\theta_{i,0})-C^{-1}.
\]
{Both $l_i$ and $r_i$ lie in $K$. Since $g$ is Lipschitz, these
secant slopes have a convergent subsequence, with limit at most
$D\bar g(\theta_\infty)-C^{-1}$.}

Since $x_\infty$ is the only point over $\theta_\infty$, we have $\pi(x_\infty-h)<\theta_\infty<\pi(x_\infty+h)$ on the lift for all sufficiently small $h>0$. In particular, \eqref{eq:pi-increments} gives
\[
 |K\cap(x_\infty-h,x_\infty+h)|_1
  =\sigma\bigl(\pi(x_\infty+h)-\pi(x_\infty-h)\bigr)>0.
\]
The exceptional set in \eqref{eq:base-derivatives} has zero Lebesgue
length. Hence in each such neighborhood we can select $x_k\in K$
where $g$ is differentiable and $Dg(x_k)=D\bar g(\pi(x_k))$.
Take the neighborhoods to shrink to $x_\infty$. Since $K$ is perfect,
there is $x'_k\in K$ with $0<|x'_k-x_k|<1/k$ and
\[
 \left|\frac{g(x'_k)-g(x_k)}{x'_k-x_k}-D\bar g(\pi(x_k))\right|<1/k.
\]
{The two limits for chords of $g$ with ends in $K$ thus satisfy
\[
 d_1\le D\bar g(\theta_\infty)-C^{-1}
       < D\bar g(\theta_\infty)=d_2 .
\]
Both belong to $D_K(x_\infty)$. Theorem~\ref{thm:denjoy-osc}\textup{(i)}
transports them along the orbit of $x_\infty$, which is dense in $K$.
At each corresponding phase point the graph slopes are the two
transported values minus one. This proves \textup{(iii)}, including
the assertion about regular embedded curves.}
\end{proof}

\begingroup
\begin{proposition}[Regularity of the zero-exponent example]\label{prop:zero-carriers}
Let $F_\phi$, $\mathcal M$ and $\mu$ be as constructed in the proof of
Theorem~\ref{thm:main}.
\begin{enumerate}
\item The image of a regular $C^1$ immersion of an interval or a circle
cannot contain $\mathcal M$. For every regular embedded $C^1$ curve
$C$, one has $\mu(C)<1$.
\item The perturbation $\phi$ belongs to $C^1(\T)\setminus C^2(\T)$.
\end{enumerate}
\end{proposition}
\endgroup
\begin{proof}
{The image of a regular $C^1$ immersion of an interval or
a circle is a countable union of compact embedded arcs.} If these arcs covered $\mathcal M$,
the Baire category theorem on $\mathcal M$ would place a nonempty
relatively open part of $\mathcal M$ in a single arc. {That
part contains a point with two limiting secant lines by
Theorem~\ref{thm:main}\textup{(iii)}, whereas chords in the arc
approaching this point have a unique limiting line.}

{Suppose a regular embedded $C^1$ curve $C$ has $\mu(C)=1$.
Then $\mathcal M=\supp\mu\subset\overline C$.} At a point of
$C\cap\mathcal M$, take a coordinate neighborhood $U$ in which
$C\cap U$ is relatively closed. Then $\mathcal M\cap U\subset C$.
This contradicts the two limiting secant lines at an irregular point
of $\mathcal M\cap U$.

{For \textup{(ii)}, the coefficient
$\psi=D\bar g+D(\bar g^{-1})-2$ has mean zero since both lifts have
degree one. If $\psi$ were constant, it would vanish. The Jacobi
equation for $p_j=D(\bar g^j)(\theta)$ would then make $p_j$ affine
in $j$. Positivity on $\Z$ forces it to be constant, contradicting
\eqref{eq:af} for $\theta\in\mathcal E$. The conclusion follows
from Proposition~\ref{prop:rigidity}.}
\end{proof}

\begingroup
\begin{remark}[Secant lines and Hausdorff dimension]
The points of $\mathcal M$ with two distinct limiting secant lines
are dense by Theorem~\ref{thm:main}\textup{(iii)} and have
$\mu$-measure zero by Arnaud's theorem \cite[Theorem~1]{ArAnn11}.
Moreover, $\dim_H\mathcal M=1$, since its horizontal projection
has positive length and $\iota_u$ is bi-Lipschitz onto its image.
\end{remark}
\endgroup

\subsection{Positive exponents and a bounded tangent orbit}\label{sec:positive}
\begin{proof}[Proof of Theorem~\ref{thm:positive}]
Fix $\alpha\notin\mathbb Q$ and $\chi>0$. Lemmas~\ref{lem:positive-field} and~\ref{lem:prescribe-exponent} give a continuous potential $\psi$ over $\mathcal{R}_\alpha$ with exponent $\chi$ and a solution $0<p_j\le p_0=1$ at one phase $\theta_*$. Apply the construction of Theorem~\ref{thm:realization} to this single orbit with $\sigma=0$, choosing the lengths \eqref{eq:chosen-lengths}. The minimizing measure has exponents $\pm\chi$.

{On the lift choose the left end $x_*$ of the gap over $\theta_*$.
It belongs to $K$, and $x_j=g^j(x_*)$ is the left end of the gap
over $\theta_*+j\alpha$. Thus, at $z_j=\iota_u(x_j)$,
\[
 \phi'(x_j)=\psi(\theta_*+j\alpha),\qquad
 p_{j+1}+p_{j-1}=(2+\phi'(x_j))p_j .
\]
Put $V_j=(p_j,p_{j+1}-p_j)$. The derivative of \eqref{in:map}
at $z_j$ involves the coefficient at $x_{j+1}$. In particular,
\[
 DF_\phi(z_j)V_j
 =\bigl(p_{j+1},(1+\phi'(x_{j+1}))p_{j+1}-p_j\bigr)
 = V_{j+1}.
\]
Since the derivative is invertible, $DF_\phi^j(z_*)V=V_j$ for every
$j\in\Z$, where $z_*=z_0\in\mathcal M$ and $V=V_0$.}
Thus $V\ne0$ and $\sup_{j\in\Z}\|DF_\phi^j(z_*)V\|\le\sqrt2$. {The orbit of $z_*$ lies in the compact ordered set $\mathcal M$.
By Arnaud's dynamical criterion \cite[Corollary~3, p.~1584]{ArAnn11},
forward boundedness gives $V\in G_-(z_*)$ and backward boundedness
gives $V\in G_+(z_*)$. Thus
\[
 G_-(z_*)=G_+(z_*)=\mathbb RV .
\]
On a uniformly hyperbolic ordered set these bundles are the distinct
stable and unstable lines \cite[Proposition~4]{ArAnn11}.
Hence $\mathcal M$ is not uniformly hyperbolic.} At a two-sided Oseledets regular point with exponents
$-\chi,\chi$, a vector bounded under forward iteration must lie in
the stable line, and backward boundedness puts it in the unstable
line. It follows that $z_*$ and its orbit are disjoint from the
full $\mu$-measure invariant set of two-sided Oseledets regular points
with exponents $-\chi$ and $\chi$.

Removing the gaps with $|j|\le N$ leaves $2N+1$ closed arcs covering $K$. Since $|K|=0$, their total length equals the sum of the lengths of the gaps with $|j|>N$. By \eqref{eq:chosen-lengths},
\[
 T_N=\sum_{|j|>N}\ell_{1,j}\le C\int_N^\infty e^{-\sqrt t}\,dt=2C(1+\sqrt N)e^{-\sqrt N}.
\]
Each arc has diameter at most $T_N$, so for every $s>0$ their $s$-dimensional covering sum is bounded by $(2N+1)T_N^s\to0$. Hence $\dim_{\rm H}\mathcal M=\dim_{\rm H} K=0$.

{Here $\psi$ is the translated cosine potential of
Lemma~\ref{lem:prescribe-exponent}. Its range is a nondegenerate
interval, and \eqref{eq:trace} gives $\phi'(K)=\psi(\T)$.
An $s$-H\"older trace on $K$, with constant $C'$, would therefore
give
\[
 0<\max\psi-\min\psi\le C'(2N+1)T_N^s\longrightarrow0 .
\]
This proves \textup{(ii)}.}

Write $F=F_\phi$. Suppose that a continuous invariant line field $E$ exists on $\mathcal M$. Norms multiply on invariant lines, so
\[
 \frac1n\log\|DF^n(z)|_{E(z)}\|
  =\frac1n\sum_{j=0}^{n-1}\log\|DF(F^jz)|_{E(F^jz)}\|.
\]
The summand is continuous. Unique ergodicity gives uniform convergence
to a constant $\ell$. At an Oseledets regular point every nonzero
vector has forward exponent $-\chi$ or $\chi$, so
$\ell\in\{-\chi,\chi\}$. The backward logarithmic average along $E$
is the negative of the forward average starting at $F^{-n}z$.
Uniform convergence thus gives exponential contraction along $E$ in
one time direction and expansion in the other.

For a unit $e\in E(z_*)$, the area spanned by $DF^j e,DF^j V$ tends to zero in the contracting direction. Since $F$ preserves area, $e,V$ are collinear. This contradicts boundedness in the expanding direction.

Put $s_n(z)=\|DF^n(z)\|$, $b_n=\log s_n$ and
$H=\max_{\mathcal M}\max(\|DF\|,\|DF^{-1}\|)$. We claim that
\[
 \liminf_{n\to\infty}\frac1n\min_{z\in\mathcal M}b_n(z)=0.
\]
Since $b_n\ge0$, failure of the claim gives $s_n(z)\ge e^{cn}$ for some $c>0$ and all large $n$, uniformly in $z$.

For large $n$ write $B=DF^n(z)$. The eigenvalues of $B^{\mathsf T}B$ are $s_n(z)^{-2}<s_n(z)^2$, so the eigenspace $E_n(z)$ for the smaller eigenvalue is a line varying continuously with $z$. Every unit $v$ satisfies $\|DF^n(z)v\|\ge s_n(z)\sin\angle(v,E_n(z))$. For $v\in E_{n+1}(z)$ of norm one, $\|DF^n(z)v\|\le H/s_{n+1}(z)$, so
\[
 \sin\angle(E_{n+1}(z),E_n(z))\le\frac{H}{s_{n+1}(z)s_n(z)} .
\]
The denominators grow at least as $e^{c(2n+1)}$. Since $\vartheta\le(\pi/2)\sin\vartheta$ for $0\le\vartheta\le\pi/2$, the acute angles are uniformly summable, giving a continuous limit $E$. Applying the singular-line bound at $Fz$ to $DF(z)v/\|DF(z)v\|$ gives
\[
 \sin\angle(DF(z)E_{n+1}(z),E_n(Fz))\le\frac{H}{s_{n+1}(z)s_n(Fz)} .
\]
Letting $n\to\infty$ gives $DF(z)E(z)=E(Fz)$, contrary to the absence of a continuous invariant line field. This proves the claim.

Choose $n_i\to\infty$ and $z_i$ with $b_{n_i}(z_i)/n_i\to0$. For each nonempty relatively open $U\subset\mathcal M$, the sets $F^{-r}U$, $r\ge0$, cover $\mathcal M$ by minimality. A finite subcover gives a common bound $R$ on the first hitting time of $U$. Choose $r_i\le R$ with $F^{r_i}z_i\in U$. Differentiating $F^n\circ F^r=F^r\circ F^n$ gives
\[
 DF^n(F^r z)=DF^r(F^n z)\,DF^n(z)\,DF^r(z)^{-1}.
\]
Thus $b_n(F^r z)\le b_n(z)+2r\log H$ for $r\ge0$. Hence for every $N$ and $\varepsilon>0$ both open sets
\[
 \bigcup_{n\ge N}\{b_n/n<\varepsilon\},\qquad
 \bigcup_{n\ge N}\{b_n/n>\chi-\varepsilon\}
\]
are dense in $\mathcal M$. For the first union, choose $i$ with
$n_i\ge N$ and $(b_{n_i}(z_i)+2R\log H)/n_i<\varepsilon$.
Then $F^{r_i}z_i\in U$ belongs to that union. For the second, full
support gives $\mu(U)>0$. Select $z\in U$ with $b_n(z)/n\to\chi$
and take $n\ge N$ sufficiently large.

Intersect the displayed open sets over $N\ge1$ and $\varepsilon=1/k$, $k\ge1$. Baire's theorem makes their intersection a dense $G_\delta$. There the lower limit is zero since $b_n\ge0$, and the upper limit is $\chi$ by \eqref{eq:uniform-upper}. Its $\mu$-measure is zero by the almost-sure limit.
\end{proof}

\begingroup
\begin{remark}[Regularity of the positive-exponent support]
In Theorem~\ref{thm:positive}, the support $\mathcal M$ is
$C^1$-irregular at $\mu$-almost every point and $C^1$-regular on a
dense $G_\delta$ subset of $\mathcal M$, by Arnaud's
Theorems~2 and~4 \cite{ArAnn11}.
\end{remark}
\endgroup

\subsection[Realization at prescribed positive length]{Realization at prescribed positive length}\label{sec:positive-length-realization}
We vary the projected length of {an Aubry--Mather Cantor set}. The Jacobi
equation along its orbits is preserved when the distribution of length
on the rotation circle satisfies \eqref{eq:phase-measure-jacobi}.

\begin{placementproposition}[Deformation of the projected length]\label{prop:positive-placement}
Let $g_0$ be an increasing bi-Lipschitz circle lift with a minimal Cantor
set $K_0$ of length zero. Let $\pi_0$ be a continuous nondecreasing
degree-one lift with $\pi_0g_0=\mathcal{R}\pi_0$, where $\mathcal{R}(t)=t+\alpha$ and
$\alpha$ is irrational. Suppose that
\[
 \phi_0=g_0+g_0^{-1}-2\Id\in C^\infty(\T),\qquad Q_0=\phi_0'.
\]
On the lift set $P_0(\theta)=\min\pi_0^{-1}(\{\theta\})$ and
$\Psi(\theta)=Q_0(P_0(\theta))$. The periodic function $\Psi$ is bounded
and Borel because $P_0$ is monotone. Let $m$ be any nonatomic
probability on the phase circle and $D_m$ a degree-one lift of its
distribution function. For $0<s<1$ put
\[
 H_s(x)=(1-s)x+sD_m(\pi_0x),\quad K_s=H_s(K_0),\quad
 g_s=H_sg_0H_s^{-1},\quad \phi_s=g_s+g_s^{-1}-2\Id .
\]
Then $H_s$ is an increasing homeomorphism and $|K_s|_1=s$.
The following are equivalent:
\begin{enumerate}
\item $\phi_s\in C^1(\T)$ for some $0<s<1$.
\item The measure $m$ satisfies the Jacobi equation on the phase circle
\begin{equation}\label{eq:phase-measure-jacobi}
 m(\mathcal{R}(\mathcal{A}))+m(\mathcal{R}^{-1}(\mathcal{A}))=\int_{\mathcal{A}}(2+\Psi)\,dm
 \qquad(\mathcal{A}\subset\T\text{ Borel}).
\end{equation}
\item $\phi_s\in C^{1,1}(\T)$ for every $0<s<1$.
\end{enumerate}

Assume \eqref{eq:phase-measure-jacobi} for the rest of the proposition
and fix any $s\in(0,1)$. Then $g_s$ is bi-Lipschitz. For the exact positive
twist map $F_{\phi_s}$ of \eqref{in:map}, the graph of $g_s-\Id$
over $K_s$ is {an Aubry--Mather Cantor set of rotation number} $\alpha$.
With $\pi_s=\pi_0H_s^{-1}$ and $\mu_K$ the invariant probability of $g_s$,
\[
 (\pi_s)_*(\mathbf{1}_{K_s}\,dx)=s\,m,\qquad (\pi_s)_*\mu_K=d\theta .
\]

The coefficients satisfy $\phi_s'(H_s x)=Q_0(x)$ on the whole circle.
Consequently the two twist maps have the same derivative matrix, in standard coordinates, at corresponding points of their invariant graphs. For every $0<s<1$, the regularity of the new perturbation is given by
\[
 \begin{aligned}
 \phi_s &\in C^\infty(\T)
   &&\text{if } Q_0'|_{K_0}=0,\\
 \phi_s &\in C^{1,1}(\T)\setminus C^2(\T)
   &&\text{if } Q_0'(x)\ne0 \text{ for some } x\in K_0 .
 \end{aligned}
\]
In the first case,
\[
 \phi_s^{(k+1)}(H_s x)=(1-s)^{-k}Q_0^{(k)}(x)
 \qquad(k\ge0).
\]
\end{placementproposition}

\begin{proof}
The closures of the gaps of $K_0$ are precisely the intervals
$\pi_0^{-1}(\{\theta\})$ of positive length. Indeed, the iterates of a gap
are disjoint, since a return of the gap would fix its two boundary
points under the same iterate of $g_0$. Their lengths tend to zero,
while the lengths of their phase images agree. Uniform continuity of
$\pi_0$ thus makes it constant on the gap. Conversely, the interior of
$\pi_0^{-1}(\{\theta\})$ wanders under $g_0$ and cannot meet the minimal
set $K_0$. Only countably many phases have preimages of positive length.

The lift $D_m$ is continuous since $m$ has no atoms, and
$D_m(b)-D_m(a)=m([a,b))$ for the periodically extended measure.
Consequently $H_s$ has degree one, its inverse $h$ is $(1-s)^{-1}$-Lipschitz,
and $H_s$ is affine of slope $1-s$ on each gap. Its Stieltjes measure is
\[
 dH_s=(1-s)\,dx+s(P_0)_*m .
\]
For $x<y$ on the lift, the sets $P_0^{-1}([x,y))$ and
$[\pi_0x,\pi_0y)$ can differ only at $\pi_0x$ and $\pi_0y$, a
set of zero $m$-mass. This proves the Stieltjes identity on intervals.
Since $H_s$ is an increasing homeomorphism, $|H_s(B)|_1=dH_s(B)$
for Borel $B\subset\T$, first for arcs and then by uniqueness of
measures. As $|K_0|_1=0$ and $P_0$ takes values in $K_0$, applying
this formula to $B=K_0\cap\pi_0^{-1}(\mathcal{A})$ gives
\[
 |K_s\cap\pi_s^{-1}(\mathcal{A})|_1=s\,m(\mathcal{A})\qquad(\mathcal{A}\subset\T\text{ Borel}).
\]

Set $a=1-s$, $h=H_s^{-1}$ and
$\omega_m(\mathcal{A})=m(\mathcal{R}(\mathcal{A}))+m(\mathcal{R}^{-1}(\mathcal{A}))-2m(\mathcal{A})$. Fix $x<y$ and write
$\mathcal{A}=[\pi_0x,\pi_0y)$ on the lift. The identity
$\phi_s(H_sx)=H_s(g_0x)+H_s(g_0^{-1}x)-2H_sx$ gives
\begin{equation}\label{eq:placement-increments}
 \phi_s(H_sy)-\phi_s(H_sx)
 =a\bigl(\phi_0(y)-\phi_0(x)\bigr)+s\,\omega_m(\mathcal{A}).
\end{equation}
On the other hand, change of variables for the increasing homeomorphism
$H_s$ and the formula for $dH_s$ give
\[
 \int_{H_sx}^{H_sy}Q_0(hv)\,dv
 =\int_{[x,y)}Q_0\,dH_s
 =a\bigl(\phi_0(y)-\phi_0(x)\bigr)+s\int_{\mathcal{A}} \Psi\,dm .
\]
When $x$ and $y$ belong to the same gap, $\mathcal{A}$ is empty. The preceding identities then give $\phi_s'=Q_0\circ h$ on the image of that gap. If $\phi_s$ is $C^1$, density
of the gaps extends the identity to $\T$. Comparing the two displays
gives $\omega_m(\mathcal{A})=\int_{\mathcal{A}} \Psi\,dm$. Every phase interval occurs in this
way, hence the equality holds on Borel sets. Conversely,
\eqref{eq:phase-measure-jacobi} makes the two increments equal for
every $x<y$. The fundamental theorem of calculus gives
$\phi_s'=Q_0\circ h$, a Lipschitz function, for every $s$.

Let $C=2+\|\Psi\|_\infty$. Positivity in \eqref{eq:phase-measure-jacobi}
gives $m(\mathcal{R}^{\pm1}(\mathcal{A}))\le C m(\mathcal{A})$. Applying this estimate to $\mathcal{R}^{\pm1}(\mathcal{A})$ with the inverse translation yields $m(\mathcal{R}^{\pm1}(\mathcal{A}))\ge C^{-1}m(\mathcal{A})$. In particular
$\supp m$ is the whole phase circle by minimality of $\mathcal{R}$.
{Let $\lambda=d((\mathcal R^{-1})_*m)/dm$. The bounds above give
$C^{-1}\le\lambda\le C$ almost everywhere. By change of variables,
for bounded Borel $v$,
\[
 \int_{\mathcal R(\mathcal A)}v\,dm
   =\int_{\mathcal A}(v\circ\mathcal R)\lambda\,dm .
\]
In particular $d(\mathcal R_*m)/dm=1/(\lambda\circ\mathcal R^{-1})$.}
{Thus \eqref{eq:phase-measure-jacobi} is equivalent to
the existence of a measurable $\lambda>0$, bounded above and away
from zero $m$-almost everywhere, with}
\begin{equation}\label{eq:conformal}
 \begin{aligned}
 m(\mathcal{R}(\mathcal{A}))&=\int_{\mathcal{A}}\lambda\,dm &&(\mathcal{A}\text{ Borel}),\\
 \Psi(\theta)&=\lambda(\theta)+1/\lambda(\mathcal{R}^{-1}\theta)-2
                    &&(m\text{-a.e. }\theta).
 \end{aligned}
\end{equation}
The increment of $g_s$ on $[H_sx,H_sy]$ is
$a(g_0(y)-g_0(x))+s\,m(\mathcal{R}(\mathcal{A}))$, whereas
$H_sy-H_sx=a(y-x)+s\,m(\mathcal{A})$. The two bounds on $m(\mathcal{R}(\mathcal{A}))$ and the
bi-Lipschitz bounds on $g_0$ yield the same property for $g_s$.
Proposition~\ref{in:herman} gives exactness, invariance of the graph and
calibration of its orbits. Conjugacy preserves minimality on $K_s$.
{By the circle-dynamics argument of Section~\ref{sec:basics}, the
unique invariant probability is $\mu_K=(H_s\circ P_0)_*d\theta$ on
the circle, with support $K_s$. Indeed, every invariant probability
projects to $d\theta$, and only countably many phases have more than
one preimage.}

For $t\in\{0,s\}$ put $u_t=g_t-\Id$. Differentiating \eqref{in:map} at $\iota_{u_t}(x)$ gives
\[
 DF_{\phi_t}(\iota_{u_t}(x))=
 \begin{pmatrix}1&1\\ \phi_t'(g_tx)&1+\phi_t'(g_tx)\end{pmatrix}.
\]
{At the point with base coordinate $H_s x$ the lower left entry is
$\phi_s'(g_sH_sx)=Q_0(g_0x)$. Thus the one-step matrices agree
in the standard coordinates on $\T\times\R$. Multiplying them
at consecutive base points gives
\[
 DF_{\phi_s}^{\,n}(\iota_{u_s}(H_sx))
 =DF_{\phi_0}^{\,n}(\iota_{u_0}(x))\qquad(x\in\T,\ n\in\Z),
\]
using the inverse matrices along the backward orbit when $n<0$.} {In the same coordinates the vertical is the line $\mathbb R(0,1)$
at every point. Thus \eqref{eq:green-definitions} gives the same
$G_-$ and $G_+$ at corresponding graph points.}

To prove necessity, suppose $\phi_s\in C^2$. Since $h$ is increasing
and absolutely continuous, $\int_{K_s}h'\,dx=|h(K_s)|_1=0$.
The equality $\int_B h'\,dx=|h(B)|_1$ follows first for intervals $B$ by absolute continuity, and then for Borel sets by uniqueness of measures. Thus
$\phi_s''=(Q_0'\circ h)h'=0$ almost everywhere on $K_s$.
{In fact $\mathbf{1}_{K_s}\,dx$ has support $K_s$. To see this,
let $U$ be a sufficiently short open arc about $z\in K_s$ and work on a local lift.
The map $\pi_s$ cannot be constant throughout $U$, since the
interior of each nontrivial level interval is a gap. Choose
$c<d$ in $U$ with $0<\pi_s d-\pi_s c<1$. The open phase interval
$J=(\pi_s c,\pi_s d)$ satisfies $\pi_s^{-1}(J)\subset U$ on the
circle. Hence
\[
 |K_s\cap U|_1\ge s\,m(J)>0 .
\]
Here the last inequality uses the full support of $m$, proved above
from the phase equation. As $\phi_s''$ is continuous, its
almost-everywhere vanishing on $K_s$ gives vanishing at every point
of $K_s$.}
In each gap $\phi_s''=(1-s)^{-1}Q_0'\circ h$.
The gaps are dense, whence $Q_0'=0$ on $K_0$.

Conversely, suppose $Q_0'|_{K_0}=0$. Since $K_0$ is perfect, differentiating this identity along sequences
in $K_0$ gives $Q_0^{(j)}|_{K_0}=0$ for every $j\ge1$. On an image gap,
differentiation of $Q_0^{(k)}\circ H_s^{-1}$ gives
$(1-s)^{-1}Q_0^{(k+1)}\circ H_s^{-1}$. At $H_s x$ with $x\in K_0$,
$Q_0^{(k)}(z)-Q_0^{(k)}(x)=o(|z-x|)$ and
$|z-x|\le(1-s)^{-1}|H_s z-H_s x|$. The same derivative formula holds
there, with value zero. Its right-hand side is continuous, so induction
gives all the asserted derivatives.
\end{proof}

\begingroup
\begin{proposition}[Local deformation in the smooth topology]\label{prop:smooth-length-deformation}
In Proposition~\ref{prop:positive-placement}, fix the lifts $\pi_0,D_m$.
Suppose that $m$ satisfies \eqref{eq:phase-measure-jacobi} and that
$Q_0'|_{K_0}=0$. Extend the family to $s=0$ by setting $H_0=\Id$. For each integer $k\ge0$ and
$0<\delta<1$ there is a constant $C_{k,\delta}$ such that
\[
 \|\phi_s-\phi_t\|_{C^k(\T)}\le C_{k,\delta}|s-t|,
 \qquad 0\le s,t\le 1-\delta .
\]
Consequently, given a $C^\infty$ neighborhood of $\phi_0$, every sufficiently small $s>0$ is the projected length of {an Aubry--Mather Cantor set} for $F_{\phi_s}$ with $\phi_s$ in that neighborhood. The derivative matrices
along corresponding graph orbits agree with those of $F_{\phi_0}$.
\end{proposition}
\endgroup
\begin{proof}
Put $B=D_m\circ\pi_0-\Id$ and $h_s=H_s^{-1}$. The function $B$ is
periodic. Since $H_s=\Id+sB$ and $\Lip(h_s)\le\delta^{-1}$,
comparison at $H_t(x)$ gives
\[
 \|h_s-h_t\|_\infty\le\delta^{-1}\|H_s-H_t\|_\infty
 =\delta^{-1}\|B\|_\infty |s-t|.
\]
For $j\ge1$ Proposition~\ref{prop:positive-placement} gives
\[
 \phi_s^{(j)}=(1-s)^{1-j}Q_0^{(j-1)}\circ h_s ,
\]
also at $s=0$. The factor $(1-s)^{1-j}$ is bounded and Lipschitz
on $[0,1-\delta]$, and $Q_0^{(j-1)}$ is Lipschitz on $\T$.
Combining the inverse estimate with this identity gives the claimed bound for each derivative of positive order.
The difference $\phi_s-\phi_t$ has mean zero by
Proposition~\ref{in:herman}, so its supremum norm is bounded by
$\|\phi_s'-\phi_t'\|_\infty$. Thus $\phi_s\to\phi_0$ in $C^\infty$
as $s\downarrow0$. The length and matrix identities follow from
Proposition~\ref{prop:positive-placement}.
\end{proof}

\begingroup
\begin{proposition}[Obstruction to real analyticity]\label{prop:analytic-obstruction}
Under the hypotheses of Proposition~\ref{prop:positive-placement},
the perturbation $\phi_s$ is not real analytic for any $0<s<1$.
\end{proposition}
\endgroup
\begin{proof}
{If $\phi_s$ were real analytic, Proposition~\ref{prop:positive-placement}
would give $Q_0'|_{K_0}=0$ and $\phi_s''|_{K_s}=0$.
Since $K_s$ has positive length, the identity theorem would give
$\phi_s''=0$ throughout $\T$. Periodicity and zero mean would then
give $\phi_s=0$. For the shear $F_0(x,y)=(x+y,y)$ each irrational
orbit is dense in its horizontal circle. This contradicts the existence
of the irrational Aubry--Mather Cantor set in
Proposition~\ref{prop:positive-placement}.}
\end{proof}

\begin{proposition}[Realization of a prescribed phase measure]\label{prop:phase-inverse}
Let $\mathcal{R}=\mathcal{R}_\alpha$ be an irrational rotation, $\Psi\in C(\T,\R)$,
and $m$ a nonatomic probability on $\T$. Fix $0<s<1$.
Equation~\eqref{eq:phase-measure-jacobi} holds if and only if
there exists a $C^1$ map $F_\phi$ of the form \eqref{in:map} with an
invariant Lipschitz graph $\iota_u(\T)$ having the following properties.
The induced map $g=\Id+u$ has a minimal Cantor set $K$ and a
nondecreasing degree-one semiconjugacy $\pi$ to $\mathcal{R}$, and
\[
 |K|_1=s,\qquad \pi_*(\mathbf{1}_K\,dx)=s\,m,\qquad
 \phi'|_K=(\Psi\circ\pi)|_K .
\]
{The set $\iota_u(K)$ is an Aubry--Mather Cantor set for $F_\phi$.} In constructing the map, one may choose the gaps of $K$ to form a single orbit.
\end{proposition}
\begin{proof}
Suppose first that such a graph exists. For a Borel set $\mathcal{A}\subset\T$
put $B=K\cap\pi^{-1}\mathcal{A}$. Then
$g^{\pm1}B=K\cap\pi^{-1}(\mathcal{R}^{\pm1}(\mathcal{A}))$. Both $g$ and
$g^{-1}=2\Id+\phi-g$ are Lipschitz. The change of variables formula
for increasing absolutely continuous maps gives
\[
 s\bigl(m(\mathcal{R}(\mathcal{A}))+m(\mathcal{R}^{-1}(\mathcal{A}))\bigr)
 =|gB|_1+|g^{-1}B|_1
 =\int_B(2+\phi')\,dx=s\int_{\mathcal{A}}(2+\Psi)\,dm .
\]

Conversely assume \eqref{eq:phase-measure-jacobi}. By
\eqref{eq:conformal}, the measure $\mathcal{A}\mapsto m(\mathcal{R}(\mathcal{A}))$ has a density
$\lambda$ with respect to $m$ bounded above and away from zero.
For each $j\in\Z$ let $p_j$ be the density of $\mathcal{A}\mapsto m(\mathcal{R}^j(\mathcal{A}))$.
Applying \eqref{eq:phase-measure-jacobi} to $\mathcal{R}^j(\mathcal{A})$
gives the recurrence below by equality of densities. Applying the
first identity of \eqref{eq:conformal} to the same set gives the
ratio $p_{j+1}/p_j$. Quasi-invariance makes each $p_j$ positive
almost everywhere. Intersecting the full-measure sets for all $j$
and all their translates gives a single invariant set on which
\[
 p_0=1,\qquad p_{j+1}=(\lambda\circ \mathcal{R}^j)p_j,\qquad
 p_{j+1}+p_{j-1}=(2+\Psi\circ \mathcal{R}^j)p_j .
\]
Since $\int p_j\,dm=1$, for each $\varepsilon>0$ the sum of
$m\{p_j>e^{\varepsilon |j|}\}$ over $j\ne0$ is bounded by
$\sum_{j\ne0}e^{-\varepsilon |j|}$. Borel--Cantelli, applied to
$\varepsilon=1/k$, $k\ge1$, yields a phase $\theta$ at which $p_j(\theta)>0$
for all $j$ and $\limsup_{|j|\to\infty}|j|^{-1}\log p_j(\theta)\le0$.

Apply Theorem~\ref{thm:realization} with base $\mathcal{R}$, coefficient $\Psi$,
{$\mathcal O=\{\mathcal{R}^j\theta:j\in\Z\}$} and $\sigma=0$. This gives
$g_0,\pi_0,K_0$ with $|K_0|_1=0$ and a continuous derivative
$Q_0=\phi_0'$ equal to $\Psi\circ\pi_0$ on $K_0$.
Form $H_s,g_s,K_s$ as in Proposition~\ref{prop:positive-placement} and
put $\pi_s=\pi_0 H_s^{-1}$. For the two increment identities in that proof it suffices that $\phi_0\in C^1$.
Indeed, the change of variables for $dH_s$ and
\eqref{eq:placement-increments} give, for all $x<y$ on the lift,
\[
 \phi_s(H_sy)-\phi_s(H_sx)=\int_{H_sx}^{H_sy}Q_0(H_s^{-1}v)\,dv .
\]
The integrand is continuous, so $\phi_s\in C^1$ and its derivative
on $K_s$ is $\Psi\circ\pi_s$. The length calculation gives
$(\pi_s)_*(\mathbf{1}_{K_s}\,dx)=s\,m$. The two bounds on $\lambda$ give
the bi-Lipschitz bounds on $g_s$ as in the proof of
Proposition~\ref{prop:positive-placement}. The conjugacy preserves the
single gap orbit and Proposition~\ref{in:herman} gives the minimizing
property.
\end{proof}

\paragraph{A criterion on the multiplier.}
For a prescribed multiplier $\lambda$, we first solve the measure
identity $m(\mathcal{R}(\mathcal{A}))=\int_{\mathcal{A}}\lambda\,dm$. The second identity
in \eqref{eq:conformal} then specifies its Jacobi coefficient
$m$-almost everywhere.
\begin{lemma}\label{lem:conformal}
Let $\mathcal{R}=\mathcal{R}_\alpha$ be any irrational rotation, let $f$ be a real
right-continuous function of bounded variation on $\T$, and set
$\lambda=e^f$. {A probability $m$ satisfying
$m(\mathcal{R}(\mathcal{A}))=\int_{\mathcal{A}}\lambda\,dm$
for every Borel set $\mathcal{A}$ exists if and only if
$\int_\T f\,d\theta=0$. In that case it is unique, nonatomic and
has full support.}
\end{lemma}
\begin{proof}
{Let $q$ be a convergent denominator and put $S_q f(\theta)
=\sum_{j=0}^{q-1}f(\mathcal R^j\theta)$. With $p/q$ the corresponding
convergent, the points $\theta+jp/q$, $0\le j<q$, form a uniform
grid. Replacing $p/q$ by $\alpha$ moves them in one direction
by less than $1/q$. Thus the count in a half-open arc differs from
$q$ times its length by at most three. Integrating this bound against
the variation measure of $f$ gives, in particular,
\begin{equation}\label{eq:multiplier-return}
 \biggl|S_q f(\theta)-q\int_\T f\,d\theta\biggr|
 \le 4\operatorname{Var}(f).
\end{equation}
Any conformal probability satisfies $\int e^{S_q f}\,dm=1$.
The estimate, divided by $q$ after taking logarithms of the upper and
lower bounds for this integral, forces $\int_\T f\,d\theta=0$.

For zero mean, existence and uniqueness follow from Conze and
Guivarc'h \cite[Theorem~5.6, p.~475]{h-CG}, whose equation here is
$(\mathcal R^{-1})_*m=e^f m$. The support is closed and invariant
under the irrational rotation, since $e^f$ is bounded above and away
from zero. It is therefore the whole circle. If $\theta$ were an atom,
iteration on its singleton and \eqref{eq:multiplier-return} would give
\[
 m(\{\mathcal R^q\theta\})=e^{S_q f(\theta)}m(\{\theta\})
 \ge e^{-4\operatorname{Var}(f)}m(\{\theta\})
\]
at infinitely many distinct points. This contradicts finiteness of $m$.}
\end{proof}

\begin{proposition}[Uniqueness of the length distribution]\label{prop:phase-law-unique}
Under the hypotheses on $g_0$ of Proposition~\ref{prop:positive-placement},
suppose there is a right-continuous $f$ of bounded variation with
$\int_\T f\,d\theta=0$ such that, outside a countable set,
\[
 \Psi=\lambda+1/(\lambda\circ \mathcal{R}^{-1})-2,\qquad \lambda=e^f .
\]
There is exactly one nonatomic probability satisfying
\eqref{eq:phase-measure-jacobi}: the conformal probability of
Lemma~\ref{lem:conformal}.
\end{proposition}
\begin{proof}
{The conformal probability is nonatomic, so the countable exceptional
set in the hypothesis has zero mass. The two identities in
\eqref{eq:conformal} therefore give \eqref{eq:phase-measure-jacobi}.
Conversely, let $m$ be a nonatomic solution} of \eqref{eq:phase-measure-jacobi}
and let $b$ be the density of $\mathcal{A}\mapsto m(\mathcal{R}(\mathcal{A}))$ with respect to $m$.
By quasi-invariance, on an invariant set of full $m$-measure,
\[
 b(\theta)+1/b(\mathcal{R}^{-1}\theta)
   =2+\Psi(\theta)=\lambda(\theta)+1/\lambda(\mathcal{R}^{-1}\theta).
\]
Fix such a phase and normalize $p_0=v_0=1$. The ratios
$p_{j+1}/p_j=\lambda(\mathcal{R}^j\theta)$ and $v_{j+1}/v_j=b(\mathcal{R}^j\theta)$
define positive solutions of the same Jacobi equation. {At each convergent denominator $d$, \eqref{eq:multiplier-return}
bounds} $p_d$ and $p_{-d}$ above uniformly.
Indeed, $\log p_d=S_df(\theta)$ and
$\log p_{-d}=-S_df(\mathcal{R}^{-d}\theta)$, so the same return bound
applies for both signs. The bound on $\lambda$ also controls
$p_{d+1}$ and $p_{-d+1}$.
Thus $\sum_j(p_jp_{j+1})^{-1}$ diverges on each half-line. The
Wronskian $W=p_jv_{j+1}-p_{j+1}v_j$ of those two solutions is constant and gives
\[
 \frac{v_{j+1}}{p_{j+1}}-\frac{v_j}{p_j}=\frac{W}{p_jp_{j+1}} .
\]
Positivity in both directions forces $W=0$, hence $v=p$. At $j=1$
{this gives $b=\lambda$ $m$-almost everywhere. Thus $m$ satisfies the
first-order conformal equation, whose solution is unique by
Lemma~\ref{lem:conformal}.}
\end{proof}

In particular, let $\lambda$ be a positive right-continuous step function with finitely
many jumps and $\int_\T\log\lambda\,d\theta=0$. For a null Cantor set
and a smooth $\phi_0$ as in Proposition~\ref{prop:positive-placement}, it
suffices to check the trace identity at singleton phases outside the
jumps of $\lambda$ and $\lambda\circ \mathcal{R}^{-1}$. The excluded phases have
zero conformal measure. Singleton points over the remaining phases are
dense in $K_0$, so $Q_0(K_0)$ is contained in the finite range of the
trace and its one-sided limits. Continuity makes $Q_0$ locally constant
relative to $K_0$. Since $K_0$ is perfect, $Q_0'=0$ there, and
Proposition~\ref{prop:positive-placement} gives a $C^\infty$
realization for every $0<s<1$.

\subsection[Prescribed projected length for smooth twist maps]{\texorpdfstring{{Prescribed projected length for smooth twist maps}}{Prescribed projected length for smooth twist maps}}\label{sec:placement}
We apply Proposition~\ref{prop:positive-placement} to both families of densities from Section~\ref{sec:arith}. For the oscillating densities of Theorem~\ref{thm:smooth} and for the choice $\Theta=0$ in Lemma~\ref{lem:gap-data}, we first place the gaps using only the atomic measure. In both cases $|K_0|_1=0$, and
\eqref{gl:global-coefficient} gives a smooth $Q_0=\phi_0'$.
If $\pi_0^{-1}(\{\theta\})=\{x\}$, then $Q_0(x)=\chi(\theta)$. At the
left and right ends of a gap over $\theta$, $Q_0$ takes the values
$\chi(\theta^-)$ and $\chi(\theta^+)$, respectively. Thus $Q_0(K_0)$ is finite.
Since $Q_0$ is continuous, its restriction to $K_0$ is locally constant. Taking difference quotients along the perfect set $K_0$ gives $Q_0'|_{K_0}=0$. The multiplier $\lambda$ in \eqref{ar:fields} has
$\int_\T\log\lambda\,d\theta=0$. Its trace agrees with
$Q_0\circ P_0$ {outside the rotation orbits of $0$ and $1/2$}, so
{the nonatomic probability $m$ of Lemma~\ref{lem:conformal}
satisfies \eqref{eq:phase-measure-jacobi} for both choices, since the
two exceptional orbits are countable and therefore $m$-null.
Proposition~\ref{prop:phase-law-unique} identifies $m$ as the unique
nonatomic solution in each case.} Proposition~\ref{prop:positive-placement}
then gives a smooth realization for each $0<s<1$.

In this subsection $\alpha=\alpha_*$ and $\mathcal{R}=\mathcal{R}_\alpha$.
In either realization put $\lambda_K(x)=\lambda(\theta)$ if
$\pi_s^{-1}(\{\theta\})=\{x\}$. If $\pi_s^{-1}(\{\theta\})=[a,b]$ on the
lift with $a<b$, put $\lambda_K(a)=\lambda(\theta^-)$ and
$\lambda_K(b)=\lambda(\theta^+)$. A gap was inserted at every
jump of $\lambda$, so $\lambda_K$ is continuous on $K_s$.
For $x\in K_s$ put $x_i=g_s^ix$, $p_0=1$ and
$p_{i+1}=\lambda_K(x_i)p_i$. The coefficient identity in
Proposition~\ref{prop:positive-placement} gives
\[
 2+\phi_s'(x_i)=\lambda_K(x_i)+\lambda_K(x_{i-1})^{-1},
 \qquad p_{i+1}+p_{i-1}=(2+\phi_s'(x_i))p_i .
\]
Since $g_s$ is increasing, it sends left ends of gaps to left ends and
right ends to right ends. The same one-sided values therefore apply
along the whole orbit.
Lemma~\ref{ar:grid} bounds $p_i p_{i+1}$ above for $i=\pm q_n$.
{Both sums in \eqref{sharp:two-resistances} diverge. Hence the
two Green slopes at $\iota_{u_s}(x)$ equal $p_1-1$ by
\eqref{eq:green-capacity}. Lemma~\ref{sharp:capacity} gives strict
differentiability of $u_s$ there. Since $g_s=\Id+u_s$, we obtain}
\begin{equation}\label{eq:recurrent-slope}
 g_s'(x)=\lambda_K(x)\qquad(x\in K_s).
\end{equation}

\begin{proposition}[A single singular orbit and prescribed recurrent length]\label{prop:joint-example}
For $\alpha_*$ in \eqref{in:frequency} and every $0<s<1$ there is a
$C^\infty$ map $F_{\phi_s}$ of the form \eqref{in:map} with an invariant
Lipschitz graph $\iota_{u_s}(\T)$ of rotation number $\alpha_*$. The
induced map $g_s=\Id+u_s$ has a minimal Cantor set $K_s$ such that
\[
 |K_s|_1=s,\qquad
 N(u_s)=\{g_s^j(x_s):j\in\Z\}
\]
for some $x_s$ in a wandering interval. The set $\iota_{u_s}(K_s)$ is
action minimizing. At each $g_s^j(x_s)$ the left and right difference
quotients of $u_s$ have the same nondegenerate interval of accumulation
values as in \eqref{gl:full-secants}.
\end{proposition}

\begin{proof}
Take the oscillating densities of Theorem~\ref{thm:smooth}. Write
$g_0,K_0,u_0,x_*$ for the resulting circle map, minimal set, graph
function and singular point. The preceding construction gives the
smooth perturbation $\phi_s$ and {the Aubry--Mather Cantor set of projected
length} $s$.

Put $x_s=H_sx_*$ and $u_s=g_s-\Id$. On a lifted gap $J$ and its image
$g_0(J)$ the map $H_s$ is affine of the same slope $1-s$. Hence for
distinct $x,y\in J$,
\[
 \frac{u_s(H_sy)-u_s(H_sx)}{H_sy-H_sx}
   =\frac{g_0(y)-g_0(x)}{y-x}-1
   =\frac{u_0(y)-u_0(x)}{y-x}.
\]
This identifies both one-sided accumulation intervals at every
$g_s^j(x_s)$ and preserves differentiability elsewhere in the gaps.

On $K_s$, strict differentiability follows from \eqref{eq:recurrent-slope} and its proof.
\end{proof}

\phantomsection\label{proof:prescribed-length}
\noindent\emph{Proof of Theorem~\ref{th:main}.}
We now take $\Theta=0$, so that $g_s$ is smooth on each complementary interval of $K_s$.
Write $\pi=\pi_s$, $g=g_s$, $\phi=\phi_s$ and $Q=\phi'$. Let $\nu_0$
be the normalized atomic measure of the two jump orbits. On every gap
$H_s$ multiplies length by $1-s$, hence the charts are precisely those of
\eqref{gl:charts} with $\kappa=(1-s)/\sum_j(w_j+\widehat w_j)$. The
identity $Q(H_s x)=Q_0(x)$ preserves the two exterior values of
the trace at the left and right ends of each gap. On the phase circle we have
\begin{equation}\label{eq:length-push}
 \pi_*dx=\nu_s=(1-s)\nu_0+sm,\qquad
 \pi_*(\mathbf{1}_{K_s}\,dx)=s\,m,\qquad
 \pi_*\mu_K=d\theta .
\end{equation}
The last identity follows from unique ergodicity of $\mathcal{R}$ and
Lemma~\ref{lem:ordered-insertion}, with $\mu_K=P_*d\theta$ for the left-continuous
generalized inverse $P$ associated to this placement. Set $u=g-\Id$ and $M_s=\iota_u(K_s)$. By \eqref{eq:cal}, every orbit in $M_s$ is globally minimizing. {The restriction to $M_s$ is uniquely ergodic, with
$\mu_s=(\iota_u)_*\mu_K$. Its support is all of $M_s$, since $M_s$
is minimal and the support is a nonempty closed invariant subset.}
The projection $\pi_1$ is $1$-Lipschitz, and $\iota_u$ is Lipschitz, so
\[
 |K_s|_1=s,\qquad s\le\mathcal H^1(M_s)\le\operatorname{Lip}(\iota_u)s .
\]

{In particular $0<\mathcal H^1(M_s)<\infty$, so $\dim_H M_s=1$.}

\subsubsection[Removal of the invariant circle]{{Removal of the invariant circle}}\label{sec:thm-eight-finish}

\begin{proof}[Completion of the proof of Theorem~\ref{th:main}]
Let $V'=\phi$ with $V$ periodic. In a single gap of $K_s$ choose a
nonnegative smooth function $B$ of compact support so that $W=V+B$
satisfies, at some $x_*$ in the gap,
\begin{equation}\label{eq:negative}
 2+W''(x_*)<0.
\end{equation}
To obtain \eqref{eq:negative}, multiply a nonnegative bump with a nondegenerate maximum at $x_*$ by a sufficiently large constant.
For $z=(x,y)\in M_s$ the first coordinate $X=x+y$ of the next
point belongs to $K_s$. The compact sets $K_s$ and $\supp B$ are
disjoint, so $B'=0$ on an open neighborhood of $K_s$.
Pulling this neighborhood back by $(x,y)\mapsto x+y\bmod1$ shows
that $F_{W'}=F_\phi$ on a neighborhood of $M_s$.
{In particular the dynamics and the derivative along every orbit in $M_s$ agree for the two maps.}

{Put $U(x)=\int_0^x u(t)\,dt$, $c=U(1)$ and
$S_W(x,X)=\tfrac12(X-x)^2+W(X)$. By \eqref{eq:cal},
\begin{equation}\label{eq:bump-calibration}
 S_W(x,X)+U(x)-U(X)+\alpha_S(c)
 = S(x,X)+U(x)-U(X)+\alpha_S(c)+B(X)\ge0 .
\end{equation}
Equality holds exactly when $X=g(x)$ and $B(X)=0$, in particular
on every edge of $M_s$. Summing along a finite chain shows that
each orbit in $M_s$ still minimizes the action between its ends.

For an invariant probability of $F_{W'}$, the mean of the left side
of \eqref{eq:bump-calibration} is
$A_{S_W}(\nu)-c\rho(\nu)+\alpha_S(c)$, since $U-c\Id$ is periodic.
The measure $\mu_s$ attains zero and has rotation $\alpha_*$. Hence
\[
 \alpha_{S_W}(c)=\alpha_S(c),\qquad
 \beta_{S_W}(\alpha_*)=c\alpha_*-\alpha_{S_W}(c)=\beta_S(\alpha_*).
\]
A $c$-minimizing measure, or a measure realizing
$\beta_{S_W}(\alpha_*)$ at rotation $\alpha_*$, must give equality
in \eqref{eq:bump-calibration} almost everywhere. Its projection
is $g$-invariant because $X=g(x)$ on these edges. The projection
therefore equals $\mu_K$, and $y=X-x=u(x)$ determines the measure
as $\mu_s$.}

To verify the hull formulation in Herman's question, take any nondecreasing lift $v$ with $v(t+1)=v(t)+1$. The edge inequality for $S_W$ and periodicity of $U(v(t))-ct$ give
\[
 {\int_0^1 S_W(v(t),v(t+\alpha_*))\,dt\ge\beta_{S_W}(\alpha_*) .}
\]
{For the left-continuous hull $P$ of \eqref{eq:length-push},
$g(P(t))=P(t+\alpha_*)$ and $B(P(t+\alpha_*))=0$ for every $t$.
Thus $P$ attains the lower bound. The corresponding phase point in
the generating-function convention of \cite[pp.~182--183]{MY} is
\[
 \bigl(P(t),-\partial_1S_W(P(t),P(t+\alpha_*))\bigr)
 =\bigl(P(t),P(t+\alpha_*)-P(t)\bigr)=\iota_u(P(t))
\]
modulo integer horizontal translation. The values of $P$ include
the unique preimages and the left ends of all collapsed intervals.
The right ends are its right limits $P^+(t)$. These points exhaust
$K_s$, so the closure of the set of phase points is precisely $M_s$.}

{Suppose the open-cylinder map $F_{W'}$ has an essential
invariant circle $C$. Choose $L$ large enough that $C\subset\{|y|<L\}$.
Lemma~\ref{lem:compact-annulus-extension} realizes the same circle
in a compact annulus with invariant boundary. Birkhoff's graph theorem
\cite[Chap.~I]{Her} makes $C$ a Lipschitz graph. Its induced map has
degree one, since $F_{W'}$ is isotopic to the identity, and thus has
an increasing lift $h$. Graph invariance gives $h+h^{-1}=2\Id+W'$.
The left side is increasing, whereas the right side has negative
derivative at $x_*$ by \eqref{eq:negative}.}

{For the compact annulus normalize $W\le0$ by subtracting the
same constant $k$ from $V$ and $W$. This adds $k$ to both
$\alpha$-functions and subtracts $k$ from both $\beta$-functions.
With the cutoff $\zeta$ of Lemma~\ref{lem:compact-annulus-extension}, put}
\[
 S_L(x,X)=\tfrac12(X-x)^2+\zeta((X-x)/L)W(X)\ge S_W(x,X).
\]
Choose $L>\max(2,\|u\|_\infty)$ large enough that $(S_L)_{12}<0$.
The map generated by $S_L$ restricts to the compact annulus
$|y|\le3L$ with invariant boundary circles. It agrees with $F_{W'}$
on $|y|<L$. All edges of $M_s$ satisfy $|X-x|<L$ and hence
$S_L=S_W$ there. {The inequality $S_L\ge S_W$ preserves the
calibration on all competing finite chains. For every admissible hull
$v$, monotonicity and $0<\alpha_*<1$ give
\[
 0\le v(t+\alpha_*)-v(t)\le v(t+1)-v(t)=1<L.
\]
Hence $S_L$ and $S_W$ agree on the edges of every competing hull,
and have the same first derivatives there. The hull $P$ therefore
still gives $M_s$ in the compact annulus.} {For any invariant probability of the compact-annulus map, integrate
\eqref{eq:bump-calibration} with $S_L$ in place of $S_W$. The
integrand is still nonnegative, and $\mu_s$ still gives equality.
Thus, in the common normalization,
\[
 \alpha_{S_L}(c)=\alpha_{S_W}(c),\qquad
 \beta_{S_L}(\alpha_*)=\beta_{S_W}(\alpha_*).
\]
Equality again forces $X=g(x)$. At such an edge
$|X-x|\le\|u\|_\infty<L$, so $y=-\partial_1 S_L(x,X)=X-x$.
The preceding projection argument gives uniqueness of $\mu_s$ for
both minimization problems on the compact annulus.}
{For either realization, the union in Herman's problem
contains $M_s$ and therefore has Hausdorff dimension at least one.}
\end{proof}

\subsubsection[Regularity of the Aubry--Mather set]{{Regularity of the Aubry--Mather set}}\label{sec:geometry}

\begingroup
\begin{proposition}[Regularity and derivative growth]\label{prop:herman-additional}
Fix $0<s<1$. Let $F$ be either of the maps constructed in the proof of
Theorem~\ref{th:main}, and let $\mu_s$ be the unique invariant probability
on $M_s$.
\begin{enumerate}
\item The set $M_s$ lies on a $C^1$ graph. For every $0<\gamma\le1$,
no regular embedded $C^{1,\gamma}$ curve contains $M_s$.
\item For each $\varepsilon\in\{-1,1\}$,
\[
 \lim_{n\to\infty}\frac{1}{n}\log
     \max_{z\in M_s}\|DF^{\varepsilon n}(z)\|=0 .
\]
There is a sequence of integers $n_k\to\infty$ such that for
$\mu_s$-almost every $z\in M_s$,
\[
 \lim_{k\to\infty}\frac{\log
   \min_{\varepsilon\in\{-1,1\}}\|DF^{\varepsilon n_k}(z)\|}{\log n_k}
 =+\infty .
\]
\end{enumerate}
\end{proposition}
\endgroup

{\noindent\emph{Proof of Proposition~\ref{prop:herman-additional}, part~\textup{(i)}.}
Both maps agree with the auxiliary map $F_\phi$ on a neighborhood of $M_s$.
The reference graph $u=g-\Id$ therefore suffices to establish the
regularity assertion and to compute every derivative along $M_s$.} {In particular the Green bundles for both realizations at
$\iota_u(x)\in M_s$ are the common line
$\mathbb R(1,\lambda_K(x)-1)$ by \eqref{eq:green-definitions}
and \eqref{eq:green-capacity}.}

{The map $g$ is smooth in the gaps and strictly differentiable
at every $x\in K_s$ by \eqref{eq:recurrent-slope} and its proof.
For $z_n\to x$, approximate $g'(z_n)$ within $1/n$ by a secant of
length less than $1/n$ based at $z_n$. Both ends tend to $x$, so
strict differentiability gives $g'(z_n)\to g'(x)$. Thus $u\in C^1(\T)$.}

For a $C^2$ twist map, an irrational Aubry--Mather set contained in a
$C^2$ graph must coincide with that graph
\cite[Corollary~1.3]{ArLC17}. We show that, for every $0<\gamma\le1$, the lengths of the gaps preclude containment of $M_s$ in a regular embedded $C^{1,\gamma}$ curve.

Write $\ell_j=\kappa w_j$ and $\lambda_j=U_{j+1}/U_j$. For $j\ge2$, write $(a_j,b_j)$ for the first-family gap of index $j$.
Then $g'(a_j)=g'(b_j)=\lambda_j$. A $C^{1,\gamma}$ carrier would satisfy
\begin{equation}\label{eq:h-gap-taylor}
 |\ell_{j+1}-\lambda_j\ell_j|\le C\ell_j^{1+\gamma}
\end{equation}
for all sufficiently large $j$. At each $z\in M_s$, take
secants from $z$ to other points of $M_s$ tending to $z$. Their
limiting line is both the tangent of the proposed curve and the
nonvertical tangent of the graph of $u$. Thus the curve is locally a
graph over a horizontal interval. On smaller intervals with compact
closure in these charts the derivatives have finite H\"older constants.
Finitely many such charts cover $M_s$. Their restrictions to $M_s$
have a Lebesgue number, and the distance between $\iota_u(a_j)$ and
$\iota_u(b_j)$ is at most $\Lip(\iota_u)\ell_j\to0$. For large $j$ they
lie in one of the chosen charts, with a H\"older constant independent
of $j$.

If the chart height is $v$, then $\Id+v$ agrees with $g$ at
$a_j$ and $b_j$ and has derivative $\lambda_j$ at $a_j$. For a common
H\"older constant $H$, integration gives
\[
 |\ell_{j+1}-\lambda_j\ell_j|
 \le \int_{a_j}^{b_j}|v'(t)-v'(a_j)|\,dt
 \le \frac{H}{1+\gamma}\ell_j^{1+\gamma}.
\]

By \eqref{ar:denominator-growth}, each shell $Q_{n+1}<j\le Q_{n+2}$
contains at most $e^{Cn\log(n+2)}$ indices, and Lemma~\ref{lem:gap-data}
bounds each corresponding length by $C e^{-cn^{5/2}}$.
For fixed $\gamma>0$ the shell therefore contributes at most
$C^\gamma\exp(Cn\log(n+2)-c\gamma n^{5/2})$. It follows that
\[
 \sum_{j>0}\ell_j^\gamma<\infty\qquad(\gamma>0).
\]
Put $r_j=\ell_j/U_j$. Divide \eqref{eq:h-gap-taylor} by $\lambda_j\ell_j$ and use $\lambda_j\ge e^{-1}$ to obtain
\[
 \left|\frac{r_{j+1}}{r_j}-1\right|\le Ce\ell_j^\gamma.
\]
For all large $j$ the right side is at most $1/2$. The inequality
$|\log(1+t)|\le2|t|$ for $|t|\le1/2$ gives
$\sum_{j\ge2}|\log r_{j+1}-\log r_j|<\infty$.
Thus $r_j$ tends to a strictly positive limit. Along the convergent denominators, however, $U_q\ge e^{-C}$ and $\ell_q\to0$, so $r_q\to0$.

\subsubsection[Derivative growth on the Aubry--Mather set]{{Derivative growth on the Aubry--Mather set}}\label{sec:herman-growth}

\begin{proof}[{Proof of Proposition~\ref{prop:herman-additional}, part~\textup{(ii)}}]
The $C^1$ embedding $\iota_u$ of the Denjoy minimal set and area
preservation already imply that both exponents of $\mu_s$ vanish
\cite[Corollary~1.5]{ArLC17}. To estimate the growth of the derivative in both time directions, we use the Jacobi multiplier along $K_s$.
In the frames $((1,\lambda_K(x)-1),(0,1))$ on $M_s$, the matrix of $DF_\phi$ at $\iota_u(x)$ is
\[
 \begin{pmatrix}\lambda_K(x)&1\\0&\lambda_K(x)^{-1}\end{pmatrix}.
\]
Before the gap perturbation, differentiating the graph invariance identity at $x\in K_s$ sends
$(1,\lambda_K(x)-1)$ to $\lambda_K(x)(1,\lambda_K(gx)-1)$.
The horizontal component of the image of $(0,1)$ is one. Both
frames have determinant one, so preservation of area determines the
lower right entry. Since $e^{-1}\le\lambda_K\le e$, the change-of-basis matrices and their inverses are uniformly bounded on $M_s$.

Fix $\eta>0$ and choose a convergent denominator $q$ with $4/q<\eta$.
By Lemma~\ref{ar:grid} a block of $q$ successive multipliers and its
reciprocal are bounded by $e^4$ at every starting phase and on either
side. Writing $k=lq+r$, $0\le r<q$, bounds a product of length $k$
and its reciprocal by $e^{4l+r}\le e^q e^{\eta k}$. The upper right
entry of an $n$-step matrix is a sum of $n$ products. Writing
$\lambda_i=\lambda_K(g^ix)$, the summand with index $0\le j<n$ is
\[
 \left(\prod_{i=j+1}^{n-1}\lambda_i\right)
 \left(\prod_{i=0}^{j-1}\lambda_i^{-1}\right)
 \le e^{2q}e^{\eta(n-1)} .
\]
For negative time, $DF_\phi^{-n}(z)$ is the inverse of
$DF_\phi^n(F_\phi^{-n}z)$. A determinant-one matrix in dimension
two has reciprocal singular values and hence has the same Euclidean
operator norm as its inverse. In particular,
\[
 1\le\|DF_\phi^{\pm n}(z)\|\le C'_\eta(n+1)e^{\eta n}
 \qquad (z\in M_s,\ n\ge1).
\]
Taking logarithms, dividing by $n$ and letting $\eta\downarrow0$
gives the uniform zero exponential rate.

{For the lower bound, let $p/h$ be a convergent of $\alpha$ from
below with odd denominator $h$. Put $\epsilon=h\alpha-p$ and
$\delta=h\epsilon$. For an integer $L\ge1$ with $(L+2)\delta<1/4$, put
\[
 G=\{\theta:\dist(h\theta,\{0,1/2\})\ge(L+2)\delta\}.
\]
Multiplication by $h$ preserves Lebesgue measure on $\T$, so
\begin{equation}\label{eq:phase-compression}
 |G^c|_1\le4(L+2)\delta .
\end{equation}
For $0\le i<h$, the points $\theta+ip/h$ form a grid of spacing $1/h$.
Since $h$ is odd, the number of grid points in $[0,1/2)$ is $(h+1)/2$
if $\{h\theta\}<1/2$ and $(h-1)/2$ otherwise. Their sign sum is
therefore $\sigma(h\theta)$. For $\theta\in G$ every grid point is at
distance at least $(L+2)\epsilon$ from the two jumps. At time $lh+i$
the displacement from the corresponding grid point, modulo one, is
$(l+i/h)\epsilon$. Its modulus is at most $L\epsilon$ for $-L\le l<L$,
so the sign sum in every such block is still $\sigma(h\theta)$. Since
$\lambda=e^\sigma$, this gives, with $k=Lh$,
\begin{equation}\label{eq:phase-block-products}
 \prod_{j=0}^{k-1}\lambda(\mathcal{R}^j\theta)=e^{L\sigma(h\theta)},
 \qquad
 \prod_{j=1}^{k}\lambda(\mathcal{R}^{-j}\theta)^{-1}
     =e^{-L\sigma(h\theta)}
 \qquad(\theta\in G).
\end{equation}

Now take $h=q_{2n}$, $p=p_{2n}$ and
$L=\lfloor n^3/(\log(n+2))^2\rfloor$. Write $G_n$ for the
corresponding set of phases. By \eqref{ar:convergents} and
\eqref{in:frequency}, $0<\delta<h/q_{2n+1}\le1/a_{2n+1}=O(n^{-4})$.
Thus $(L+2)\delta<1/4$ for large $n$, and \eqref{eq:phase-compression}
gives $|G_n^c|_1=O(1/(n(\log(n+2))^2))$. By the first Borel--Cantelli
lemma almost every phase belongs to $G_n$ for every sufficiently large
$n$. Removing the countably many phases over which a gap was inserted
leaves a set of full Lebesgue measure.} Its preimage in $K_s$ has full $\mu_K$-measure since
$\pi_*\mu_K=d\theta$. For the unique $x\in K_s$ above such a phase, put $p_0=1$ and
$p_{j+1}=\lambda_K(g^jx)p_j$ for $j\in\Z$.
{Equation~\eqref{eq:phase-block-products} gives}
$|\log p_{hL}|=|\log p_{-hL}|=L$ at the same $x$, with the same $hL$ in the two time directions.

In the displayed frames, the diagonal entries at time $k\in\Z$ are $p_k$ and $p_k^{-1}$. The operator norm is at least the larger absolute diagonal entry. Uniform bounds for the changes of frame yield
\[
 \|DF_\phi^k(\iota_u(x))\|\ge c\max(p_k,p_k^{-1}),\qquad
 \min_{\varepsilon=\pm1}\|DF_\phi^{\varepsilon hL}(\iota_u(x))\|\ge ce^L.
\]
Put $N_n=q_{2n}\lfloor n^3/(\log(n+2))^2\rfloor$.
This time is independent of the point. On the full-measure set
given by Borel--Cantelli the second inequality holds for every
$n\ge n(z)$. Since $\log N_n=O(n\log(n+2))=o(L)$, the logarithm
of the smaller norm divided by $\log N_n$ tends to $+\infty$.
\end{proof}

\subsubsection[Coexistence at the same rotation number]{\texorpdfstring{{Coexistence at the same rotation number}}{Coexistence at the same rotation number}}\label{sec:coexistence-proof}

\begin{proof}[Proof of Corollary~\ref{cor:coexistence}]
To obtain the second Cantor set, we prescribe $B$ on a smaller interval inside the chosen gap. Choose $\xi$ in
a lift of the gap and $0<d<1/4$ with $[\xi-2d,\xi+2d]$ in the gap.
Fix $\gamma>4+1/d$. Multiplying $C-\gamma t^2/2-V(\xi+t)$ by a smooth
cutoff supported in $(-2d,2d)$ and equal to one on $[-d,d]$ gives,
by periodic extension, a bump $B$ with
\[
 W(\xi+t)=C-\tfrac{\gamma}{2}t^2>\min W+1\qquad (|t|\le d).
\]
Indeed one can take the cutoff in $[0,1]$ and $C$ large enough both
for $B\ge0$ and for $C-\gamma d^2/2>V(z_0)+1$ at some $z_0$
outside its support. Then $W(z_0)=V(z_0)$ and \eqref{eq:negative}
holds at $x_*=\xi$.

We use integer displacements as in the anti-integrable construction
of Aubry and Abramovici \cite{AubryAbramovici}. For
$a\in\{0,1\}^{\Z}$, put $k_0=0$, $k_{j+1}-k_j=a_j$ and seek
a lifted orbit $x_j=\xi+k_j+t_j$ with $|t_j|<d$. Its orbit equation
reduces to
\[
 t_j=\frac{a_{j-1}-a_j-t_{j-1}-t_{j+1}}{\gamma-2}.
\]
The right side is a contraction of $\ell^\infty(\Z)$ with constant
$2/(\gamma-2)$. Its fixed point satisfies
$\|t\|_\infty\le1/(\gamma-4)<d$. Each coordinate of the iterates
from zero depends on finitely many symbols, and the convergence is
uniform in $a$. Hence each $t_j$ is continuous in the product topology.
Uniqueness makes the map $a\mapsto(x_0\bmod1,x_1-x_0)$ equivariant
under the shift. At time $j$, $|y_j-a_j|=|t_{j+1}-t_j|<2d<1/2$,
so the orbit recovers every symbol. This gives a conjugacy onto a
compact invariant set whose projection lies in the chosen gap.
{The contraction and the coding use the same $W$ and
the same gap for the entire two-symbol shift.} On this set the derivative of the twist map is the constant matrix
\[
 \begin{pmatrix}1&1\\-\gamma&1-\gamma\end{pmatrix}.
\]
The determinant is one and the trace is $2-\gamma<-2$, giving
a uniform hyperbolic splitting.

To prescribe the annular rotation number, fix any irrational
${\omega}\in(0,1)$ and take the shift orbit closure of
\[
 a_j=\lfloor\theta+(j+1){\omega}\rfloor-\lfloor\theta+j{\omega}\rfloor,
 \qquad \theta+j{\omega}\notin\Z\quad(j\in\Z).
\]
For Denjoy subsystems in general horseshoes see \cite{ArHorseshoes}.
Here each finite word seen in the coding persists on an open phase
interval. Irrational rotation returns to this interval with bounded gaps,
as finitely many inverse translates cover the circle. This recurrence
passes to the orbit closure and gives minimality. Every block of length
$N$ satisfies $|\sum_{i=j}^{j+N-1}a_i-N{\omega}|\le1$, by telescoping
and passage to the closure. Thus no sequence is periodic and
$(x_N-x_0)/N\to{\omega}$ uniformly. The infinite minimal subshift has
no isolated points: otherwise the translates of an isolated singleton
would cover it, and compactness would give a finite orbit.
The finite-coordinate cylinders separate points. Its image is the
required Cantor set $\Lambda_{\omega}$, disjoint from $M_s$ even when
${\omega}=\alpha_*$.

Keep $x_{j-1}$ and $x_{j+1}$ fixed and vary $x_j$ by $v$
with $0<|v|<d-|t_j|$. The change in the two-edge action is exactly
\[
 (2x_j-x_{j-1}-x_{j+1}+W'(x_j))v+
 (1-\gamma/2)v^2=(1-\gamma/2)v^2<0.
\]
{For any invariant probability $\eta$ on $\Lambda_\omega$,
invariance and uniform convergence of the lifted rotation averages give
\[
 \rho(\eta)=\lim_{N\to\infty}\int\frac{x_N-x_0}{N}\,d\eta=\omega .
\]
Every edge of its support has $W(X)>\min W+1$, so
$A_{S_W}(\eta)>\min W+1$. At a minimum $z$ of $W$, the fixed
points $(z,0)$ and $(z,1)$ have lifted displacements $0$ and $1$.
Their invariant mixture $(1-\omega)\delta_{(z,0)}+
\omega\delta_{(z,1)}$ has mean rotation $\omega$, whence
\[
 \beta_{S_W}(\omega)\le\min W+\tfrac12\omega
     <\min W+1<A_{S_W}(\eta).
\]}

For the compact realization use this choice of $W$ before
choosing $L$ in the proof of Theorem~\ref{th:main}. All coded
displacements have absolute value $<1+2d<2$, and the two fixed
points have displacements $0$ and $1$. Hence $S_L=S_W$ on an
open neighborhood of these edges. This equality persists for both
edges of a one-site variation when $|v|$ is sufficiently small.
{The derivative and the strict decrease under a one-site variation
are therefore unchanged. The same mixture on the two fixed points
gives $\beta_{S_L}(\omega)\le\min W+\omega/2<A_{S_L}(\eta)$ for
the compact-annulus generating function.}
\end{proof}

\appendix
\addtocontents{toc}{\protect\AppendixContents}
\bookmarksetup{depth=section}

\section{A bounded solution with prescribed Lyapunov exponent}\label{app:jac-spectrum}
Fix an irrational rotation $\mathcal{R}_\alpha$. We first construct a bounded
positive solution at the bottom of the spectrum and then choose the
potential to prescribe the Lyapunov exponent. For $h\in C(\T,\R)$
we write $L(h)=L_{\mathcal{R}_\alpha}(h)$ and
$\delta(h)=\delta_{\mathcal{R}_\alpha}(h)$ as in \eqref{eq:spectrum-bottom}. The Jacobi operator $\mathcal J_{h,\theta}$
has diagonal entries $2+h(\theta+j\alpha)$ and adjacent off-diagonal
entries $-1$.

\begin{lemma}\label{lem:positive-field}
If $\delta(\psi)=0$, then at some phase $\theta_*$ equation~\eqref{eq:phase-jacobi} has a solution $0<p_j\le p_0=1$ on $\Z$.
\end{lemma}
\begin{proof}
Choose reduced rationals $k_m/q_m\to\alpha$ with $q_m\to\infty$.
At frequency $k_m/q_m$ take the Jacobi matrix on
$\Z/q_m\Z$ with periodic boundary conditions and potential
$\psi(\theta+j k_m/q_m)$. Denote by $E_m$ its lowest eigenvalue
minimized over $\theta$. The minimum is attained since the entries,
and hence the minimum of the Rayleigh quotient on the unit sphere,
depend continuously on the phase. Given
$\varepsilon>0$, choose a phase $\theta$ and a finitely supported unit
vector $v$ with $Q_{\psi,\theta}(v)<\varepsilon$. {Take $q_m$ larger than the diameter of the support of $v$ plus two.
Assign $v_j$ to its residue class $j\bmod q_m$ and put zero on all
remaining sites. This preserves the norm and the sum of squared
nearest-neighbor differences, since the two sites just outside the
support interval are distinct modulo $q_m$. The periodic potential at
a residue class is well defined, and on the finitely many occupied
sites $\psi(\theta+j k_m/q_m)\to\psi(\theta+j\alpha)$. The Rayleigh
principle gives $\limsup_m E_m\le\varepsilon$.}

{Choose a minimizing phase for each $m$. Replacing a real ground
state by its absolute value preserves its norm and potential energy
and can only decrease its difference energy. The new vector therefore
also attains the Rayleigh minimum and satisfies the eigenvalue equation.} At a zero
coordinate the eigenvalue equation forces both neighbors to vanish.
Iterating along the cycle would give the zero vector, so every coordinate
is positive. Normalize the maximum to one and shift a site where it is
attained to the origin, translating the phase accordingly.

The quadratic form places $E_m$ between $-\|\psi\|_\infty$ and
$4+\|\psi\|_\infty$. Write $\theta_m$ for the phase after shifting
the maximum to zero and extend each vector $p^{(m)}$ periodically
to $\Z$. For every fixed integer $j$,
\[
 p^{(m)}_{j+1}+p^{(m)}_{j-1}
 =\bigl(2+\psi(\theta_m+j k_m/q_m)-E_m\bigr)p^{(m)}_j .
\]
After passing to a subsequence, the phases and eigenvalues converge to
$\theta_*$ and $E'$. Since all coordinates lie in $[0,1]$, a diagonal
subsequence converges at every $j\in\Z$. Passing to the limit in the
recurrence gives
\[
 \mathcal J_{\psi,\theta_*}p=E'p,\qquad E'\le0,\qquad
 0\le p_j\le p_0=1\quad(j\in\Z).
\]
The recurrence again gives strict positivity.

{Apply \eqref{eq:jac-cutoff} to the coefficient $\psi-E'$,
for which $p$ is a positive null field. With
$\eta_N(j)=\max\{0,1-|j|/N\}$ and $\|p\|_\infty=1$, this gives
\[
 Q_{\psi,\theta_*}(\eta_Np)
   =E'\|\eta_Np\|_2^2+
       \sum_jp_jp_{j+1}(\eta_N(j+1)-\eta_N(j))^2
   \le E'\|\eta_Np\|_2^2+\frac2N .
\]
The left side is nonnegative by $\delta(\psi)=0$, while
$\|\eta_Np\|_2\ge p_0=1$. Hence $E'\ge-2/N$ for all $N$, and
$E'=0$.}
\end{proof}

\begin{lemma}\label{lem:prescribe-exponent}
For every $\chi>0$ there exists $\psi\in C(\T,\R)$ with $\delta(\psi)=0$ and $L(\psi)=\chi$.
\end{lemma}
\begin{proof}
Put $v(\theta)=2e^\chi\cos(2\pi\theta)$ and consider the almost Mathieu
operator on $\ell^2(\Z)$,
\[
 (H_\theta w)_j=w_{j+1}+w_{j-1}+v(\theta+j\alpha)w_j .
\]
Its lowest spectral energy $E_*$ is independent of $\theta$. Indeed,
shifts of the lattice give unitarily equivalent operators at phases
on the same rotation orbit. The Rayleigh quotient and uniform continuity
of $v$ give continuity of the spectral bottom in $\theta$. Constancy on
a dense orbit therefore gives constancy on $\T$.

Let $\psi=v-E_*-2$ and $(Uw)_j=(-1)^jw_j$. Then
$\mathcal J_{\psi,\theta}=U(H_\theta-E_*I)U^{-1}$.
Finitely supported vectors are dense in $\ell^2(\Z)$ and $H_\theta$
is bounded, so the Rayleigh infimum in \eqref{eq:spectrum-bottom}
is zero. At energy $E_*$ the transfer matrix for $H_\theta$ is
\[
 B(\theta)=\begin{pmatrix}E_*-v(\theta)&-1\\1&0\end{pmatrix},
 \qquad A_\psi(\theta)=-P B(\theta)P^{-1},
 \qquad P=\operatorname{diag}(1,-1).
\]
The $n$-step products have the same norm, since $P$ is orthogonal
and the scalar factor is $(-1)^n$. For potential $\lambda\cos(2\pi\theta)$
at any irrational frequency, Bourgain and Jitomirskaya
\cite[Corollary~2]{a-BourgainJitomirskaya} give the exponent
$\max\{0,\log(|\lambda|/2)\}$ at every energy in the spectrum.
We may apply this formula at $E_*$, since the spectrum of the bounded
self-adjoint operator $H_\theta$ contains its lower edge. With $\lambda=2e^\chi$
the formula gives $L(\psi)=\chi$ for the invariant Lebesgue
probability of $\mathcal{R}_\alpha$. Lemma~\ref{lem:positive-field} supplies
a phase at which this equation admits a bounded positive solution.
\end{proof}

\section[Rotation numbers for the constructions]{Rotation numbers for the constructions}\label{app:frequencies}

We extend the constructions of Theorems~\ref{thm:smooth}
and~\ref{thm:finite} to two families of rotation numbers.
Every $\alpha$ in the first family $\mathcal S$ has irrationality
exponent two and unbounded partial quotients. The set $\mathcal S$ has
zero length and has Hausdorff dimension one in every open subinterval
of $(0,1)$. The second family includes Liouville numbers.
Proposition~\ref{prop:frequency-length} extends the positive-length
construction of Theorem~\ref{th:main} to both families.

All jump phases in this appendix are read modulo one. For irrational
$\alpha$ the orbits of $0$ and $1/2$ are disjoint, since an intersection
would give $m\alpha\equiv1/2\pmod1$ for some nonzero integer $m$. Thus the four
closed intervals over the jump phases used in Lemma~\ref{lem:split-jumps} stay distinct
throughout these frequency families.

\subsection{An arithmetic criterion}
\begingroup
\begin{proposition}[An arithmetic criterion]\label{prop:frequency-criterion}
Fix an irrational rotation number $\alpha\in(0,1)$ and let
$U$ be the solution in \eqref{ar:fields} for this $\alpha$.
Suppose that a strictly increasing subsequence $Q_k$ of the
convergent denominators of $\alpha$, with $S_j=\log U_j$ and
$P_k=\max_{0\le j<Q_{k+1}} S_j$, satisfies
\begin{align}
 P_k-P_{k-1}&\asymp k^4, & P_k&\asymp k^5,\label{freq:peak}\\
 \log Q_{k+1}&=O(k^2),&
 \min_{|j|\le Q_{k+1}}S_j&\ge-Ck^2.\label{freq:loss}
\end{align}
for all sufficiently large $k$, with constants allowed to depend
on $\alpha$. Then the conclusions of Theorems~\ref{thm:smooth}
and~\ref{thm:finite} hold with rotation number $\alpha$.
\end{proposition}
\endgroup

\begin{proof}
Choose a maximizing
index $0\le t_k<Q_{k+1}$ for $P_k$. By \eqref{freq:peak} and
Lemma~\ref{ar:grid}, $Q_k<t_k<Q_{k+1}$ for all sufficiently large
$k$. Before $Q_k$ the maximum is $P_{k-1}<P_k$, and at each return
$|S_{Q_k}|,|S_{Q_{k+1}}|\le4$. Since successive $S_j$ differ by one,
$t_k-Q_k\ge P_k-4$ and $Q_{k+1}-t_k\ge P_k-4$. Use $\pm t_k$ as the first-family cutoff indices and
$\pm Q_k$ as the second-family cutoff indices.

The increments $L_{j+1}-L_j=(U_jU_{j+1})^{-1}$ are bounded below at
$\pm Q_k$, so $L_j\to\pm\infty$ as $j\to\pm\infty$. The telescoping
identity for $A$ and $AT$ still gives $W=2$.

{On the blocks of orders $k-1,k,k+1$, \eqref{freq:loss} gives
$|j|+U_j^{-1}\le e^{Ck^2}$. Summing
$(U_iU_{i+1})^{-1}$ from $0$ to $j$ gives $|L_j|\le e^{C'k^2}$.
On $J=[t_k,t_{k+1}]\cap\Z$ and its reflection we thus have
\[
 \max_{j\in J}\log A_j\le P_{k+1}+O(k^2),\qquad
 \log A_{\pm t_k}=P_k+O(k^2).
\]
Here we used $A_j=U_j(1+|L_j|)$ and $|S_{-j}-S_j|\le2$.
Each block contains a return and its neighbor, at which
$A_i,A_{i+1}\le e^{Ck^2}$. Its conductance is at most
$A_iA_{i+1}\le e^{C'k^2}$. From \eqref{pf:H} the weighted derivatives
of $1/H_j$ through order $m$ are bounded by $e^{C_mk^2}$.
Substituting in the block interpolation and the three-cutoff estimate
of Section~\ref{pf:cutoff-construction} gives
\begin{align*}
 \sum_{j\in J}w_j
 &\le e^{P_{k+1}+O(k^2)}\int_0^1 Z_{R_k}(t)\,dt,\\
 \|e_{\pm t_k}^{(m)}\|_\infty
 &\le e^{-2P_k+\Lambda_k+O_m(k^2)}
           (e^{P_k}R_{k+1})^{-m},
\end{align*}
with $\Lambda_k$ as in \eqref{pf:radiusassumption}.}

For the second family, $B_j=U_j^{-1}\le e^{Ck^2}$ and
$B_{\pm Q_k}\asymp1$. Each return block contains two adjacent indices
with $B_j\le Ce^{-P_k}$, so its interpolation coefficient is at
most $Ce^{-2P_k}$. Taking $\widehat R_k=e^{-\sqrt{P_k}}$ gives
\[
 \log(\text{block mass})\le-\sqrt{P_k}+O(k^2+\log P_k),
 \qquad
 \log\|\widehat e_{\pm Q_k}\|_{C^m}
      \le-2P_{k-1}+O_m(\sqrt{P_{k+1}}).
\]
For the mass estimate we use
$\int_0^1 Z(\widehat D/\widehat R_k)\,dt
=O(\widehat R_k(1+|\log\widehat R_k|))$.
For derivatives, passage to the length coordinate on the support of the
error introduces a factor at most $\exp(O_m(\sqrt{P_{k+1}}))$, as in
\eqref{pf:recipbounds}. Since $\sqrt{P_k}\asymp k^{5/2}$, the masses
are summable and the errors tend to zero at every fixed order.

For the first family, put $h_k=k^{9/2}$ and use the radii of the
invariant-circle construction with $P_k$ in place of $M_k$. The
resulting upper bounds for the logarithms of the block mass and the
indicated error norm are
\[
\begin{array}{c|c|c|c}
 & R_k & \log(\text{block mass})&\log(\text{error norm})\\ \hline
 C^\infty & e^{-P_k-h_k}&-h_k+O(k^4)&-2P_k+O_m(h_k)\quad(C^m)\\
 1<r<\infty & e^{-(P_k-h_k)/(1-d)}
    &-c_r k^{19/4}&-c'_r h_k\quad(C^{r-1})\\
 r=1&e^{-k^{11/2}}&-c k^{209/40}&-2P_k+O(h_k)\quad(C^0)
\end{array}
\]
Here $d=2/(r+1)$, and $\log0=-\infty$. In the middle row the
neighborhood estimate contributes $-cP_k^{19/20}$ to the logarithm
of the mass. The corresponding error satisfies
\[
 \log(\text{error norm})\le (r+1)(P_{k+1}-P_k-h_{k+1})+O_r(k^4).
\]
In the last row $(11/2)(19/20)=209/40>5$. In each case the additional $O_m(k^2)$ term leaves the block masses
summable and the indicated error norms tending to zero.

Finally, Lemma~\ref{ar:grid} bounds the
one-sided reference products at the returns uniformly on the minimal
set. Their adjacent ratios lie in $[e^{-1},e]$, so both series of
reciprocal adjacent products diverge. The proof of \eqref{eq:recurrent-slope} now gives strict
differentiability on the minimal set.
{It remains to identify the singularities inside the gaps. With these
radii the estimates above are exactly the summability and extension
bounds used in Section~\ref{sec:realization}. The local affine
identity of Lemma~\ref{gl:local-affine} and the formula for the
one-sided slopes in \eqref{gl:full-secants} are unchanged. Thus
\eqref{gl:exactN} gives one singular orbit for the singleton
parameter set and Hausdorff dimension $2/(r+1)$ for the Cantor
parameter set of Lemma~\ref{sc:tube}. Applying the comparison estimate
to the locally affine perturbation at any order $t>r$ gives the same
contradiction as in the proof of Theorem~\ref{thm:finite}.}
\end{proof}

\subsection{Sparse partial quotients}\label{app:sparse-digits}
Fix integers $B,k_0\ge2$. At positions $m=2k^2$, $k\ge k_0$, prescribe
\[
 a_m=\begin{cases}2,&q_{m-2}\text{ odd},\\1,&q_{m-2}\text{ even},
          \end{cases}
 \qquad a_{m+1}=2(k+2)^4,\qquad a_{m+2}=2.
\]
Choose all other partial quotients independently from
$\{1,\ldots,B\}$, and take the union of these families over $B,k_0$ to
define $\mathcal S$.

\begingroup
\begin{proposition}[Rotation numbers with sparse prescribed digits]\label{prop:sparse-frequencies}
Every $\alpha\in\mathcal S$ satisfies \eqref{freq:peak}--\eqref{freq:loss}
with $Q_k=q_{2k^2}$, has unbounded partial quotients, and has
irrationality exponent two. Moreover,
\[
 |\mathcal S|_1=0,\qquad \dim_H(\mathcal S\cap J)=1
\]
for every nonempty open interval $J\subset(0,1)$.
\end{proposition}
\endgroup

\begin{proof}
At a prescribed stage write $h=q_m$, $a=a_{m+1}$, $H=q_{m+1}$ and
$\delta=h\alpha-p_m$. If $q_{m-2}$ is odd, $h=2q_{m-1}+q_{m-2}$ is odd.
Otherwise coprimality makes $q_{m-1}$ odd and $h=q_{m-1}+q_{m-2}$
is again odd. Since $m$ is even, $0<\delta<1/H$.

In the $l$th block of length $h$ the point of
index $lh+i$, $0\le i<h$, is displaced from $ip_m/h$ to the right
by $(l+i/h)\delta$. For $l<a$ the displacement is less than $1/h$,
and for $l<a/2$ it is less than $1/(2h)$. Thus each of the first
$a/2$ blocks has sum $+1$, and in any of the remaining complete blocks
only the grid point just below $1/2$ can change sign. Each of those
block sums is therefore $1$ or $-1$. The sum at the start of block
$l$ is $l$ for $l\le a/2$ and at least $a/2-(l-a/2)=a-l$ thereafter.

A prefix within the block differs from the corresponding prefix at zero
by $O(1)$, since a translation of less than $1/h$ can change signs only
within one grid spacing of a boundary. Write $m_h,M_h$ for the minimum
and maximum of the initial prefixes of lengths $i<h$. Each complete
block starts at a sum between zero and $a$, so the resulting prefix
sums lie between $m_h-O(1)$ and $M_h+a+O(1)$. The same displacement bound holds in the final partial block.
Indeed, there $l=a$ and $0\le i<q_{m-1}$, so $ah+i<H$ and
$(a+i/h)\delta<1/h$.

To obtain a lower bound for the new maximum, repeat a maximizing prefix
in block $\lfloor a/8\rfloor$, where every sign agrees with its initial
value. Thus, on passing from $[0,h)$ to $[0,H)$, the minimum drops by at
most $O(1)$ and the maximum increases by an amount between
$\lfloor a/8\rfloor$ and $a+O(1)$.

A bounded digit $a_{i+1}\le B$ changes either extremum by at most
$O_B(1)$ when the range grows from $[0,q_i)$ to $[0,q_{i+1})$.
Write a prefix length as $lq_i+j<q_{i+1}$ with $0\le j<q_i$.
There are at most $B$ complete blocks, each of sum at most four in
absolute value by Lemma~\ref{ar:grid}. The last $j$ points are
translated from the initial prefix by $l(q_i\alpha-p_i)$, of modulus
at most $B/q_i$. Each initial point is within $1/q_i$ of its rational
grid point. Thus a sign change requires a grid point within $(B+1)/q_i$
of one of the two jumps. The grid spacing $1/q_i$ bounds the number
of such points independently of $i$.

Between $Q_k=q_{2k^2}$ and $Q_{k+1}=q_{2(k+1)^2}$ there is exactly one
prescribed large digit, $a=2(k+2)^4$. All other digits in this range
are bounded by $B$. The ranges of prefixes are nested, hence
\[
 \lfloor a/8\rfloor\le P_k-P_{k-1}\le a+O_B(k).
\]
The minimum decreases by at most $O_B(k)$ over the same range.
Summation gives $P_k\asymp k^5$ and a total minimum loss $O_B(k^2)$.
For $j>0$, $S_{-j}=S_{j+1}-1$ and
$|S_{j+1}-S_j|=1$, so $S_{-j}\ge S_j-2$. At $j=Q_{k+1}$ use the
return bound in Lemma~\ref{ar:grid}. Finally the bounded digits
contribute $O_B(k^2)$ to $\sum_{v\le 2(k+1)^2}\log(a_v+1)$ and the
exceptional digits contribute $O(k\log(k+2))$. The product bound
for $q_i$ gives $\log Q_{k+1}=O_B(k^2)$.

For a continued-fraction word ending in consecutive denominators
$q',q$, the inverse branch has derivative of absolute value
$(q+q't)^{-2}$ and distortion at most four. A prescribed next digit
$A$ therefore occupies at most $4/[A(A+1)]$ of the parent cylinder, since the tail lies in $[1/(A+1),1/A]$. At stage $k$ the parent
cylinders have disjoint interiors and their total length is at most
one. The fixed $(B,k_0)$ family is therefore covered by cylinders of
total length at most $4/[A(A+1)]$ for every $A=2(k+2)^4$, $k\ge k_0$.
Letting $k\to\infty$ gives length zero for each fixed pair $(B,k_0)$.
Taking the countable union gives $|\mathcal S|_1=0$.

Let $D_B$ consist of the irrationals with all digits at most $B$.
Inserting the prescribed triples gives a map $T:D_B\to\mathcal S$.
Take $x,y\in D_B$ with $x\ne y$ and let $n$ be the length of the
longest common prefix of $Tx$ and $Ty$.{ Write $Q$ for its denominator and $q$ for the denominator
after deleting its prescribed digits. For finite words, the continuant
identity is
\[
 q(uv)=q(u)q(v)+q(u')q(v'),
\]
where $u'$ omits the last digit of $u$, $v'$ omits the first digit
of $v$, and $q(\varnothing)=1$ ($u,v$ nonempty). It follows by
multiplying the matrices $\left(\begin{smallmatrix}a&1\\1&0\end{smallmatrix}\right)$
for the successive digits. Thus insertion of $w$ between $u$ and $v$
multiplies the denominator by at most $4q(w)$, including at a boundary.
There are $O(\sqrt n)$ inserted triples, possibly ending with a
partial triple. Since their digits are $O_B((n+2)^2)$, this gives
\[
 \log Q\le\log q+O_B(\sqrt n\log(n+2)).
\]
The $n-O(\sqrt n)$ remaining digits give $\log q\ge cn$ by the
Fibonacci lower bound.

}The first unequal digits are free, since the prescribed
digits are determined by the common prefix. If they are adjacent, the
tails are $1/(a+u)$ and $1/(a+1+v)$, where
$v\ge c_B(n+2)^{-2}$ because the following digit is $O_B((n+2)^2)$.
{Their distance is
$(1+v-u)/((a+u)(a+1+v))\ge v/(B+1)^2$.
Nonadjacent digits give distance at least $(B+1)^{-2}$.
The common inverse branch has derivative of absolute value between
$(2Q)^{-2}$ and $Q^{-2}$. For the two original numbers the analogous
upper bound is $q^{-2}$. Hence}
\[
 |Tx-Ty|\ge c_B(n+2)^{-2}Q^{-2},\qquad |x-y|\le q^{-2}.
\]
For $0<\gamma<1$ we have
\[
 \log\!\left[q^{-2}\bigl((n+2)^2Q^2\bigr)^\gamma\right]
 \le -2(1-\gamma)\log q+O_B(\sqrt n\log(n+2)).
\]
Since $\log q\ge cn$ for large $n$, the right-hand side is bounded above.
Thus $T^{-1}$ is $\gamma$-H\"older, and letting $\gamma\uparrow1$ gives
$\dim_H T(D_B)\ge\dim_H D_B$.

Given an open interval $J\subset(0,1)$, choose a finite word $w$
whose cylinder lies in $J$, and take $2k_0^2>|w|$. If $B$ bounds the
digits of $w$, the set obtained by prefixing $w$ to every element of
$D_B$ is a subset of $D_B$ with the same dimension, since the inverse
branch for $w$ is bi-Lipschitz. Insertion preserves this prefix.
Applying the H\"older estimate for $T^{-1}$ on this subset gives
$\dim_H(\mathcal S\cap J)\ge\gamma\dim_H D_B$ for every $0<\gamma<1$. Let $\gamma\uparrow1$, then $B\to\infty$, and use
Hensley's theorem $\lim_{B\to\infty}\dim_H D_B=1$ \cite{Hensley}.

Every $\alpha\in\mathcal S$ satisfies $a_{i+1}=O_\alpha((i+2)^2)$.
Exponential denominator growth gives
$a_{i+1}+2\le C_{\alpha,\varepsilon}q_i^\varepsilon$ for each
$\varepsilon>0$. For $q_i\le q<q_{i+1}$ the determinant identity for
adjacent convergents gives integers $u,v$ such that
\[
 (q,p)=u(q_i,p_i)+v(q_{i+1},p_{i+1}).
\]
One has $u\ne0$ and either $v=0$ or $uv<0$, since
$0<q<q_{i+1}$. The errors $q_i\alpha-p_i$ and
$q_{i+1}\alpha-p_{i+1}$ have opposite signs. Thus the two terms
of $q\alpha-p$ add in absolute value, giving
\[
 |q\alpha-p|\ge|q_i\alpha-p_i|>
 (q_{i+1}+q_i)^{-1}\ge ((a_{i+1}+2)q_i)^{-1}.
\]
In particular,
\begin{equation}\label{freq:roth-condition}
 |\alpha-p/q|\ge c_{\alpha,\varepsilon}q^{-2-\varepsilon}
 \qquad(p\in\Z,\ q\ge1).
\end{equation}
Infinitely many convergents satisfy $|\alpha-p_i/q_i|<q_i^{-2}$,
so the irrationality exponent is two. {The digits
$a_{2k^2+1}=2(k+2)^4$ are unbounded.}
\end{proof}

\subsection{Liouville frequencies}\label{app:liouville-digits}
\begingroup
\begin{proposition}[A family containing Liouville numbers]\label{prop:liouville-frequencies}
Consider the irrational numbers with $a_{2k+1}=2(k+2)^4$ and
arbitrary positive integers $a_{2k+2}$, $k\ge0$, subject to
$\log q_{2k+2}=O(k^2)$ as $k\to\infty$. Every member of this
family satisfies \eqref{freq:peak}--\eqref{freq:loss} with
$Q_k=q_{2k}$. The family contains Liouville numbers.
\end{proposition}
\endgroup

\begin{proof}
The denominators $h=q_{2k}$ and $H=q_{2k+1}$
are odd and even, respectively. The preceding odd-grid computation
gives an increase of order $k^4$ up to $H$. For $0<j<q_{2k+2}$,
$j\alpha$ differs from $jp_{2k+1}/H$ by a displacement in $(-1/H,0)$.
Both discontinuities belong to the even grid, so the signs equal the
left limits at the grid points. The one-period sum of those signs is
zero. The value at time zero differs from its left limit by two, hence
\[
 S_j=2+\sum_{i=0}^{(j\bmod H)-1}\sigma^-(ip_{2k+1}/H)
 \qquad(1\le j<q_{2k+2}).
\]
The formula shows that extending the range beyond $H$ changes the
maximum by at most $O(1)$, uniformly in the choice of $a_{2k+2}$. Lemma~\ref{ar:grid} gives $S_j\ge0$, so
\eqref{freq:peak}--\eqref{freq:loss} hold with $Q_k=q_{2k}$.

To obtain a Liouville number in this family, choose an integer
$N_1\ge2$ and put $N_{l+1}=N_l^3$. Set
$a_{2N_l+2}=\lfloor e^{N_l^2}\rfloor$ and take every other
even-position digit equal to two. The product bound for $q_i$ gives
$\log q_{2k+2}=O(k^2)$. Just before an exceptional digit it gives,
with $i_l=2N_l+1$,
\[
 \log q_{i_l}=O\bigl(N_l\log N_l+\textstyle\sum_{v<l}N_v^2\bigr)
       =O(N_l\log N_l).
\]
Thus $\log a_{i_l+1}/\log q_{i_l}\to\infty$, whereas
$|\alpha-p_{i_l}/q_{i_l}|<(a_{i_l+1}q_{i_l}^2)^{-1}$. This proves
the Liouville property.
\end{proof}

\begin{proposition}[Positive length at the prescribed frequencies]\label{prop:frequency-length}
For every $\alpha$ in $\mathcal S$ or in the family of
Section~\ref{app:liouville-digits}, and every $0<s<1$, the conclusions
of Theorem~\ref{th:main} {and Proposition~\ref{prop:herman-additional}}
hold with rotation number $\alpha$.
The map may depend on $(\alpha,s)$. For each such pair the sequence
for the lower bounds in both time directions can be taken to be
$n_k=Q_k\lfloor k^{9/4}\rfloor$.
\end{proposition}
\begin{proof}
Choose the two families of gaps as in Lemma~\ref{lem:gap-data}, with
$\Theta=0$ and the radii used above for the $C^\infty$ construction.
The mass of a block of order $k$ is $O(e^{-c k^{9/2}})$ in the first
family and $O(e^{-c k^{5/2}})$ in the second. Every block of order less than $k$
lies in $[-Q_{k+1},Q_{k+1}]$. Summation therefore gives
\begin{equation}\label{eq:frequency-gap-tail}
 \sum_{|j|>Q_{k+1}}(w_j+\widehat w_j)\le C e^{-c k^{5/2}} .
\end{equation}
The errors in the three-term quotients tend to zero in each fixed
derivative norm. At each of the four jumps of $\chi$, the two one-sided values are assigned to opposite ends of the corresponding closed gap. These four gaps are distinct also when $\alpha>1/2$, since phases are taken modulo one. Lemmas~\ref{lem:split-jumps} and
\ref{gl:extension-lemma} thus give a smooth $Q_0$ with finite range
on the null minimal set $K_0$. Since $Q_0$ is continuous and takes only finitely many values on
$K_0$, it is locally constant on $K_0$. Differentiating along this
perfect set gives $Q_0'|_{K_0}=0$.
The multiplier $\lambda$ of \eqref{ar:fields} has $\int\log\lambda=0$
and gives the prescribed trace at the unique preimage of each phase
{outside the two orbits where gaps are inserted.}
Lemma~\ref{lem:conformal} and Proposition~\ref{prop:positive-placement}
give a smooth realization with $|K_s|_1=s$.
{Since $K_s$ has positive length and $M_s$ is its image
under a bi-Lipschitz graph parametrization, $\dim_H M_s=1$.}

{The increasing lift $g$ sends each left end of a gap to a left end
and each right end to a right end. Thus along a boundary orbit the
multipliers use the same one-sided convention at all times.
Lemma~\ref{ar:grid} bounds the products at every return on such
orbits as well as at singleton phase preimages. The reciprocal sums
in \eqref{sharp:two-resistances} diverge in both directions, which
gives \eqref{eq:recurrent-slope} on $K_s$.}
The choice $\Theta=0$ makes $g$ smooth in each gap, and the argument
in Section~\ref{sec:geometry} gives a $C^1$ graph through $M_s$.
For the first gap orbit write $\ell_j=\kappa w_j$. By
\eqref{eq:frequency-gap-tail} and \eqref{freq:loss}, the shell
$Q_{k+1}<j\le Q_{k+2}$ contributes at most
$C_\gamma\exp(Ck^2-c\gamma k^{5/2})$ to $\sum_j\ell_j^\gamma$.
For $j\ge2$ let $(a_j,b_j)$ be the gap over $j\alpha$. Then $g'(a_j)=g'(b_j)=U_{j+1}/U_j$, since $\lambda$ is continuous at $j\alpha$.
A $C^{1,\gamma}$ carrier would give \eqref{eq:h-gap-taylor}, whence
$\ell_j/U_j$ would have a positive limit as $j\to+\infty$.
But $U_{Q_k}\ge e^{-4}$ while $\ell_{Q_k}\to0$.

{To estimate derivative growth, put}
\[
 i_k=2k^2\quad(\alpha\in\mathcal S),\qquad
 i_k=2k\quad(\text{second family}),\qquad h=Q_k=q_{i_k}.
\]
In each case $h$ is odd, $i_k$ is even and
$a_{i_k+1}=2(k+2)^4$ for all sufficiently large $k$. Hence
\[
 0<\delta_k=h(h\alpha-p_{i_k})<h/q_{i_k+1}
 \le 1/a_{i_k+1},\qquad L=\lfloor k^{9/4}\rfloor .
\]
{Set
\[
 G_k=\{\theta:\dist(h\theta,\{0,1/2\})\ge (L+2)\delta_k\}.
\]
The odd-grid estimates \eqref{eq:phase-compression}
and \eqref{eq:phase-block-products} apply with these $h,L,\delta_k$.
They give $|G_k^c|_1\le4(L+2)\delta_k=O(k^{-7/4})$.
At every phase $\theta\in G_k$ the logarithms of the forward product
and the backward inverse product over $n_k=hL$ steps are
$L\sigma(h\theta)$ and $-L\sigma(h\theta)$, respectively.
Since $\sum_k|G_k^c|_1<\infty$, Lebesgue-almost every phase belongs
to all sufficiently large $G_k$. We may also omit the two countable
orbits where gaps were inserted. The remaining phases have unique
preimages, and $\pi_*\mu_K=d\theta$ by \eqref{eq:length-push}.}

{In the tangent frames of Section~\ref{sec:herman-growth}, the
diagonal entries of an $n$-step matrix are the multiplier product
and its reciprocal. The uniform bound for $q_i$-step products gives,
for either sign of time and every $i$,
\[
 \max_{z\in M_s}\|DF_\phi^{\pm n}(z)\|
    \le C(n+1)e^{2q_i+4n/q_i}.
\]
Indeed the two products in each off-diagonal summand have total
length $n-1$. Dividing their index intervals into $q_i$-blocks leaves
fewer than $2q_i$ factors. The bounded frame changes contribute a
fixed factor $C$, and each inverse has the same norm as the forward
matrix at the backward iterate. Taking $n\to\infty$ and then
$i\to\infty$ gives uniform zero exponential rate.
On the full-measure set of phases above, one diagonal entry at each
of the times $n_k$ and $-n_k$ is $e^L$. In the original coordinates,
\[
 \min_{\varepsilon=\pm1}\|DF_\phi^{\varepsilon n_k}(z)\|
   \ge C^{-1}e^L
 \qquad\text{for all sufficiently large }k.
\]
Since $\log n_k=O(k^2)=o(L)$, these lower bounds dominate every
fixed power of $n_k$.
}The gap perturbation in the proof of Theorem~\ref{th:main} preserves
the calibration and the map near $M_s$, and removes the essential
invariant circles on the open cylinder. The same generating-function
cutoff gives the compact-annulus realization.
\end{proof}

\par\medskip\noindent\textbf{Statements and declarations.}\par
\par\medskip\noindent\textbf{Funding declaration.}
This work was partially supported by the National Natural Science Foundation of China (Grant Nos.~12671217 and 12122109).
\par\medskip\noindent\textbf{Data availability.}
No datasets were generated or analyzed during the current study.
\par\medskip\noindent\textbf{Conflict of interest.}
The author declares no conflict of interest.
\par\medskip\noindent\textbf{AI declaration.}
\begingroup
OpenAI's ChatGPT assisted with development, exposition and calculations.
The author takes responsibility for the mathematical arguments,
the references, and the final text.
\par\endgroup

\end{document}